\documentclass[11pt,twoside,a4paper]{article}
\usepackage[T1]{fontenc}
\usepackage[english]{babel}
\usepackage{amsmath,amssymb,amsthm,mathtools}
\usepackage{mathrsfs,txfonts,indentfirst}
\usepackage{enumerate}
\usepackage[hidelinks,hyperfootnotes=false]{hyperref}
\numberwithin{equation}{section}
\newtheorem{theorem}{Theorem}[section]
\newtheorem{proposition}[theorem]{Proposition}
\newtheorem{lemma}[theorem]{Lemma}
\newtheorem{corollary}[theorem]{Corollary}
\theoremstyle{definition}
\newtheorem{definition}[theorem]{Definition}
\newtheorem{remark}[theorem]{Remark}

\allowdisplaybreaks
\title{\bfseries\Large Sharp $A_p$ Bounds for One-Sided Calder\'on--Zygmund Operators}
\author{\normalsize Lian Wu and Guangheng Xie}
\date{}
\hypersetup{pdftitle={Sharp Ap Bounds for One-Sided Calderon--Zygmund Operators},
 pdfauthor={Lian Wu and Guangheng Xie}}
\begin{document}
\arraycolsep=1pt
\maketitle
\begingroup
\renewcommand{\thefootnote}{}
\footnotetext{\hspace{-0.35cm}2020 \emph{Mathematics Subject Classification}.
Primary 42B20; Secondary 42B25.\par
\emph{Key words and phrases}. one-sided weight, Calder\'on--Zygmund operator,
mixed weighted estimate, dyadic representation, quadratic testing.\par
This project is partially supported by the National Natural Science Foundation of China
(Grant Nos.~12125109, W2411005, 12361131578, and 12671164),
the National Key R\&D Program of China (Grant No.~2023YFA1010800),
and the Natural Science Foundation of Hunan Province
(Grant Nos.~2025ZYJ002 and 2025JJ40007).}
\endgroup
\vspace{-0.6cm}
\begin{center}
\begin{minipage}{13cm}
\small\textbf{Abstract}\quad
Let $p\in(1,\infty)$, $p':=p/(p-1)$, and let $T$ be a scalar
Calder\'on--Zygmund operator bounded on $L^2(\mathbb R)$ with a kernel
$K$ satisfying the Dini condition and $K(x,y)=0$ for $x<y$.
For any positive weight $w$ with $[w]_{A_p^\uparrow}<\infty$, we establish
the following sharp mixed $A_p$--$A_\infty$ estimate
\[
 \|T\|_{L^p(w)\to L^p(w)}
 \le C_{p,T}[w]_{A_p^\uparrow}^{1/p}
        \bigl(B_\sigma^{1/p}+B_w^{1/p'}\bigr),
\]
where $\sigma:=w^{-1/(p-1)}$,
$[w]_{A_p^\uparrow}:=\sup_I\langle w\rangle_{I^+}
\langle\sigma\rangle_{I^-}^{p-1}$, $I^+$ and $I^-$ are the
right and left halves of $I$, respectively, and $B_\sigma$
and $B_w$ are the corresponding one-sided Fujii--Wilson constants.
Moreover, for every $p\in(1,\infty)$, a single convolution operator whose
kernel vanishes near the origin shows that each of the three exponents in this estimate is optimal. With the kernel and weight
directions matched, our estimate answers the weighted norm question in
Conjecture~5.1 of Chen, Han, and Lacey. It implies the sharp $A_p^\uparrow$
bound with exponent $\max\{1,1/(p-1)\}$, the scalar estimate recorded as
Conjecture~11.4.1 by Hyt\"onen, van Neerven, Veraar, and Weis. For H\"older
kernels, we further give a representation by causal cancellative shifts
and causal paraproducts.
\end{minipage}
\end{center}

\section{Introduction}

Weighted norm inequalities are a central topic in the theory of singular
integrals. We begin with a brief review of their development. Recall that a nonnegative locally integrable function on
$\mathbb R$ is called a \emph{weight} if it takes values in $(0,\infty)$
almost everywhere. For any $p\in(1,\infty)$, Muckenhoupt
\cite{Muckenhoupt} proved that the Hardy--Littlewood maximal operator is
bounded on $L^p(w)$ if and only if $w$ satisfies the $A_p$ condition
\[
 [w]_{A_p}:=\sup_I\langle w\rangle_I\langle w^{-1/(p-1)}\rangle_I^{p-1}<\infty,
\]
where the supremum is taken over all bounded intervals $I\subset\mathbb R$
and $\langle f\rangle_I:=|I|^{-1}\int_I f(x)\,dx$.
Subsequently, Hunt et al.\ \cite{HMW} proved that the $A_p$ condition
also characterizes the boundedness of the Hilbert transform on $L^p(w)$,
and Coifman and Fefferman \cite{CoifmanFefferman} proved that the $A_p$
condition is sufficient for the boundedness of general
Calder\'on--Zygmund operators on $L^p(w)$.

For any $p\in(1,\infty)$ and $w\in A_p$,
Buckley \cite{Buckley} proved that the operator norm of the
Hardy--Littlewood maximal operator on $L^p(w)$ is bounded by a constant
multiple of $[w]_{A_p}^{1/(p-1)}$, and that the exponent $1/(p-1)$ is
optimal. Such quantitative estimates were also extensively studied for
Calder\'on--Zygmund operators. Petermichl \cite{PetermichlShift}
represented the Hilbert transform as an average of dyadic shifts and,
using this representation, obtained in \cite{PetermichlHilbert} the
quantitative boundedness of the Hilbert transform on $L^p(w)$ with the
optimal dependence $[w]_{A_p}^{\max\{1,1/(p-1)\}}$ on the weight constant;
see also \cite{Vagharshakyan} for such representations of convolution
singular integrals. For general Calder\'on--Zygmund operators, this
dependence on the weight constants was completely settled by Hyt\"onen
\cite{Hytonen}, who proved the linear $A_2$ bound via the random dyadic
representation; the sharp $A_p$ bound then follows from the extrapolation
in \cite{DGPP}. Subsequently, quantitative estimates for dyadic shifts were further
developed (see, for example, \cite{LPR,HPTV}), and alternative proofs via
positive dyadic or sparse domination were also obtained (see, for example,
\cite{LernerA2,LernerSparse,LaceySparse}). Furthermore, Hyt\"onen and
P\'erez \cite{HP}, Lacey \cite{LaceyMixed}, and Hyt\"onen and Lacey
\cite{HL} established the mixed $A_p$--$A_\infty$ estimates, in which part
of the $A_p$ constant is replaced by the Fujii--Wilson $A_\infty$ constant
\cite{Fujii,Wilson}. We refer the reader to \cite{LernerMoen} for more
details and further developments on sharp weighted estimates.

On the other hand, the study of one-sided weights can be traced back to
Sawyer \cite{Sawyer}, who characterized the weighted boundedness of the
one-sided maximal operators by one-sided $A_p$ conditions. This work has
stimulated various further developments, including two-weight estimates
(see, for example, \cite{MOS}), convolution singular integrals (see, for
example, \cite{AFM}), singular integrals on half-lines (see, for example,
\cite{CK}), and estimates under one-sided $C_p$ and generalized
H\"ormander conditions (see, for example,
\cite{RiverosTorre,OneSidedCp,LMRT,LMPR}). The one-sided
$A_\infty$ theory was developed in \cite{MPT}, the mixed estimates for
one-sided maximal operators were obtained in \cite{MT,MRRmax}, and the
reverse H\"older estimates for one-sided weights were studied in
\cite{HagParSa,ParissisRela}. As for the quantitative theory, Chen et
al.\ \cite[Theorem~1.2]{CHL} proved the sharp weak-type and the mixed
strong $L^2$ bounds for one-sided martingale transforms. Lorente et
al.\ \cite[proof of Corollary~13]{LMR} obtained the sharp pure $A_p$
bound for these transforms by applying \cite[Theorem~4.1]{RV}; see also \cite{CLM}. For causal
Calder\'on--Zygmund operators on half spaces, Hyt\"onen and Ros\'en
\cite{HytonenRosen} obtained a pointwise domination by sparse operators
with a causal structure, motivated by maximal regularity estimates for
elliptic equations. As in the two-sided
setting, a fundamental problem is to determine the optimal dependence of
the weighted bounds of one-sided Calder\'on--Zygmund operators on the
corresponding one-sided weight constants. In this direction, Chen et al.\
\cite[Conjecture~5.1]{CHL} formulated a mixed weighted conjecture, and
Hyt\"onen et al.\ \cite[Conjecture~11.4.1]{HNVWIII} recorded the
conjectured sharp pure estimate. More recently, Green, Petrov, and Wick \cite{GPW} studied the quantitative
$A_2$ estimate for one-sided Calder\'on--Zygmund operators with H\"older
kernels.
In this article, we establish sharp mixed $A_p$--$A_\infty$
estimates for one-sided Calder\'on--Zygmund operators with Dini
kernels and deduce the sharp one-sided $A_p$ bound for every
$p\in(1,\infty)$.

Following Green, Petrov, and Wick \cite{GPW}, an operator $T$ is
called an \emph{upward Calder\'on--Zygmund operator} if $T$ is a linear
operator bounded on $L^2(\mathbb R)$ and there exists a function $K$ on
$\{(x,y)\in\mathbb R^2:x\ne y\}$ with $K(x,y)=0$ for any $x<y$ such that
\begin{equation}\label{eq:kernelrep}
 \langle Tf,g\rangle=\int_{\mathbb R}\int_{\mathbb R}
 K(x,y)f(y)\overline{g(x)}\,dy\,dx
\end{equation}
for any bounded compactly supported functions $f$ and $g$ with
$\operatorname{dist}(\operatorname{supp}f,\operatorname{supp}g)>0$.
Throughout this article,
we assume that, for any $x,y\in\mathbb R$ with $x\ne y$ and for any
$h\in\mathbb R$ with $|h|\le |x-y|/2$,
\begin{align}
 |K(x,y)|&\le C_K|x-y|^{-1},\label{eq:size}\\
 |K(x+h,y)-K(x,y)|+|K(x,y+h)-K(x,y)|
 &\le \frac{C_K}{|x-y|}
     \varpi\left(\frac{|h|}{|x-y|}\right),\label{eq:dinismooth}
\end{align}
where $C_K\in(0,\infty)$ and $\varpi:[0,1]\to[0,\infty)$ is a
nondecreasing function with $\varpi(0)=0$. The weighted estimates
in this article use the \emph{Dini condition}
\begin{equation}\label{eq:dinimodulus}
 \int_0^1\varpi(t)\,\frac{dt}{t}<\infty.
\end{equation}
For the representation, we assume the following H\"older estimate on
the same range of $x$, $y$, and $h$:
\begin{equation}\label{eq:smooth}
 |K(x+h,y)-K(x,y)|+|K(x,y+h)-K(x,y)|
 \le C_K|h|^\alpha |x-y|^{-1-\alpha},
\end{equation}
where $\alpha\in(0,1]$.

For any bounded interval $I$, let $I^-$ and $I^+$ denote the left and
the right halves of $I$, respectively. For any weight $w$ and for any
$p\in(1,\infty)$, let $\sigma:=w^{-1/(p-1)}$ and $p':=p/(p-1)$. The
one-sided weight constant for this direction is defined by setting
\begin{equation}\label{eq:pcharacteristic}
 [w]_{A_p^\uparrow}:=\sup_I\langle w\rangle_{I^+} \langle \sigma\rangle_{I^-} ^{p-1},
\end{equation}
where the supremum is taken over all bounded intervals $I\subset\mathbb R$.
We write $w\in A_p^\uparrow$ if $[w]_{A_p^\uparrow}<\infty$. Such a weight
satisfies $\sigma\in L^1_{\mathrm{loc}}(\mathbb R)$, since every bounded
interval lies in a left half whose right half has positive $w$-average.
Since
$\langle w\rangle_{I^+}\langle\sigma\rangle_{I^-}^{p-1}\le
2^p\langle w\rangle_I\langle\sigma\rangle_I^{p-1}$, the classical $A_p$ class
is contained in $A_p^\uparrow$. The inclusion is strict, since
$e^{-x}\in A_p^\uparrow$ lies outside the classical $A_p$ class.

The left and the right one-sided maximal operators $M^-$ and
$M^+$ are defined by setting, for any locally integrable function $f$ on
$\mathbb R$ and $x\in\mathbb R$,
\begin{equation}\label{eq:onesidedmax}
 M^-f(x):=\sup_{h\in(0,\infty)}\frac1h\int_{x-h}^x|f(y)|\,dy
 \qquad\text{and}\qquad
 M^+f(x):=\sup_{h\in(0,\infty)}\frac1h\int_x^{x+h}|f(y)|\,dy .
\end{equation}
For $w\in A_p^\uparrow$, the one-sided Fujii--Wilson constants $B_w$ and
$B_\sigma$ are defined by setting
\begin{equation}\label{eq:Bconstants}
 B_w:=\sup_I\frac{\int_I M^+(w\mathbf1_I)\,dx}{w(I)}
 \qquad\text{and}\qquad
 B_\sigma:=\sup_I\frac{\int_I M^-(\sigma\mathbf1_I)\,dx}{\sigma(I)} ,
\end{equation}
where the suprema are taken over all bounded intervals $I$. These constants
are the one-sided analogues of the Fujii--Wilson $A_\infty$ constant
\cite{Fujii,Wilson}, and they were used by Mart\'in-Reyes and de la Torre
\cite{MT} in the sharp weighted bounds for the one-sided maximal
operators. 

Our first main result is the
following sharp mixed weighted estimate,
which is the one-sided counterpart of the classical
estimates in \cite{HL,HP,LaceyMixed}. 

\begin{theorem}\label{thm:sharpap}
Let $T$ be an upward Calder\'on--Zygmund operator satisfying
\eqref{eq:dinimodulus}, let $p\in(1,\infty)$, and let $w$ be a
weight on ${\mathbb{R}}$ with $[w]_{A_p^\uparrow}<\infty$. Then $T$
extends boundedly to $L^p(w)$ and
\begin{equation}\label{eq:intromixedbound}
 \|T\|_{L^p(w)\to L^p(w)}
 \le C_{p,\varpi}(\|T\|_{2\to2}+C_K)
 [w]_{A_p^\uparrow}^{1/p}(B_\sigma^{1/p}+B_w^{1/p'}),
\end{equation}
where the positive constant $C_{p,\varpi}$ depends only on $p$ and
$\varpi$. In particular,
\begin{equation}\label{eq:introapbound}
 \lVert T\rVert _{L^p(w)\to L^p(w)}
 \le C_{p,\varpi}\bigl(\|T\|_{2\to2}+C_K\bigr)
 [w]_{A_p^\uparrow}^{\max\{1,1/(p-1)\}}.
\end{equation}
Moreover, each exponent in \eqref{eq:intromixedbound} is optimal when
the other two are fixed, and the exponent $\max\{1,1/(p-1)\}$ is optimal
in \eqref{eq:introapbound}.
\end{theorem}

With the kernel and weight directions matched, \eqref{eq:intromixedbound}
answers the weighted norm question in \cite[Conjecture~5.1]{CHL}, with
the exponent of the $A_p$ constant improved from $1$ to $1/p$.
Moreover, \eqref{eq:introapbound} gives the scalar estimate in
\cite[Conjecture~11.4.1]{HNVWIII}. In Remarks~\ref{rem:CHL}
and~\ref{rem:HNVW}, we explain why Theorem~\ref{thm:sharpap} answers these
conjectures.

For any $p\in(1,\infty)$, we prove all the lower bounds in Theorem~\ref{thm:sharpap} by using a single convolution operator with a Lipschitz kernel that vanishes near the origin (see Proposition~\ref{prop:apsharpness}). Using
the same operator, we further determine in Corollary~\ref{cor:mixedpowers}
all the exponents $a,b,c\in[0,\infty)$ for which \eqref{eq:intromixedbound}
holds with the weight factor replaced by
$[w]_{A_p^\uparrow}^a(B_\sigma^b+B_w^c)$.

For one-sided operators on $\mathbb R$ with H\"older kernels and
positive weights on the whole line,
Green, Petrov, and Wick \cite[Theorem~1]{GPW} used the two-weight testing
and the endpoint estimates of Riveros and Vidal \cite{RVendpoint} to prove
the quantitative $A_2$ estimate
\begin{equation}\label{eq:gpw}
 \|T\|_{L^2(w)\to L^2(w)}\lesssim_T
 [w]_{A_2^\uparrow}\bigl[1+\log[w]_{A_2^\uparrow}\bigr].
\end{equation}
They also proved localized estimates with adapted weight classes in
\cite[Sections~6 and~7]{GPW}. When $p=2$, Theorem~\ref{thm:sharpap}
removes the logarithmic factor in \eqref{eq:gpw} for positive weights
on $\mathbb R$ and applies under the Dini condition.

Lerner \cite[Theorem~1.1]{LernerOneSided} and the present authors
independently obtained the sharp $L^p(w)$ bound with the exponent
$\max\{1,1/(p-1)\}$ for one-sided Calder\'on--Zygmund operators with Dini
kernels, together with the optimality of this exponent. Lerner's proof
relies on a one-sided form of sparse domination and the one-sided
extrapolation theorem of Riveros and Vidal \cite{RV}, while our proof is
based on dyadic testing. Note that the characteristic $[w]_{A_p^-}$ in
\cite{LernerOneSided} coincides with our $[w]_{A_p^\uparrow}$.

Another question raised in \cite[p.~244, item~(12)]{CHL} is whether a
one-sided analogue of Hyt\"onen's representation theorem \cite{Hytonen}
holds, that is, whether a one-sided Calder\'on--Zygmund operator can be
represented by dyadic shifts and paraproducts that are also one-sided. 
Recall that Grau de la Herr\'an and Hyt\"onen \cite{GrauHytonen}
obtained dyadic representations for kernels with weaker regularity than
the H\"older continuity. Our second main result is the following 
one-sided dyadic representation for H\"older kernels,
which answers the representation question in
\cite[p.~244, item~(12)]{CHL}, and also gives a second proof of
\eqref{eq:intromixedbound} for H\"older kernels. 

For any dyadic system
$\mathcal D$ and any $b\in\operatorname{BMO}_2$, the \emph{causal
paraproducts} are defined by setting
\begin{equation}\label{eq:causalpara}
 \Pi_b^\uparrow f:=\sum_{Q\in\mathcal D\text{ a right child}}
   \langle b,h_Q\rangle\langle f\rangle_{Q'}h_Q
 \qquad\text{and}\qquad
 \Pi_b^\downarrow f:=\sum_{Q\in\mathcal D\text{ a left child}}
   \langle b,h_Q\rangle\langle f\rangle_{Q'}h_Q ,
\end{equation}
where $h_Q$ is the $L^2$-normalized Haar function of $Q$ and $Q'$ denotes
the sibling of $Q$. We write $\Pi_{b,\omega}^\uparrow$ and
$\Pi_{b,\omega}^\downarrow$ when $\mathcal D$ is the random dyadic system
$\mathcal D^\omega$ of Hyt\"onen \cite{Hytonen}; see
Subsection~\ref{sec:randomcontainment} below.

\begin{theorem}\label{thm:fullrepresentation}
Let $T$ be an upward Calder\'on--Zygmund operator satisfying
\eqref{eq:smooth}, let $\delta\in(0,\alpha)$, and let
$b:=T1$ and
$c:=T^*1$ in $\operatorname{BMO}_2$ modulo constants. Then there exist
normalized causal cancellative shifts $\{S_\omega^{ij}\}_{i,j\in\mathbb N}$
on $\mathcal D^\omega$ (see \eqref{eq:shift}) such that, for any $f,g\in L^2(\mathbb R)$,
\begin{equation}\label{eq:fullrepresentation}
 \langle Tf,g\rangle={\mathbb{E}}_\omega\left\langle\left[
 2\Pi_{b,\omega}^\uparrow+2(\Pi_{c,\omega}^\downarrow)^*
 +C_{\alpha,\delta}\bigl(\|T\|_{2\to2}+C_K\bigr)
 \sum_{i,j\ge1}2^{-\delta\max\{i,j\}}S_\omega^{ij}\right]f,g\right\rangle ,
\end{equation}
where $C_{\alpha,\delta}$ depends only on $\alpha$ and $\delta$. Moreover, for
any $\omega$,
\(\sum_{i,j\ge1}2^{-\delta\max\{i,j\}}\|S_\omega^{ij}\|_{2\to2}<\infty\).
\end{theorem}

A key difficulty in the proof of Theorem~\ref{thm:sharpap}
is that the one-sided weight constants only control the averages from the
left half to the right half of an interval, and hence the two-sided
testing arguments cannot be applied directly. Inspired by the testing
methods for dyadic shifts in \cite{NTV,Vuorinen} and the distribution
arguments in \cite{CHL}, we truncate $T$ so that, for each dyadic
interval, the integration takes place only on its left. Using a corona
decomposition and a Carleson estimate for its stopping intervals,
we obtain the local tests of these truncations with the factor
$([w]_{A_p^\uparrow}B_\sigma)^{1/p}$ (see Lemmas~\ref{lem:dinidensity}
and~\ref{lem:dinilocal}). Since the usual quadratic conditions on the
weights are difficult to use in the one-sided setting, we use quadratic tests instead and
control the averaging operators between adjacent halves by the mixed
maximal estimates in \cite{MT}. Localizing these quadratic tests to the
stopping intervals, we bound the norm $N$ of the truncation by
$C_0X+C_1X^{1-t}N^t$ with $t\in(0,1)$, where
$X:=[w]_{A_p^\uparrow}^{1/p}(B_\sigma^{1/p}+B_w^{1/p'})$, which, together
with the finiteness of $N$, implies $N\lesssim X$ (see
Lemma~\ref{lem:dinicompression} and Theorem~\ref{thm:mixeddyadicp}). To treat Dini kernels, for the Haar intervals of length $2^{-n}h$, where
$h$ is the length in the truncation, we sum separately over the sets of
$n$ on which $\min\{1,\varpi(2^{-n})+2^{-n}\}$ lies in $(2^{-k-1},2^{-k}]$
for $k\in\mathbb Z_+$, which makes all the estimates summable (see
Subsection~\ref{sec:martingale}). To establish the sharpness, we use a
single convolution operator whose kernel is a smoothed one-sided
imaginary power, and test it on two power weights and a step weight (see
Proposition~\ref{prop:apsharpness}).

To obtain Theorem~\ref{thm:fullrepresentation}, we need to
overcome the fact that the Haar expansions in Hyt\"onen's representation
theorem \cite{Hytonen} need not keep the one-sided structure of $T$. We
first subtract the causal paraproducts associated with $T1$ and $T^*1$, so
that, as in \cite{DJ}, the remaining operator $T^0$ satisfies
$T^01=(T^0)^*1=0$. Inspired by \cite{Rychkov,HytLappas,DPWW}, we then
expand $T^0$ via a Calder\'on reproducing formula whose convolution kernels
are supported on the positive half-line; the resulting pairings vanish unless their supports are in the
order allowed by $T^0$, and decay away from the diagonal (see
Lemmas~\ref{lem:causality} and~\ref{lem:AO}). This approach allows us to
place, via random dyadic systems, the two supports in the left and the
right halves of a common dyadic interval, which gives causal shifts with
the decay $2^{-\delta\max\{i,j\}}$ (see
Theorem~\ref{thm:representation}).

The remainder of this article is organized as follows.
In Section~\ref{sec:dyadicoperators}, we introduce the normalized causal
dyadic operators and prove the mixed weighted estimate for them in
Theorem~\ref{thm:mixeddyadicp}; to this end, we establish a Carleson estimate for the stopping intervals of a corona
decomposition in Lemma~\ref{lem:dinidensity}, bound the local tests in
Lemma~\ref{lem:commonlocal}, and bound the operator norm by the quadratic
tests in Lemmas~\ref{lem:pbridge}
and~\ref{lem:dinicompression}. In Section~\ref{sec:dinibounds}, we
truncate $T$ to finitely many dyadic lengths so that, at each point $x$,
the integration takes place on a single interval to the left of $x$, establish the local and the quadratic tests for these
truncations, prove the weighted martingale estimate in
Lemma~\ref{lem:dinibridge}, and then prove the upper bounds in
Theorem~\ref{thm:sharpap}. Section~\ref{sec:representation} is devoted to
the proof of Theorem~\ref{thm:fullrepresentation} via a reproducing
formula with one-sided convolution kernels and the causal paraproducts.
In Section~\ref{sec:sharpness}, using the operators with imaginary powers,
we prove the lower bounds in Theorem~\ref{thm:sharpap} and
Corollary~\ref{cor:mixedpowers}, and then explain why
Theorem~\ref{thm:sharpap} answers the conjectures in \cite{CHL,HNVWIII}.

We end this introduction with some conventions on the notation.
Throughout this article, we work on $\mathbb R$. Let
$\mathbb N:=\{1,2,\ldots\}$ and $\mathbb Z_+:=\mathbb N\cup\{0\}$. For any
measurable set $E\subset\mathbb R$, let $|E|$ denote its Lebesgue measure
and let $\mathbf 1_E$ be its characteristic function. For any bounded
interval $I$ and for any locally integrable function $f$, let
$\langle f\rangle_I:=|I|^{-1}\int_I f(x)\,dx$. For any locally finite
positive measure $\mu$, any bounded interval $Q$, and any function $f$
that is locally integrable with respect to $\mu$, let
\[
 \langle f\rangle_Q^\mu:=
 \begin{cases}
  \dfrac1{\mu(Q)}\displaystyle\int_Q f\,d\mu,&\mu(Q)>0,\\
  0,&\mu(Q)=0,
 \end{cases}
 \qquad\text{and}\qquad
 \Delta_Q^\mu f:=
 \sum_{Q'\in\{Q^-,Q^+\}}
 (\langle f\rangle_{Q'} ^\mu-\langle f\rangle_{Q} ^\mu){\mathbf{1}}_{Q'} .
\]
For a weight $w$ and a set
$E$, we write $w(E):=\int_E w(x)\,dx$. We use inner products linear in the
first argument, that is, $\langle f,g\rangle _\mu:=\int f\overline g\,d\mu$,
and the subscript is omitted when $\mu$ is the Lebesgue measure. All dyadic
intervals are half-open. The symbols $\subset$ and $\supset$ allow equality, while $\subsetneq$ and $\supsetneq$ denote the strict inclusions. For any dyadic system $\mathcal D$ and any $Q\in\mathcal D$, let $Q^{(r)}$ denote the
$r$th ancestor of $Q$ with $Q^{(0)}:=Q$, and let $I\vee J$ denote the least
common ancestor of $I$ and $J$ whenever it exists. We write $I<J$ if the
interior of $I$ lies to the left of the interior of $J$. For any bounded
interval $I$ and any $\lambda\in(0,\infty)$, let $\lambda I$ denote the
interval with the same center as $I$ and length $\lambda|I|$. All Haar functions
are real and normalized in $L^2(\mathbb R)$. The BMO seminorm throughout
this article is
\[
 \lVert b\rVert _{{\operatorname{BMO}_2}}:=\sup_I
 \left(\frac1{|I|}\int_I|b(x)-\langle b\rangle_{I} |^2\,dx\right)^{1/2}.
\]
The symbol $C$ denotes a positive constant which is independent of the
main parameters involved, but may vary from line to line. The notation
$A\lesssim B$ means that $A\le CB$ for some absolute positive constant $C$,
while $A\lesssim_{p}B$ means that the positive constant $C$ depends only on
the displayed parameter $p$; moreover, $A\simeq B$ means
$A\lesssim B\lesssim A$.

\section{Weighted Estimates for Causal Dyadic Operators}\label{sec:dyadicoperators}

This section is devoted to proving the mixed weighted estimate for the causal dyadic operators used in the representation, which is stated in
Theorem~\ref{thm:mixeddyadicp}, and contains six subsections. In
Subsection~\ref{sec:defdyadic}, we introduce the normalized causal dyadic
operators and recall the dyadic Carleson embedding theorem. In
Subsection~\ref{sec:endpoint}, we establish an unweighted endpoint estimate for the maximal truncations. In
Subsection~\ref{sec:testing}, we first obtain a Carleson estimate for the stopping intervals of a corona decomposition and then use it to bound the local tests. In
Subsection~\ref{sec:bridge}, we bound the
$L^p$ norm by the quadratic tests. In Subsection~\ref{sec:quadraticmixed}, we localize the
quadratic tests to the stopping intervals, which bounds the norm by a power of
itself with an exponent less than one. Finally, in Subsection~\ref{sec:mixeddyadic}, we prove
Theorem~\ref{thm:mixeddyadicp}.

\subsection{Normalized Causal Dyadic Operators}\label{sec:defdyadic}

Throughout this section, we fix a dyadic system ${\mathcal{D}}$ and work first with finite families. As in the generalized shift framework in \cite[Sections~3 and~5]{HPTV}, the following class contains both the cancellative shifts and the paraproducts.

\begin{definition}\label{def:dyadicoperator}
Let \(i,j\in\mathbb Z_+\). An operator $S$ is called a \emph{normalized
causal dyadic operator with parameters $(i,j)$} if
\[
 Sf(x)=\sum_{K\in\mathcal F}S_Kf(x)
 \qquad\text{with}\qquad
 S_Kf(x):=\int_{\mathbb R} k_K(x,y)f(y)\,dy,
\]
where $\mathcal F\subset{\mathcal{D}}$ is finite, and the following three
conditions hold:
\begin{enumerate}[(i)]
\item for any $K\in\mathcal F$ and $x,y\in\mathbb R$,
$|k_K(x,y)|\le |K|^{-1}{\mathbf{1}}_{K^+}(x){\mathbf{1}}_{K^-}(y)$;
\item for any $K\in\mathcal F$, $k_K$ is constant in $y$ on each
generation $i+1$ descendant of $K$, and constant in $x$ on each
generation $j+1$ descendant of $K$;
\item for any $\mathcal E\subset\mathcal F$, both $S_{\mathcal E,\#}$ and
$S^*_{\mathcal E,\#}$ have $L^2$ operator norms at most $4$, where
\[
 S_{\mathcal E,\#}f:=
 \sup_{a<b}\left|\sum_{K\in\mathcal E:\,2^a\le |K|<2^b}S_Kf\right|
\]
is the \emph{maximal truncation} of $S_{\mathcal E}:=\sum_{K\in\mathcal E}S_K$,
and
\[
 S^*_{\mathcal E,\#}g:=
 \sup_{a<b}\left|\sum_{K\in\mathcal E:\,2^a\le |K|<2^b}S_K^*g\right|
 \qquad\text{with}\qquad
 S_K^*g(x):=\int_{\mathbb R}\overline{k_K(y,x)}\,g(y)\,dy .
\]
\end{enumerate}
\end{definition}

For any function $f$ on $\mathbb R$ and any set $E\subset\mathbb R$, let
$f_{\mathrm{ref}}(x):=f(-x)$ and $-E:=\{-x:x\in E\}$; for any family
$\mathcal E$ of sets, let $-\mathcal E:=\{-E:E\in\mathcal E\}$. For any
operator $R$ bounded on $L^2(\mathbb R)$, its \emph{reflected adjoint} is
defined by setting $R^{\mathrm{ref}}f:=(R^*f_{\mathrm{ref}})_{\mathrm{ref}}$,
and, for any finite diagonal family $\mathbf R=\{R_\nu\}_\nu$, let
$\mathbf R^{\mathrm{ref}}:=\{R_\nu^{\mathrm{ref}}\}_\nu$. If $R$ has a
kernel $K(x,y)$, then $R^{\mathrm{ref}}$ has the kernel
$\overline{K(-y,-x)}$, which vanishes for $x<y$ whenever $K$ does. By the
change of variables $x\mapsto-x$, for any weights $u$ and $v$ and for any
functions $f$ and $g$,
\begin{equation}\label{eq:refpairing}
 \langle R(uf),vg\rangle
 =\overline{\langle R^{\mathrm{ref}}(v_{\mathrm{ref}}g_{\mathrm{ref}}),
                      u_{\mathrm{ref}}f_{\mathrm{ref}}\rangle},
\end{equation}
and hence, for any $p\in(1,\infty)$,
$\|R(u\cdot)\|_{L^p(u)\to L^p(v)}
=\|R^{\mathrm{ref}}(v_{\mathrm{ref}}\cdot)\|_{L^{p'}(v_{\mathrm{ref}})\to L^{p'}(u_{\mathrm{ref}})}$;
the same holds for finite diagonal families with the $L^p(\cdot\,;\ell^2)$
norms. Let $w\in A_p^\uparrow$ and $\sigma:=w^{-1/(p-1)}$. Then
$\sigma_{\mathrm{ref}}^{-1/(p'-1)}=w_{\mathrm{ref}}$, and, since
$-(I^+)=(-I)^-$ and $M^-(f_{\mathrm{ref}})=(M^+f)_{\mathrm{ref}}$,
\eqref{eq:pcharacteristic} and \eqref{eq:Bconstants} give
\begin{equation}\label{eq:refconstants}
 [\sigma_{\mathrm{ref}}]_{A_{p'}^\uparrow}=[w]_{A_p^\uparrow}^{1/(p-1)},
 \qquad B_{w_{\mathrm{ref}}}=B_w,
 \qquad\text{and}\qquad B_{\sigma_{\mathrm{ref}}}=B_\sigma,
\end{equation}
where $B_{w_{\mathrm{ref}}}$ and $B_{\sigma_{\mathrm{ref}}}$ are defined as
$B_\sigma$ and $B_w$ in \eqref{eq:Bconstants}, respectively, with $\sigma$
and $w$ replaced by $w_{\mathrm{ref}}$ and $\sigma_{\mathrm{ref}}$. Thus,
the replacement of $(p,w,\sigma)$ by $(p',\sigma_{\mathrm{ref}},w_{\mathrm{ref}})$
keeps $[w]_{A_p^\uparrow}^{1/p}$ and interchanges the roles of $B_\sigma$
and $B_w$.

For the operator $S$ in Definition~\ref{def:dyadicoperator}, we have
$S^{\mathrm{ref}}=\sum_{K\in\mathcal F}(S_K)^{\mathrm{ref}}$, and the kernel
$\overline{k_K(-y,-x)}$ of $(S_K)^{\mathrm{ref}}$ vanishes unless
$x\in(-K)^+$ and $y\in(-K)^-$. Hence $S^{\mathrm{ref}}$ is a normalized
causal dyadic operator with parameters $(j,i)$ on the dyadic system
$-\mathcal D$, namely,
$S^{\mathrm{ref}}=\sum_{K'\in-\mathcal F}(S_{-K'})^{\mathrm{ref}}$.

The principal examples of Definition~\ref{def:dyadicoperator} are the
cancellative shifts. For any $i,j\in\mathbb N$, let
\begin{equation}\label{eq:shift}
 S^{ij}f:=\sum_K
 \sum_{\substack{I\subset K^-,\ |I|=2^{-i}|K|\\J\subset K^+,\ |J|=2^{-j}|K|}}
 a_{IJK}\langle f,h_I\rangle h_J
 \qquad\text{with}\qquad |a_{IJK}|\le\frac{\sqrt{|I||J|}}{|K|},
\end{equation}
where $\{h_I\}_I$ are the real Haar functions normalized in Lebesgue
measure, and let $S_K^{ij}$ denote the term with index $K$. For any $K$,
the operator norm of the matrix $\{a_{IJK}\}_{I,J}$ is at most its
Hilbert--Schmidt norm, which, by the coefficient bound in \eqref{eq:shift},
is at most $(\sum_{I,J}|I||J|/|K|^2)^{1/2}=1/2$, where the summation is
taken over the intervals in \eqref{eq:shift}. At fixed complexity, the Haar functions 
in the domain and in the range are orthogonal across $K$. 
For any $\ell\in(0,\infty)$, let $\mathbb E_\ell$ denote the
conditional expectation on the dyadic intervals of length $\ell$. Since each Haar interval 
$J\subset K^+$ with $|J|=2^{-j}|K|$ determines $K=J^{(j)}$, it follows that, for any
subfamily \(\mathcal E\) and any integers $a<b$,
\[
 \sum_{K\in\mathcal E:\,2^a\le|K|<2^b}S_K^{ij}f
 =\bigl(\mathbb E_{2^{a-j-1}}-\mathbb E_{2^{b-j-1}}\bigr)S_{\mathcal E}^{ij}f ,
\]
and hence $S_{\mathcal E,\#}^{ij}f\le2\sup_{\ell}|\mathbb E_\ell S_{\mathcal E}^{ij}f|$.
Using the same identity with $j$ replaced by $i$ for the adjoint and
applying Doob's inequality, we find that, for any subfamily $\mathcal E$
and for any $f\in L^2(\mathbb R)$,
\begin{equation}\label{eq:shiftnormalization}
 \|S_{\mathcal E}^{ij}\|_{2\to2}\le1,\qquad
 \|S_{\mathcal E,\#}^{ij}f\|_2\le4\|f\|_2,\qquad\text{and}\qquad
 \|(S^{ij})^*_{\mathcal E,\#}f\|_2\le4\|f\|_2 .
\end{equation}
Moreover, the kernel of $S_K^{ij}$ is
\[
 k_K(x,y)=\sum_{I,J}a_{IJK}h_J(x)h_I(y),
\]
where the summation is taken over the intervals in \eqref{eq:shift}. For
any fixed $x$ and $y$, the term of $(I,J)$ vanishes unless $y\in I$ and
$x\in J$, and hence at most one term is nonzero. By the coefficient bound
in \eqref{eq:shift} and $|h_I|=|I|^{-1/2}\mathbf1_I$, we find that
\[
 |k_K(x,y)|\le\frac{\sqrt{|I||J|}}{|K|}|I|^{-1/2}|J|^{-1/2}
 \mathbf1_{K^+}(x)\mathbf1_{K^-}(y)
 =|K|^{-1}\mathbf1_{K^+}(x)\mathbf1_{K^-}(y),
\]
which is Definition~\ref{def:dyadicoperator}(i). Since $h_I$ is constant on
each child of $I$, which is a generation $i+1$ descendant of $K$, and
$h_J$ is constant on each child of $J$, which is a generation $j+1$
descendant of $K$, Definition~\ref{def:dyadicoperator}(ii) holds.
Together with \eqref{eq:shiftnormalization}, which gives
Definition~\ref{def:dyadicoperator}(iii), every finite partial sum of a
shift in \eqref{eq:shift} is a normalized causal dyadic operator with
parameters $(i,j)$.

For any locally finite positive measure \(\mu\), the dyadic maximal
operator \(M_\mu^{\mathcal D}\) is defined by setting, for any
\(x\in\mathbb R\),
\[
 M_\mu^{\mathcal D}f(x):=\sup_{I\in\mathcal D:\,I\ni x}\langle |f|\rangle_I^\mu .
\]
We use the following dyadic Carleson embedding theorem for the paraproducts
and the positive causal averaging operators, as in \cite{NTV}; see, for instance,
\cite[Theorem~3.6]{HPTV}.

\begin{lemma}
Let \(\mu\) be a locally finite positive measure and let
\(\{a_J\}_{J\in\mathcal D}\subset[0,\infty)\) satisfy that, for any
\(U\in\mathcal D\), \(\sum_{J\subset U}a_J\le C_\mu\mu(U)\). Then, for
any \(f\in L^2(\mu)\),
\begin{equation}\label{eq:weightedembedding}
 \sum_J a_J|\langle f\rangle_J^\mu|^2
 \le4 C_\mu\|f\|_{L^2(\mu)}^2 .
\end{equation}
\end{lemma}

We also record some elementary properties of the weight constants. Let
$p\in(1,\infty)$ and $w\in A_p^\uparrow$. Then
$\sigma\in L^1_{\mathrm{loc}}(\mathbb R)$. Indeed, any bounded interval
$J$ satisfies $J\subset I^-$ for some bounded interval $I$, and
$\langle w\rangle_{I^+}>0$ since $w>0$ almost everywhere; hence
\[
 \langle\sigma\rangle_{I^-}\le
 \bigl([w]_{A_p^\uparrow}/\langle w\rangle_{I^+}\bigr)^{1/(p-1)}<\infty .
\]
Moreover, by the Lebesgue differentiation theorem, we have
\([w]_{A_p^\uparrow}\ge1\), \(B_\sigma\ge1\), and \(B_w\ge1\).

\subsection{An Unweighted Endpoint Estimate}\label{sec:endpoint}

For any finite sequence $\mathbf c=\{c_\nu\}_\nu$ of complex numbers, let
$|\mathbf c|_{\ell^2}:=(\sum_\nu|c_\nu|^2)^{1/2}$. For any
$p\in[1,\infty]$, any nonnegative locally integrable function $u$, and any finite sequence
$\mathbf g=\{g_\nu\}_\nu$ of functions, let
$\|\mathbf g\|_{L^p(u;\ell^2)}:=\|\,|\mathbf g|_{\ell^2}\|_{L^p(u)}$, where
$|\mathbf g|_{\ell^2}(x):=|\{g_\nu(x)\}_\nu|_{\ell^2}$; when $u\equiv1$, we
write $L^p(\ell^2)$ for $L^p(u;\ell^2)$.
A finite family $\{L_\nu\}_\nu$ of operators is called a \emph{finite
diagonal family} if it acts coordinatewise, that is,
$\{L_\nu\}_\nu\{g_\nu\}_\nu:=\{L_\nu g_\nu\}_\nu$ for any sequence
$\{g_\nu\}_\nu$ of functions. Let $\mathbf S:=\{S_\nu\}_\nu$ be a finite
diagonal family of normalized causal dyadic operators on the same dyadic system and
with the same parameters $(i,j)$, where
$S_\nu=\sum_{K\in\mathcal F_\nu}S_{\nu,K}$ as in
Definition~\ref{def:dyadicoperator}. Let
$\mathcal F:=\bigcup_\nu\mathcal F_\nu$ and $S_{\nu,K}:=0$ for any
$K\in\mathcal F\setminus\mathcal F_\nu$. For any
$\mathbf g=\{g_\nu\}_\nu$, any $K\in\mathcal F$, and any
$\mathcal E\subset\mathcal F$, let
\[
 \mathbf S_K\mathbf g:=\{S_{\nu,K}g_\nu\}_\nu,\qquad
 \mathbf S_{\mathcal E}\mathbf g:=\sum_{K\in\mathcal E}\mathbf S_K\mathbf g,
 \qquad\text{and}\qquad
 \mathbf S_{\mathcal E,\#}\mathbf g(x)
   :=\sup_{a<b}\left|
       \sum_{\substack{K\in\mathcal E\\2^a\le |K|<2^b}}
       \mathbf S_K\mathbf g(x)
      \right|_{\ell^2},
\]
and write $\mathbf S_\#:=\mathbf S_{\mathcal F,\#}$ and
$\mathbf S^*:=\{S_\nu^*\}_\nu$. Thus,
$\mathbf S\mathbf g=\mathbf S_{\mathcal F}\mathbf g$. For any subfamilies $\mathcal E_\nu\subset\mathcal F_\nu$, let
$S_\nu':=\sum_{K\in\mathcal E_\nu}S_{\nu,K}$. Then each $S_\nu'$ is a
normalized causal dyadic operator with parameters $(i,j)$. Indeed,
Definition~\ref{def:dyadicoperator}(i) and~(ii) are conditions on each
single term $S_{\nu,K}$ and hence hold for $K\in\mathcal E_\nu$, and
Definition~\ref{def:dyadicoperator}(iii) for $S_\nu'$ requires the bounds
for the subfamilies of $\mathcal E_\nu$, which are also subfamilies of
$\mathcal F_\nu$. Thus, $\{S_\nu'\}_\nu$ is again a family of the above form.

For any $K\in\mathcal F$, let $k_{\nu,K}$ be the kernel of $S_{\nu,K}$.
Then $\mathbf S_K$ has the diagonal matrix kernel
$\operatorname{diag}\{k_{\nu,K}(x,y)\}_\nu$, whose $\ell^2$ operator norm
is $\max_\nu|k_{\nu,K}(x,y)|$. Hence this kernel satisfies
Definition~\ref{def:dyadicoperator}(i) and~(ii) with the absolute value
replaced by the $\ell^2$ operator norm. Moreover, since the supremum in
$\mathbf S_{\mathcal E,\#}$ is taken over the same pair $(a,b)$ in all the
coordinates, we have, for any $x\in\mathbb R$,
\[
 [\mathbf S_{\mathcal E,\#}\mathbf g(x)]^2
 \le\sum_\nu[S_{\nu,\mathcal E,\#}g_\nu(x)]^2,
\]
where $S_{\nu,\mathcal E,\#}$ denotes the maximal truncation of
$\sum_{K\in\mathcal E}S_{\nu,K}$. Integrating this inequality and using
Definition~\ref{def:dyadicoperator}(iii) in each coordinate, we obtain
\begin{equation}\label{eq:vectormaxL2}
 \|\mathbf S_{\mathcal E,\#}\mathbf g\|_2^2
 \le \sum_\nu\|S_{\nu,\mathcal E,\#}g_\nu\|_2^2
 \le16\|\mathbf g\|_{L^2(\ell^2)}^2.
\end{equation}

Recall that, for scalar shifts, the Calder\'on--Zygmund decomposition
gives the linear dependence on the complexity
\cite[Proposition~5.1]{Hytonen}; see also \cite[Theorem~5.2]{HPTV}. In
the following lemma, we use the same cancellation with vector averages and
apply \eqref{eq:vectormaxL2} to the bounded part of the decomposition.

\begin{lemma}\label{lem:weak}
Let $\mathbf S$ be as above. Then, for any subfamily $\mathcal E$, any
$\mathbf g\in L^1(\ell^2)$, and any $\lambda\in(0,\infty)$,
\[
 |\{\mathbf S_{\mathcal E,\#}\mathbf g>\lambda\}|
 \lesssim (1+i)\lambda^{-1}\|\mathbf g\|_{L^1(\ell^2)},
\quad |\{\mathbf S^{\mathrm{ref}}_{-\mathcal E,\#}\mathbf g>\lambda\}|
 \lesssim (1+j)\lambda^{-1}\|\mathbf g\|_{L^1(\ell^2)} ,
\]
where the implicit positive constant is absolute. 
\end{lemma}

\begin{proof}
Let $\lambda\in(0,\infty)$. Decompose $\mathbf g=\mathbf a+\sum_J\mathbf b_J$
by the dyadic Calder\'on--Zygmund decomposition of $|\mathbf g|_{\ell^2}$
(see, for instance, \cite[Theorem~5.3.1]{Grafakos})
at height $\lambda$ with vector averages on the pairwise disjoint bad
intervals $J$. Let $\Omega:=\bigcup_J J$. Then
\[
 |\Omega|\le\frac{\|\mathbf g\|_{L^1(\ell^2)}}{\lambda},\qquad
 \|\mathbf a\|_{L^2(\ell^2)}^2\le 2\lambda\|\mathbf g\|_{L^1(\ell^2)},
\]
\[
 \sum_J\|\mathbf b_J\|_{L^1(\ell^2)}\le2\|\mathbf g\|_{L^1(\ell^2)},
 \qquad\text{and}\qquad \int_J\mathbf b_J=0.
\]
By \eqref{eq:vectormaxL2} and Chebyshev's inequality, we find that
\[
 |\{\mathbf S_{\mathcal E,\#}\mathbf a>\lambda/2\}|
 \le\frac{4}{\lambda^2}\|\mathbf S_{\mathcal E,\#}\mathbf a\|_2^2
 \le\frac{64}{\lambda^2}\|\mathbf a\|_{L^2(\ell^2)}^2
 \le\frac{128}{\lambda}\|\mathbf g\|_{L^1(\ell^2)} .
\]
We next consider the bad part. Fix $J$ and $K\in\mathcal F$.
The following three cases give no contribution outside $\Omega$.
\begin{enumerate}[(a)]
\item If $K\cap J=\varnothing$, then, by
Definition~\ref{def:dyadicoperator}(i), $k_{\nu,K}(x,y)=0$ for any
$y\in J$, and hence $\mathbf S_K\mathbf b_J=0$.
\item If $K\subset J$, then, by Definition~\ref{def:dyadicoperator}(i),
$\mathbf S_K\mathbf b_J$ is supported in $K^+\subset J\subset\Omega$.
\item If $K=J^{(k)}$ with $k\in\mathbb Z_+$ and $k\ge i+1$, then $J$ is
contained in a generation $i+1$ descendant of $K$, on which, by
Definition~\ref{def:dyadicoperator}(ii), $k_{\nu,K}(x,\cdot)$ is constant
for any $x$. Hence, for any $y_J\in J$,
$\mathbf S_K\mathbf b_J(x)=\{k_{\nu,K}(x,y_J)\int_Jb_{J,\nu}\}_\nu=0$,
where $\mathbf b_J=\{b_{J,\nu}\}_\nu$ and we used $\int_J\mathbf b_J=0$.
\end{enumerate}
Thus, on $\Omega^c$, only the intervals $K=J^{(k)}$ with
$k\in\{1,\ldots,i\}$ contribute to
$\mathbf S_{\mathcal E,\#}(\sum_J\mathbf b_J)$. Moreover, by
Definition~\ref{def:dyadicoperator}(i),
$\|\mathbf S_K\mathbf b_J\|_{L^1(\ell^2)}\le|K|^{-1}|K^+|\|\mathbf b_J\|_{L^1(\ell^2)}
=\frac12\|\mathbf b_J\|_{L^1(\ell^2)}$. Therefore,
\[
 \int_{\Omega^c}\mathbf S_{\mathcal E,\#}\Big(\sum_J\mathbf b_J\Big)
 \le \sum_J\sum_{k=1}^i\|\mathbf S_{J^{(k)}}\mathbf b_J\|_{L^1(\ell^2)}
 \le \frac i2\sum_J\|\mathbf b_J\|_{L^1(\ell^2)}.
\]
This, together with Chebyshev's inequality and the bounds for
$|\{\mathbf S_{\mathcal E,\#}\mathbf a>\lambda/2\}|$ and $|\Omega|$, further
implies that
\[
 |\{\mathbf S_{\mathcal E,\#}\mathbf g>\lambda\}|
 \le\frac{128}{\lambda}\|\mathbf g\|_{L^1(\ell^2)}+|\Omega|
 +\frac2\lambda\int_{\Omega^c}\mathbf S_{\mathcal E,\#}\Big(\sum_J\mathbf b_J\Big)
 \le\frac{129+2i}{\lambda}\|\mathbf g\|_{L^1(\ell^2)} ,
\]
which is the desired estimate. Since $\mathbf S^{\mathrm{ref}}$ is a
finite diagonal family of normalized causal dyadic operators with
parameters $(j,i)$ on $-\mathcal D$, the estimate for
$\mathbf S^{\mathrm{ref}}$ follows from the first one with $i$ replaced by
$j$. This completes the proof of Lemma~\ref{lem:weak}.
\end{proof}

\subsection{A Corona Decomposition and Local Tests}\label{sec:testing}

We begin with a corona decomposition. Let \(u\ge0\) be
locally integrable and let \(\mathcal D_0\subset\mathcal D\) be a finite family such that
\[
 J\in\mathcal D_0\quad\text{whenever } J\in\mathcal D,\ I,I'\in\mathcal D_0,
 \text{ and } I\subset J\subset I' ,
\]
that is, \(\mathcal D_0\) contains every dyadic interval lying between two of
its intervals.
For any $I=[a,a+h)\in\mathcal D_0$, let $L_I$ be an interval with the
endpoints $a-kh$ and $a-lh$, where the integers $k$ and $l$ may depend on
$I$ and satisfy
\( 0\le l<k\le6\) and \(k-l\le3 ;\) 
thus, up to endpoints, $L_I$ is the union of one to three dyadic intervals of length $h$ contained in $(a-6h,a)$. Let
\begin{equation}\label{eq:lagdensity}
 a_I:=\frac{1}{|L_I|}\int_{L_I}u
 \qquad\text{and}\qquad
 s_I:=\frac{1}{|I|}\int_Iu .
\end{equation}
For any \(R\in\mathcal D_0\), let
\[
 \operatorname{ch}_{\mathcal R}(R):=\Bigl\{I\in\mathcal D_0:\ I\text{ is
 maximal among the intervals }I'\subsetneq R\text{ in }\mathcal D_0
 \text{ with }a_{I'}\notin[a_R/2,2a_R]\Bigr\},
\]
and let \(\mathcal R\) be the smallest family that contains all the
maximal intervals of \(\mathcal D_0\) and satisfies
\(\operatorname{ch}_{\mathcal R}(R)\subset\mathcal R\) for any
\(R\in\mathcal R\). The intervals in \(\mathcal R\) are called the
\emph{stopping intervals}. For any \(R\in\mathcal R\), let \(\mathcal T(R)\) be the set of all the intervals \(I\in\mathcal D_0\) with \(I\subset R\) that are not contained in any stopping interval strictly smaller than \(R\). Note that, if \(a_R=0\), then \(a_I=0\) for any \(I\in\mathcal T(R)\).

\begin{lemma}\label{lem:dinidensity}
Let $u$, $\mathcal D_0$, and $\mathcal R$ be as above. Then, for any
$m\in(0,\infty)$ and dyadic interval $P$,
\begin{equation}\label{eq:dinirootpacking}
 \sum_{\substack{R\in\mathcal R,\ R\subset P\\m\le a_R<2m}}
       |R|\lesssim |P|,
\end{equation}
where the implicit positive constant is absolute.
\end{lemma}

\begin{proof}
Fix \(m\in(0,\infty)\) and let \(\phi_m\) be the convex function such that
\[
 \phi_m(0)=0,\qquad
 \phi_m''=m^{-1}\mathbf1_{(0,32m)},\qquad\text{and}\qquad
 \phi_m'(32m)=0 .
\]
Then
\[
 \phi_m(x)=\frac{x^2-64mx}{2m}\quad(x\in[0,32m])
 \qquad\text{and}\qquad
 \phi_m(x)=-512m\quad(x\in[32m,\infty)),
\]
so that \(\phi_m\) is nonincreasing and \(\|\phi_m\|_\infty=512m\).
Let
\[
 \mathcal E_m(P):=
 \bigl\{I\in\mathcal D_0,\ I\subset P\,\colon\,
       |a_I-s_I|\ge m/20,\
       \{a_I,s_I\}\cap[m/2,4m]\ne\varnothing\bigr\}.
\]
We claim that
\begin{equation}\label{eq:dinishiftdiscrepancy}
 \sum_{I\in\mathcal E_m(P)} |I|\lesssim |P|.
\end{equation}
Indeed, for any \(\vartheta\in\{0,1/3\}\), let
\(\mathcal D^\vartheta:=\{2^k([0,1)+n+(-1)^k\vartheta):k,n\in\mathbb Z\}\). For any
bounded interval \(J\), choose \(k\) with \(3|J|<2^k\le6|J|\); since the
points of \(2^k\mathbb Z\cup2^k(\mathbb Z+(-1)^k/3)\) have the spacing at
least \(2^k/3>|J|\), we have \(J\subset Q\) for some \(\vartheta\) and some
\(Q\in\mathcal D^\vartheta\) with \(|Q|=2^k\). For any \(\vartheta\), any
\(Q\in\mathcal D^\vartheta\), and any \(d\in\mathbb N\), let
\[
 G_{Q,d}:=\sum_{\substack{V\subset Q\\|V|=2^{-d}|Q|}}|V|\phi_m(\langle u\rangle_V)
          -|Q|\phi_m(\langle u\rangle_Q)\ \ge0 ,
\]
where \(V\) runs over the intervals of \(\mathcal D^\vartheta\).

Let \(I=[a,a+h)\in\mathcal E_m(P)\). Applying the above to the smallest
interval containing \(I\cup L_I\), whose length lies in \([2h,7h]\), we find
\(\vartheta\) and \(Q\in\mathcal D^\vartheta\) with
\[
 I\cup L_I\subset Q\qquad\text{and}\qquad 6h<|Q|\le42h .
\]
Let \(d\in\{13,\ldots,16\}\) be the smallest integer with
\(2^{-d}|Q|\le2^{-10}h\). We claim that
\begin{equation}\label{eq:Ghlower}
 G_{Q,d}\ge\frac{m|Q|}{252\cdot40^2} .
\end{equation}
Indeed, let \(A_0:=\max\{a_I,s_I\}\) and \(B_0:=\min\{a_I,s_I\}\), and let
\(J_A\) and \(J_B\) be the two intervals among \(L_I\) and \(I\) on which
the averages of \(u\) are \(A_0\) and \(B_0\), respectively, with
\(J_A:=L_I\) if \(a_I=s_I\). Let \(U_A\) be the union of the intervals \(V\)
above that meet \(J_A\) in a set of positive measure, let \(U_B\) be the union
of those contained in \(J_B\), and let \(U_C:=Q\setminus(U_A\cup U_B)\).
Since \(|J_A|,|J_B|\ge h\), we have
\(|U_A|\le(1+2^{-9})|J_A|\) and \(|U_B|\ge(1-2^{-9})|J_B|\), and hence the
averages \(A\) and \(B\) of \(u\) on \(U_A\) and \(U_B\) satisfy
\(A\ge(1-2^{-9})A_0\) and \(B\le(1+2^{-8})B_0\). From this,
\(A_0-B_0\ge m/20\), and \(B_0\le4m\), we deduce that \(B<5m\) and
\[
 A-B\ge(1-2^{-9})(A_0-B_0)-(2^{-8}+2^{-9})B_0
 \ge\frac{511m}{512\cdot20}-\frac{12m}{512}\ge\frac m{40} .
\]
Let \(C\) be the average of \(u\) on \(U_C\), let
\(\theta_X:=|U_X|/|Q|\) and \(y_X:=\min\{X,32m\}\) for
\(X\in\{A,B,C\}\), and let \(\bar y:=\theta_Ay_A+\theta_By_B+\theta_Cy_C\).
Then \(\theta_A\ge1/42\), \(\theta_B\ge1/84\), and
\(\langle u\rangle_Q\ge\bar y\). By Jensen's inequality on \(U_A\), \(U_B\),
and \(U_C\), and since \(\phi_m\) is nonincreasing and equal to
\((x^2-64mx)/(2m)\) on \([0,32m]\), we have
\[
 \frac{G_{Q,d}}{|Q|}
 \ge\sum_{X\in\{A,B,C\}}\theta_X\phi_m(y_X)-\phi_m(\bar y)
 =\sum_{X\in\{A,B,C\}}\frac{\theta_X(y_X-\bar y)^2}{2m}
 \ge\frac{(y_A-y_B)^2}{2m(\theta_A^{-1}+\theta_B^{-1})} ,
\]
which, together with \(\theta_A^{-1}+\theta_B^{-1}\le126\) and
\(y_A-y_B\ge\min\{27m,A-B\}\ge m/40\), proves \eqref{eq:Ghlower}.

Notice that \(Q\subset100P\) and \(|Q|\le42|P|\), and that, for any fixed
\(Q\) and \(d\), the intervals \(I\in\mathcal E_m(P)\) with these \(Q\) and
\(d\) have at most three lengths in \([|Q|/42,|Q|/6)\), and those of each
length are pairwise disjoint. From this and \eqref{eq:Ghlower}, we deduce that
\[
 m\sum_{I\in\mathcal E_m(P)}|I|
 \lesssim\sum_{\vartheta\in\{0,1/3\}}\sum_{d=13}^{16}
   \sum_{\substack{Q\in\mathcal D^\vartheta,\ Q\subset100P\\|Q|\le42|P|}}G_{Q,d} .
\]
To bound the right-hand side, we replace \(u\) by \(u\mathbf1_{100P}\), which
does not change these \(G_{Q,d}\). For any \(\vartheta\in\{0,1/3\}\) and
\(\ell\in2^{\mathbb Z}\), let \(E_\ell^\vartheta\) be the conditional expectation on
the intervals of \(\mathcal D^\vartheta\) of length \(\ell\), and let
\(F_\vartheta(\ell):=\int_{\mathbb R}\phi_m(E_\ell^\vartheta u)\,dx\). By Jensen's
inequality, \(F_\vartheta(\ell/2)\ge F_\vartheta(\ell)\), and
\[
 \sum_{Q\in\mathcal D^\vartheta,\ |Q|=\ell}G_{Q,d}=F_\vartheta(2^{-d}\ell)-F_\vartheta(\ell)
 =\sum_{r=1}^{d}\bigl[F_\vartheta(2^{-r}\ell)-F_\vartheta(2^{1-r}\ell)\bigr].
\]
Moreover, since \(\phi_m(0)=0\), for any \(\ell\le64|P|\), we have
\(|F_\vartheta(\ell)|\le228|P|\,\|\phi_m\|_\infty=228\cdot512\,m|P|\). Summing over
the dyadic \(\ell\le64|P|\), in which each difference
\(F_\vartheta(\ell/2)-F_\vartheta(\ell)\) appears at most \(d\) times, we conclude that the
sum of \(G_{Q,d}\) over \(Q\in\mathcal D^\vartheta\) with \(|Q|\le42|P|\) is at most
\(2\cdot228\cdot512\,d\,m|P|\). This proves
\eqref{eq:dinishiftdiscrepancy}.

We now write \(I_n(x)\)
for the dyadic descendant of \(P\) of depth \(n\) containing \(x\). Let
\(N\) be a depth not less than that of any interval of \(\mathcal D_0\)
contained in \(P\). We start at the first stopping interval contained in \(P\), 
even if \(P\) itself is not a stopping interval. To be precise, let
\[
 \tau_0:=\min\bigl(\{n:0\le n\le N,\ I_n(x)\in\mathcal R\}\cup\{N\}\bigr)
\]
and, for any $j\in\mathbb Z_+$,
\[
 \tau_{j+1}:=\min\bigl(\{n:\tau_j<n\le N,\ I_n(x)\in\mathcal R\}
                       \cup\{N\}\bigr).
\]
Since \(I_n(z)=I_n(x)\) for any \(z\in I_n(x)\), we have
\begin{equation}\label{eq:taulocal}
 \tau_j(z)=\tau_j(x)\qquad\text{for any }z\in I_{\tau_j}(x).
\end{equation}
Write \(s_n(x):=\langle u\rangle_{I_n(x)}\), also when
\(I_n(x)\notin\mathcal D_0\). For any \(a,b\in[0,\infty)\), let
\[
 B_m(b,a):=\phi_m(b)-\phi_m(a)-\phi_m'(a)(b-a).
\]
Fix \(j\in\mathbb Z_+\). By \eqref{eq:taulocal}, the intervals
\(I_{\tau_j}(x)\), \(x\in P\), form a partition of \(P\); on each interval
\(R\) of this partition, \(s_{\tau_j}=s_R\) is constant, and the intervals
\(I_{\tau_{j+1}}(x)\), \(x\in R\), form a partition of \(R\). Since
\(s_{\tau_{j+1}}(x)=s_{I_{\tau_{j+1}}(x)}\) is the average of \(u\) on
\(I_{\tau_{j+1}}(x)\), we have
\(\int_R s_{\tau_{j+1}}\,dx=\int_Ru=|R|s_R\), and hence
\(\int_P(s_{\tau_{j+1}}-s_{\tau_j})\,\phi_m'(s_{\tau_j})\,dx=0\). Therefore,
\[
 \int_P\bigl[\phi_m(s_{\tau_{j+1}})-\phi_m(s_{\tau_j})\bigr]dx
 =\int_PB_m(s_{\tau_{j+1}},s_{\tau_j})\,dx
 \qquad(j\in\mathbb Z_+).
\]
By convexity, \(B_m\ge0\). For any \(x\in P\), if \(R\in\mathcal R\),
\(R'\in\operatorname{ch}_{\mathcal R}(R)\), and \(x\in R'\subset R\subset P\),
then \(R=I_{\tau_j}(x)\) and \(R'=I_{\tau_{j+1}}(x)\) for some \(j\). Thus,
summing over \(j\) and using \(\tau_N=N\), we obtain
\begin{equation}\label{eq:dinirootbregman}
 \int_P \sum_{\substack{R\in\mathcal R,\ R'\in\operatorname{ch}_{\mathcal R}(R)\\x\in R'\subset R\subset P}}
              B_m(s_{R'},s_R)\,dx
 \le \int_P\bigl(\phi_m(s_N)-\phi_m(s_{\tau_0})\bigr)\,dx
 \lesssim m|P|.
\end{equation}

Finally, let \(x\in P\), \(R\in\mathcal R\), and
\(R'\in\operatorname{ch}_{\mathcal R}(R)\) satisfy \(x\in R'\subset R\subset P\)
and \(m\le a_R<2m\).
If \(|a_R-s_R|\ge m/20\), then \(R\in\mathcal E_m(P)\). Otherwise,
\(s_R\in[0.95m,2.05m]\). In this case, if \(|s_{R'}-s_R|\ge m/20\), then
\(B_m(s_{R'},s_R)\gtrsim m\) by the curvature of \(\phi_m\) near \(s_R\);
if \(|s_{R'}-s_R|<m/20\), then \(s_{R'}\in[0.9m,2.1m]\) and
\[
 |a_{R'}-s_{R'}|
 \ge |a_{R'}-a_R|-|s_{R'}-s_R|-|s_R-a_R|
 \ge 2m/5 ,
\]
which implies \(R'\in\mathcal E_m(P)\). Thus, for any \(x\in P\), we have
\[
 \sum_{\substack{R\in\mathcal R,\ x\in R\subset P\\m\le a_R<2m}}1
 \le1+2\sum_{\substack{I\in\mathcal E_m(P)\\x\in I}}1
 +\frac Cm\sum_{\substack{R\in\mathcal R,\ R'\in\operatorname{ch}_{\mathcal R}(R)\\x\in R'\subset R\subset P}}B_m(s_{R'},s_R),
\]
where the term $1$ accounts for the smallest interval of \(\mathcal R\)
containing \(x\), none of whose stopping children contains \(x\). Integrating this over \(P\) and using
\eqref{eq:dinishiftdiscrepancy} and \eqref{eq:dinirootbregman}, we obtain
\eqref{eq:dinirootpacking}. This completes the proof of
Lemma~\ref{lem:dinidensity}.
\end{proof}

Let $m\in(0,\infty)$, let $R\in\mathcal R$ satisfy $m\le a_R<2m$, and let $P\in\mathcal T(R)$. Let $E_P$ be the union of the $L_I$ for all $I\in\mathcal T(R)$ with $I\subset P$. Let $\{V\}$ be the maximal ones among the dyadic intervals forming these sets $L_I$. Then they are pairwise disjoint and
$V\subset13P$. Moreover, if $V\subset L_I$, then $a_I\le2a_R<4m$ and
$|L_I|\le3|V|$, and hence $\int_Vu\le a_I|L_I|\le12m|V|$. Therefore,
\begin{equation}\label{eq:localsourcemass}
 \int_{E_P}u=\sum_V\int_Vu\le12m\sum_V|V|\le156\,m|P|.
\end{equation}

We next present the common local estimate. Let $\mathcal D_0$ be as in
Lemma~\ref{lem:dinidensity}, and assume that $\mathcal D_0$ has exactly one
maximal interval, which is denoted by $D$; let $\mathcal H$ be a finite-dimensional Hilbert space, and let $\{\boldsymbol\phi_I\}_I$ be $\mathcal H$-valued functions such that each $\boldsymbol\phi_I$ is supported in $I$. For any $R\in\mathcal R$ and any $P,I\in\mathcal T(R)$ with $I\subset P$, let
\begin{equation}\label{eq:prefixdef}
 \mathbf A_{P,I}:=\sum_{I\subset J\subset P}\boldsymbol\phi_J
 \qquad\text{and}\qquad
 \mathbf A_P^*(x):=\sup_{\substack{I\ni x,\ I\subset P\\I\in\mathcal T(R)}}
                         \|\mathbf A_{P,I}(x)\|_{\mathcal H},
\end{equation}
where the supremum is zero off $P$. Let
\[
 Y_R:=\sup_{\substack{I,I'\in\mathcal T(R)\\I\subset I'}}
       \Bigl\|\sum_{I\subset J\subset I'}\boldsymbol\phi_J\Bigr\|_{\mathcal H}
 \qquad\text{and}\qquad
 Y:=\sup_{\substack{I,I'\in\mathcal D_0\\I\subset I'}}
       \Bigl\|\sum_{I\subset J\subset I'}\boldsymbol\phi_J\Bigr\|_{\mathcal H} ,
\]
where the summations are taken over $J\in\mathcal D_0$.

\begin{lemma}\label{lem:commonlocal}
Let $p\in(1,\infty)$, $w\in A_p^\uparrow$, $\sigma:=w^{-1/(p-1)}$,
$A:=[w]_{A_p^\uparrow}$, and let $u:=\sigma\mathbf1_D$ in
Lemma~\ref{lem:dinidensity} with $a_I$ as in \eqref{eq:lagdensity}. Let
$\{\boldsymbol\phi_I\}_I$ be as above, with $\mathbf A_{P,I}$ and $\mathbf A_P^*$ as in
\eqref{eq:prefixdef}, and with $\|\boldsymbol\phi_I\|_{L^\infty(\mathcal H)}\le C_0 a_I$ for some
$C_0\in[0,\infty)$. Assume that there exist $C_1,C_2\in[0,\infty)$ such
that, for any $m\in(0,\infty)$, any $R\in\mathcal R$ satisfying $m\le a_R<2m$, and any $P,I\in\mathcal T(R)$ with $I\subset P$,
\begin{equation}\label{eq:commonprefix}
 |\{\mathbf A_P^*>\lambda m\}|\le C_1\lambda^{-1}|P|
 \quad(\lambda\in(0,\infty))
 \qquad\text{and}\qquad \operatorname*{ess\,sup}_{x,z\in I}
     \|\mathbf A_{P,I}(x)-\mathbf A_{P,I}(z)\|_{\mathcal H}\le C_2m .
\end{equation}
Then
\[
 \|Y\|_{L^p(w)}\le C_p(1+C_0+C_1+C_2)(A B_\sigma\sigma(D))^{1/p},
\]
where the positive constant $C_p$ depends only on $p$.
\end{lemma}

\begin{proof}
Dividing all the $\boldsymbol\phi_I$ by $1+C_0+C_1+C_2$, we may assume that the constants in the hypotheses are absolute. The stopping intervals $R$ with $a_R=0$ contribute zero. Fix $R\in\mathcal R$ with $m\le a_R<2m$; then $m/2\le a_I\le4m$ for any $I\in\mathcal T(R)$. Choose an absolute positive constant \(C_3\) sufficiently large. For any \(P\in\mathcal T(R)\) and for any \(s\in(0,\infty)\), let \(\mathcal C(P,s)\) be the collection of all the maximal intervals \(I\in\mathcal T(R)\) with \(I\subset P\) satisfying
\[
 \operatorname*{ess\,sup}_{x\in I}\|\mathbf A_{P,I}(x)\|_{\mathcal H}>sm .
\]
Note that, in the definition of \(\mathcal C(P,s)\), the intervals \(I\) range over all of \(\mathcal T(R)\), including those with \(\boldsymbol\phi_I=0\). By \eqref{eq:commonprefix}, we find that
\[
 \bigcup_{I\in\mathcal C(P,s)}I\subset\{\mathbf A_P^*>(s-C)m\}
 \quad\text{up to null sets}.
\]
Let \(\mathcal C(P):=\mathcal C(P,C_3)\). By the weak estimate in
\eqref{eq:commonprefix} with \(\lambda:=C_3-C\ge4C_1\), we have
\(\sum_{I\in\mathcal C(P)}|I|\le|P|/4\). Moreover, for any
\(I\in\mathcal C(P)\), we have
\begin{equation}\label{eq:selectedbound}
 \operatorname*{ess\,sup}_{x\in I}\|\mathbf A_{P,I}(x)\|_{\mathcal H}
     \le C_3m+\|\boldsymbol\phi_I\|_{L^\infty(\mathcal H)}
     \le (C_3+C)m ,
\end{equation}
where we used \(\|\boldsymbol\phi_I\|_{L^\infty(\mathcal H)}\le C_0a_I\le4m\).
Indeed, if \(I\ne P\), then its parent \(\widehat I\) lies in \(\mathcal
T(R)\) and is not selected, so that
\(\operatorname*{ess\,sup}\|\mathbf A_{P,\widehat I}\|_{\mathcal H}\le C_3m\)
and \(\mathbf A_{P,I}=\mathbf A_{P,\widehat I}+\boldsymbol\phi_I\) on \(I\);
if \(I=P\), then \(\mathbf A_{P,P}=\boldsymbol\phi_P\).

We now iterate this selection. Let \(\mathcal C_1:=\mathcal C(R)\) and,
for any \(n\in\mathbb N\), let \(\mathcal C_{n+1}\) be the union of
\(\mathcal C(P')\) over all the intervals \(P'\in\mathcal T(R)\) that are
children of some \(I\in\mathcal C_n\). Let
\(\mathcal O_n:=\bigcup_{I\in\mathcal C_n}I\). Since every interval of
\(\mathcal C_{n+1}\) is contained in an interval of \(\mathcal C_n\) and
\(\sum_{I\in\mathcal C(P')}|I|\le|P'|/4\), we have
\(\mathcal O_{n+1}\subset\mathcal O_n\) and
\(|\mathcal O_{n+1}|\le|\mathcal O_n|/4\), and hence
\(|\mathcal O_n|\le4^{-n}|R|\) for any \(n\in\mathbb N\).

Let \(J\in\mathcal T(R)\) and \(x\in J\). Let
\(I_1\supsetneq\cdots\supsetneq I_k\) be all the selected intervals
containing \(J\), where \(I_\ell\in\mathcal C_\ell\), and let \(P_1:=R\)
and, for any \(\ell\in\{1,\ldots,k\}\), let \(P_{\ell+1}\) be the child of
\(I_\ell\) containing \(J\) when \(J\subsetneq I_\ell\). The chains
from \(I_\ell\) to \(P_\ell\), together with the residual chain if
nonempty, form a disjoint partition of the chain from \(J\) to \(R\).
Thus,
\[
 \mathbf A_{R,J}(x)
   =\sum_{\ell=1}^k \mathbf A_{P_\ell,I_\ell}(x)+\mathbf T_J(x),
 \qquad
 \mathbf T_J:=
 \begin{cases}
  0,&k\ge1\text{ and }J=I_k,\\
  \mathbf A_{P_{k+1},J},&\text{otherwise}.
 \end{cases}
\]
If \(k=0\), then \(P_1=R\) and \(\mathbf T_J=\mathbf A_{R,J}\).
Whenever the residual chain is nonempty, no interval of
\(\mathcal C(P_{k+1})\) contains \(J\), and hence
\(\|\mathbf T_J(x)\|_{\mathcal H}\le C_3m\) for almost every \(x\in J\). If
\(x\notin\mathcal O_n\), then \(k\le n-1\). Thus, by
\eqref{eq:selectedbound}, up to null sets,
\begin{gather*}
 \mathbf A_R^*(x)\le(n-1)(C_3+C)m+C_3m\qquad(x\notin\mathcal O_n),\\
 \{\mathbf A_R^*>n(C_3+C)m\}\subset\mathcal O_n .
\end{gather*}

Each selected interval belongs to \(\mathcal T(R)\). For any such interval \(I=[a,a+h)\), let \(Q:=(a-6h,a+6h)\). Then \(L_I\subset Q^-\),
\(I\subset Q^+\), \(u\le\sigma\), \(|L_I|\ge h\), and \(a_I\ge m/2\), and
hence the definition of \(A\) yields
\begin{equation}\label{eq:blockweight}
 w(I)\le6h\langle w\rangle_{Q^+}
 \le6hA\langle\sigma\rangle_{Q^-}^{1-p}
 \le6hA\Bigl(\frac{a_I|L_I|}{6h}\Bigr)^{1-p}
 \le 12^{p}Am^{1-p}|I|.
\end{equation}
For a sum in the supremum defining \(Y_R(x)\), indexed by
\(I\subset I'\), discard the rows whose intervals do not contain \(x\).
If any rows remain, let \(J_x\) be the smallest of their intervals.
Their sum at \(x\) is
\[
 \mathbf A_{R,J_x}(x)-\mathbf A_{R,\operatorname{par}I'}(x),
\]
where the second term is zero when \(I'=R\). Thus
\(Y_R\le 2\mathbf A_R^*\), and, for any \(t\in(0,\infty)\),
\[
 \{Y_R>tm\}\subset\bigcup_{I\in\mathcal C(R,t/2)}I
 \subset\{\mathbf A_R^*>(t/2-C)m\}
 \quad\text{up to null sets}.
\]
These intervals are pairwise disjoint and each of them satisfies
\eqref{eq:blockweight}. Thus, letting \(n_t:=\lfloor(t/2-C)/(C_3+C)\rfloor\),
we find that
\[
 w\{Y_R>tm\}\le\sum_{I\in\mathcal C(R,t/2)}w(I)
 \lesssim_pAm^{1-p}|\{\mathbf A_R^*>(t/2-C)m\}|
 \le Am^{1-p}|\mathcal O_{n_t}|\le Am^{1-p}4^{-n_t}|R|
\]
whenever \(n_t\ge1\), while \(w\{Y_R>tm\}\le w(R)\lesssim_pAm^{1-p}|R|\) by
\eqref{eq:blockweight} with \(I:=R\). Therefore,
\begin{equation}\label{eq:diniblocktail}
 w\{Y_R>tm\}\lesssim_p
       A m^{1-p}e^{-ct}|R|,\qquad t\in(0,\infty),
\end{equation}
where $c$ is an absolute positive constant.

For any positive dyadic number \(m\), let
\(\mathcal R_m:=\{R\in\mathcal R\colon m\le a_R<2m\}\),
\[
 N_m:=\sum_{R\in\mathcal R_m}\mathbf1_R,\qquad\text{and}\qquad
 Z_m:=m^{-1}\sum_{R\in\mathcal R_m}Y_R.
\]
We claim that the Carleson estimate \eqref{eq:dinirootpacking} gives
\begin{equation}\label{eq:Nmtail}
 |\{N_m>t\}|\le2e^{-ct}\sum_{R\in\mathcal R_m}|R|\qquad(t\in(0,\infty)).
\end{equation}
Let \(C_{\mathrm{pack}}\) be the positive constant in
\eqref{eq:dinirootpacking}, and fix an integer \(L\ge2C_{\mathrm{pack}}\).
For any \(Q\in\mathcal R_m\), let
\[
 \mathcal N(Q):=\Bigl\{Q'\in\mathcal R_m:\
   \#\{Q''\in\mathcal R_m:\ Q'\subset Q''\subsetneq Q\}=L\Bigr\}.
\]
The intervals in \(\mathcal N(Q)\) are pairwise disjoint, since two nested
intervals of \(\mathcal R_m\) inside \(Q\) give different counts. For any
\(Q'\in\mathcal N(Q)\), exactly \(L\) intervals \(Q''\in\mathcal R_m\)
satisfy \(Q'\subset Q''\subsetneq Q\). Hence, by \eqref{eq:dinirootpacking},
\[
 L\sum_{Q'\in\mathcal N(Q)}|Q'|
 =\sum_{\substack{Q''\in\mathcal R_m\\Q''\subsetneq Q}}
    \sum_{\substack{Q'\in\mathcal N(Q)\\Q'\subset Q''}}|Q'|
 \le\sum_{\substack{Q''\in\mathcal R_m\\Q''\subsetneq Q}}|Q''|
 \le C_{\mathrm{pack}}|Q| ,
\]
that is, \(\sum_{Q'\in\mathcal N(Q)}|Q'|\le|Q|/2\). Let \(\mathcal N^0\) be
the family of the maximal intervals of \(\mathcal R_m\) and, for any
\(k\in\mathbb N\), let \(\mathcal N^k:=\bigcup_{Q\in\mathcal N^{k-1}}\mathcal N(Q)\).
Then \(|\bigcup\mathcal N^k|\le2^{-k}\sum_{R\in\mathcal R_m}|R|\). If
\(N_m(x)>kL\), then the intervals of \(\mathcal R_m\) containing \(x\) form
a chain with more than \(kL\) elements, and its \((jL+1)\)th element from
the top belongs to \(\mathcal N^j\) for any \(j\in\{0,\ldots,k\}\). Hence
\(\{N_m>kL\}\subset\bigcup\mathcal N^k\), which gives \eqref{eq:Nmtail}
with \(c:=(\log2)/L\).
Moreover, \(\{N_m>t\}=\bigcup_{Q\in\mathcal S_t}Q\) for a family
\(\mathcal S_t\subset\mathcal R_m\) of pairwise disjoint maximal intervals. 
Applying \eqref{eq:blockweight}, we obtain
\[
 w\{N_m>t\}=\sum_{Q\in\mathcal S_t}w(Q)\lesssim_pAm^{1-p}|\{N_m>t\}|
 \lesssim Am^{1-p}e^{-ct}\sum_{R\in\mathcal R_m}|R| .
\]
Since \(Y_R\) vanishes outside \(R\), the sum defining \(Z_m(x)\) has at
most \(N_m(x)\) nonzero terms, and hence \(Z_m(x)\le t\) whenever
\(N_m(x)\le\sqrt t\) and \(Y_R(x)\le m\sqrt t\) for any \(R\in\mathcal R_m\).
Combining this, \eqref{eq:diniblocktail}, and the resulting inclusion
\[
 \{Z_m>t\}\subset\{N_m>\sqrt t\}
      \cup\bigcup_{R\in\mathcal R_m}\{Y_R>m\sqrt t\},
\]
we conclude that
\[
 w\{Z_m>t\}\lesssim_p
       A m^{1-p}e^{-c\sqrt t}\sum_{R\in\mathcal R_m}|R|.
\]

Each partial sum in the definition of \(Y\) splits into partial sums in the definitions of \(Y_R\), and hence \(Y\le\sum_m mZ_m\). For any
finite set \(\mathcal M\) of positive dyadic numbers, we have
\((\sum_{m\in\mathcal M}m)^p\le(2\max\mathcal M)^p\le2^p\sum_{m\in\mathcal M}m^p\).
Using this at each level \(t\) and applying Minkowski's inequality, we find
that
\begin{align*}
 \left\|\sum_m mZ_m\right\|_{L^p(w)}
 &\le\int_0^\infty
        \left\|\sum_m m\mathbf1_{\{Z_m>t\}}\right\|_{L^p(w)}\,dt
 \le2\int_0^\infty\Bigl(\sum_m m^p\,w\{Z_m>t\}\Bigr)^{1/p}\,dt\\
 &\lesssim_p\int_0^\infty e^{-c\sqrt t/p}\,dt
        \left(A\sum_m m\sum_{R\in\mathcal R_m}|R|\right)^{1/p}
 \lesssim_p\left(A\sum_m m\sum_{R\in\mathcal R_m}|R|\right)^{1/p}.
\end{align*}
For any \(R=[a,a+h)\in\mathcal R_m\) and \(x\in R\), we have
\(L_R\subset(a-6h,x)\) and \(x-(a-6h)\le7h\), and hence, by \eqref{eq:onesidedmax},
\[
 M^-u(x)\ge\frac1{7h}\int_{L_R}u\ge\frac{a_R}7\ge\frac m7 .
\]
Applying \eqref{eq:dinirootpacking} to the maximal intervals of
\(\mathcal R_m\) and summing over \(m\), we obtain
\[
 \sum_m m\sum_{R\in\mathcal R_m}|R|
 \lesssim \sum_m m\,|D\cap\{M^-u\ge m/7\}|
 \lesssim\int_D M^-u\le B_\sigma\sigma(D),
\]
where the last inequality follows from \eqref{eq:Bconstants} and
\(u=\sigma\mathbf1_D\). Combining the last two estimates, we obtain the desired estimate for $Y$.
This completes the proof of Lemma~\ref{lem:commonlocal}.
\end{proof}

The following application of Lemma~\ref{lem:commonlocal} gives the local
tests for shifts and the positive causal averaging operators.

\begin{lemma}\label{lem:vectorlocal}
Let $p\in(1,\infty)$, $w\in A_p^\uparrow$, $\sigma:=w^{-1/(p-1)}$, and let $\mathbf S$ be a finite diagonal family
of normalized causal dyadic operators with parameters $(i,j)$. Then, for
any $D\in\mathcal D$ and for any $\mathbf f$ supported in $D$,
\begin{equation}\label{eq:vectorlocal}
 \|\mathbf1_D\mathbf S_{\#}(\sigma\mathbf f)\|_{L^p(w)}
 \lesssim_p (1+i+j)([w]_{A_p^\uparrow}B_\sigma)^{1/p}\sigma(D)^{1/p}
                   \|\mathbf f\|_{L^\infty(\sigma;\ell^2)},
\end{equation}
where the implicit positive constant depends only on $p$. Moreover, for any $\mathbf g$ supported in $-D$,
\[
 \|\mathbf1_{-D}\mathbf S^{\mathrm{ref}}_{\#}(w_{\mathrm{ref}}\mathbf g)\|_{L^{p'}(\sigma_{\mathrm{ref}})}
 \lesssim_p (1+i+j)[w]_{A_p^\uparrow}^{1/p}B_w^{1/p'}w(D)^{1/p'}
                   \|\mathbf g\|_{L^\infty(w_{\mathrm{ref}};\ell^2)} .
\]
\end{lemma}

\begin{proof}
We may assume that $\|\mathbf f\|_{L^\infty(\sigma;\ell^2)}\le1$. Since
$\mathbf1_D\mathbf S_K(\sigma\mathbf f\mathbf1_D)=0$ for any $K\not\subset D$,
it suffices to consider the family
\(\mathcal F_D:=\{K\in\mathcal F:K\subset D\}\). If
\(\mathcal F_D=\varnothing\), then the desired bound holds trivially.
Otherwise, let \(\ell:=\min_{K\in\mathcal F_D}|K^+|\) and
\(\mathcal D_0:=\{I\in\mathcal D:I\subset D,\ |I|\ge\ell\}\). Let
\(u:=\sigma\mathbf1_D\), and, for any \(I=[a,a+h)\in\mathcal D_0\), including
the intervals without an operator term, let
\[
 L_I:=[a-h,a)\qquad\text{and}\qquad a_I:=\langle u\rangle_{L_I} .
\]
Moreover, for any \(I\in\mathcal D_0\), let
\(\boldsymbol\phi_I:=\mathbf S_K(\sigma\mathbf f)\) if \(I=K^+\) for some
\(K\in\mathcal F_D\), and \(\boldsymbol\phi_I:=0\) otherwise. For the nonzero terms, \(L_I=K^-\subset D\),
and Definition~\ref{def:dyadicoperator}(i) gives
\[
 |\boldsymbol\phi_I|_{\ell^2}
 \le \frac{1}{|K|}\int_{K^-}\sigma|\mathbf f|_{\ell^2}
 \le \frac{1}{2}a_I .
\]
The same bound holds for the zero terms. We apply Lemma~\ref{lem:dinidensity}
to \(\mathcal D_0\) with the above choice of \(u\).

Fix $m\in(0,\infty)$, $R\in\mathcal R$ with $m\le a_R<2m$, and
$P\in\mathcal T(R)$, and let
$\mathcal E:=\{K\in\mathcal F_D:\ K^+\in\mathcal T(R),\ K^+\subset P\}$.
For any $K\in\mathcal E$, we have $K^-=L_{K^+}\subset E_P$, where $E_P$ is
as in \eqref{eq:localsourcemass}, and hence
$\boldsymbol\phi_{K^+}=\mathbf S_K(\sigma\mathbf f\mathbf1_{E_P})$. Let
$I\in\mathcal T(R)$ with $I\subset P$ and $x\in I$. Since every $J\in\mathcal D$
with $I\subset J\subset P$ lies in $\mathcal T(R)$, $\mathbf S_K(\cdot)(x)=0$
unless $x\in K^+$, and $|K|=2|K^+|$, we obtain
\[
 \mathbf A_{P,I}(x)
 =\sum_{\substack{K\in\mathcal E\\2|I|\le|K|\le2|P|}}
   \mathbf S_K(\sigma\mathbf f\mathbf1_{E_P})(x),
 \qquad\text{and hence}\qquad
 \mathbf A_P^*\le\mathbf S_{\mathcal E,\#}(\sigma\mathbf f\mathbf1_{E_P}).
\]
Since $|\mathbf f|_{\ell^2}\le1$ and $\mathbf f$ is supported in $D$, we
have $\sigma|\mathbf f|_{\ell^2}\mathbf1_{E_P}\le u\mathbf1_{E_P}$. By
Lemma~\ref{lem:weak} and \eqref{eq:localsourcemass}, for any
$\lambda\in(0,\infty)$,
\[
 |\{\mathbf A_P^*>\lambda m\}|
 \lesssim\frac{1+i}{\lambda m}\int_{E_P}u
 \lesssim\frac{1+i}{\lambda}|P|,
\]
which is the first estimate in \eqref{eq:commonprefix} with $C_1\lesssim1+i$. On $I$, by Definition~\ref{def:dyadicoperator}(ii), the term $\boldsymbol\phi_J$ with $J\supset I$ is constant if $|J|\ge 2^j|I|$. The remaining $J$ satisfy
$|I|\le|J|<2^j|I|$, so there are at most $j$ of them, and each of them is
bounded by $a_J/2\le2m$. Hence
\[
 \operatorname*{ess\,sup}_{x,z\in I}\|\mathbf A_{P,I}(x)-\mathbf A_{P,I}(z)\|
 \le4jm ,
\]
that is, the second estimate in \eqref{eq:commonprefix} holds with
$C_2\le4j$. Applying
Lemma~\ref{lem:commonlocal}, we obtain \eqref{eq:vectorlocal}. The last estimate follows by
applying \eqref{eq:vectorlocal} to $\mathbf S^{\mathrm{ref}}$, which has
parameters $(j,i)$ on $-\mathcal D$, with $(p,w,\sigma,D)$ replaced by
$(p',\sigma_{\mathrm{ref}},w_{\mathrm{ref}},-D)$, and using
\eqref{eq:refconstants} and $w_{\mathrm{ref}}(-D)=w(D)$. This
completes the proof of Lemma~\ref{lem:vectorlocal}.
\end{proof}

\subsection{Quadratic Testing and the \texorpdfstring{$L^p$}{Lp} Norm}\label{sec:bridge}

Let $\mathbf L:=\{L_i\}_i$ be a finite diagonal family on a common
dyadic system, $q\in(1,\infty)$, and $u$ and $v$ be two weights. The
\emph{quadratic testing constant} $\mathcal Q_q(\mathbf L;u,v)$ is defined
to be the smallest constant such that, for any finitely supported
coefficients $\{a_{i,Q}\}_{i,Q}$,
\begin{equation}\label{eq:quadraticlocal}
 \left\|\left(\sum_{i,Q}|a_{i,Q}|^2
       |\mathbf1_Q L_i(u\mathbf1_Q)|^2\right)^{1/2}\right\|_{L^q(v)}
 \le \mathcal Q_q(\mathbf L;u,v)
 \left\|\left(\sum_{i,Q}|a_{i,Q}|^2\mathbf1_Q\right)^{1/2}\right\|_{L^q(u)} .
\end{equation}
Quadratic tests of this form were used by Vuorinen
\cite[Theorems~5.1 and~5.4]{Vuorinen} for dyadic shifts. For a single operator $L$, we write
$\mathcal Q_q(L;u,v):=\mathcal Q_q(\{L\};u,v)$. Since
\(L_i^{\mathrm{ref}}(u_{\mathrm{ref}}\mathbf1_{-Q})=(L_i^*(u\mathbf1_Q))_{\mathrm{ref}}\),
the change of variables \(x\mapsto-x\) gives
\begin{equation}\label{eq:reftest}
 \mathcal Q_q(\mathbf L^{\mathrm{ref}};u_{\mathrm{ref}},v_{\mathrm{ref}})
 =\mathcal Q_q(\mathbf L^*;u,v),
\end{equation}
where the constant on the left-hand side is defined on \(-\mathcal D\).

Let \(p\in(1,\infty)\), \(w\in A_p^\uparrow\), \(\sigma:=w^{-1/(p-1)}\), and
\(A:=[w]_{A_p^\uparrow}\). For the Lebesgue measure, Mart\'in-Reyes and de
la Torre \cite{MT} used equal adjacent halves in their $A_p^\pm$
constants. In their notation, we have
\[
 [w(-\cdot)]_{A_p^+}=A,\qquad [\sigma]_{A_{p'}^+}=A^{1/(p-1)},
 \qquad [\sigma(-\cdot)]_{A_\infty^-}=B_\sigma,\qquad\text{and}\qquad
 [w]_{A_\infty^-}=B_w,
\]
where \(A_\infty^-\) is defined via \(M^+\). By Jensen's inequality, we
find that \([v]_{A_{\infty,\exp}^-}\le [v]_{A_q^-}\) for any \(q\in(1,\infty)\).
From this and \cite[Theorem~3.3(b)]{MT}, it follows that both
Fujii--Wilson constants are finite. Let
\begin{equation}\label{eq:Xfactors}
 X_f:=A^{1/p}B_\sigma^{1/p},\qquad X_d:=A^{1/p}B_w^{1/p'},
 \qquad\text{and}\qquad X:=X_f+X_d.
\end{equation}
Applying \cite[Theorem~1.9]{MT} to \(w(-\cdot)\) at \(p\) and to \(\sigma\)
at \(p'\), we obtain, for any \(f\in L^p(\sigma)\) and
\(g\in L^{p'}(w)\),
\begin{equation}\label{eq:dinimixedmax}
 \|M^-(\sigma f)\|_{L^p(w)}\lesssim_p X_f\|f\|_{L^p(\sigma)}
 \qquad\text{and}\qquad
 \|M^+(wg)\|_{L^{p'}(\sigma)}\lesssim_p X_d\|g\|_{L^{p'}(w)}.
\end{equation}
Applying the same comparison to \(\sigma(-\cdot)\) at \(p'\) and to \(w\) at
\(p\), we also obtain
\begin{equation}\label{eq:FWcharacteristics}
 B_\sigma\le eA^{1/(p-1)}\qquad\text{and}\qquad B_w\le eA .
\end{equation}

To cover both the halves of dyadic intervals and the separated intervals in Section~\ref{sec:dinibounds},
let $\{(J_\gamma,I_\gamma)\}_\gamma$ be ordered pairs of intervals such that
$J_\gamma<I_\gamma$ and
$|J_\gamma|\simeq|I_\gamma|\simeq\operatorname{diam}(J_\gamma\cup I_\gamma)$
with fixed implicit positive constants. For the pair $(J_\gamma,I_\gamma)=(K^-,K^+)$, we write
$E_Ku:=\mathbf1_{K^+}\langle\sigma u\rangle_{K^-}$. For any $\gamma$, let
\[
 E_\gamma u:=\mathbf1_{I_\gamma}\langle \sigma u\rangle_{J_\gamma}
 \qquad\text{and}\qquad
 E_\gamma^\dagger v:=
 \frac{|I_\gamma|}{|J_\gamma|}
 \mathbf1_{J_\gamma}\langle wv\rangle_{I_\gamma}.
\]
Then, for any locally integrable functions $u$ and $v$,
\[
 \langle E_\gamma u,v\rangle_w
 =\langle\sigma u\rangle_{J_\gamma}\int_{I_\gamma}\overline v\,w
 =\langle u,E_\gamma^\dagger v\rangle_\sigma ,
\]
where $\langle\cdot,\cdot\rangle_w$ and $\langle\cdot,\cdot\rangle_\sigma$
are the inner products with respect to $w\,dx$ and $\sigma\,dx$. Since $x-\inf J_\gamma\lesssim|J_\gamma|$ for any $x\in I_\gamma$, we have,
for any sequences $\{u_\gamma\}_\gamma$ and $\{v_\gamma\}_\gamma$ of
functions,
\begin{equation}\label{eq:Emaxpointwise}
 \sup_\gamma|E_\gamma u_\gamma|\lesssim M^-\Bigl(\sigma\sup_\gamma|u_\gamma|\Bigr)
 \qquad\text{and}\qquad
 \sup_\gamma|E_\gamma^\dagger v_\gamma|\lesssim M^+\Bigl(w\sup_\gamma|v_\gamma|\Bigr).
\end{equation}
We claim that
\begin{equation}\label{eq:Esupsum}
 \Bigl\|\sup_\gamma|E_\gamma u_\gamma|\Bigr\|_{L^p(w)}
 \lesssim_pX_f\Bigl\|\sup_\gamma|u_\gamma|\Bigr\|_{L^p(\sigma)}
 \qquad\text{and}\qquad
 \Bigl\|\sum_\gamma|E_\gamma u_\gamma|\Bigr\|_{L^p(w)}
 \lesssim_pX_d\Bigl\|\sum_\gamma|u_\gamma|\Bigr\|_{L^p(\sigma)} .
\end{equation}
Indeed, the estimate for $\sup_\gamma|E_\gamma u_\gamma|$ follows 
from \eqref{eq:Emaxpointwise} and  \eqref{eq:dinimixedmax}. To show the estimate for
$\sum_\gamma|E_\gamma u_\gamma|$, let $g\in L^{p'}(w)$. Since
$|E_\gamma u_\gamma|\le E_\gamma|u_\gamma|$, the above identity for
$E_\gamma$ and $E_\gamma^\dagger$ gives
\[
 \int\sum_\gamma|E_\gamma u_\gamma|\,|g|\,w
 \le\int\sum_\gamma|u_\gamma|\,E_\gamma^\dagger|g|\,\sigma
 \le\Bigl\|\sum_\gamma|u_\gamma|\Bigr\|_{L^p(\sigma)}
    \Bigl\|\sup_\gamma E_\gamma^\dagger|g|\Bigr\|_{L^{p'}(\sigma)}.
\]
By the inequality for $E_\gamma^\dagger$ in \eqref{eq:Emaxpointwise} with
$v_\gamma:=|g|$ and the inequality for $M^+$ in \eqref{eq:dinimixedmax},
we have
$\|\sup_\gamma E_\gamma^\dagger|g|\|_{L^{p'}(\sigma)}\lesssim_pX_d\|g\|_{L^{p'}(w)}$.
Taking the supremum over all $g$ with $\|g\|_{L^{p'}(w)}\le1$, we obtain
the estimate for $\sum_\gamma|E_\gamma u_\gamma|$, which proves
\eqref{eq:Esupsum}. Applying the complex interpolation between the two
estimates in \eqref{eq:Esupsum} at the parameter \(1/2\)
\cite{CalderonInterp}, we obtain, for any finitely supported sequence
$\{u_\gamma\}_\gamma$,
\begin{equation}\label{eq:halfsquare}
 \|\{E_\gamma u_\gamma\}_\gamma\|_{L^p(w;\ell^2)}
 \lesssim_p (X_fX_d)^{1/2}
     \|\{u_\gamma\}_\gamma\|_{L^p(\sigma;\ell^2)} .
\end{equation}
Here and in \eqref{eq:Emaxpointwise} and \eqref{eq:Esupsum}, the implicit
positive constants depend only on $p$ and the implicit constants in
$|J_\gamma|\simeq|I_\gamma|\simeq\operatorname{diam}(J_\gamma\cup I_\gamma)$.
In particular, since $(X_fX_d)^{1/2}\le X$, the operator norm in
\eqref{eq:halfsquare} is at most a constant multiple of $X$.

\begin{lemma}\label{lem:relativevector}
Let \(\mu\) be a locally finite positive measure and \(q\in(1,\infty)\).
Then, for any $\{z_\lambda\}_\lambda\in L^q(\mu;\ell^2)$,
\begin{equation}\label{eq:relativevectormax}
 \|\{M_\mu^{\mathcal D}z_\lambda\}_\lambda\|_{L^q(\mu;\ell^2)}
 \lesssim_q \|\{z_\lambda\}_\lambda\|_{L^q(\mu;\ell^2)} .
\end{equation}
Moreover, for any coefficients \(\{m_P^\lambda\}_{P,\lambda}\) with each
\(m_P^\lambda\) constant on \(P\) and for any \(v\in L^q(\mu)\),
\begin{equation}\label{eq:dinilabeledhaar}
 \left\|\left\{\sum_P m_P^\lambda\Delta_P^\mu v\right\}_\lambda
          \right\|_{L^q(\mu;\ell^2)}
 \lesssim_q
 \left(\sup_P\sum_\lambda|m_P^\lambda|^2\right)^{1/2}\|v\|_{L^q(\mu)} ,
\end{equation}
and
\[
 \left\|\left\{\sup_{n\in\mathbb Z}\Bigl|\sum_{P:\,|P|\ge2^{-n}}m_P^\lambda\Delta_P^\mu v\Bigr|\right\}_\lambda
          \right\|_{L^q(\mu;\ell^2)}
 \lesssim_q
 \left(\sup_P\sum_\lambda|m_P^\lambda|^2\right)^{1/2}\|v\|_{L^q(\mu)} .
\]
Here the implicit positive constants depend only on $q$.
\end{lemma}

\begin{proof}
The estimate \eqref{eq:relativevectormax} is Verbitsky's relative dyadic
maximal inequality \cite[Theorem~C]{Verbitsky} with the sequence exponent
\(2\), whose proof uses only the nesting of the dyadic partitions. Let $\mathcal P$ be a finite family of dyadic intervals
and, for any $\lambda$, let
$v_\lambda:=\sum_{P\in\mathcal P}m_P^\lambda\Delta_P^\mu v$. Then we have
\[
 \sum_{P\in\mathcal P}\sum_\lambda |m_P^\lambda\Delta_P^\mu v|^2
 \le \left(\sup_P\sum_\lambda|m_P^\lambda|^2\right)
        \sum_{P\in\mathcal P}|\Delta_P^\mu v|^2 ,
\]
which, together with Burkholder's martingale square function estimate
\cite{Burkholder} in the form of \cite[Lemma~2.1]{Vuorinen}, further
implies that \eqref{eq:dinilabeledhaar} holds for the sums over
$\mathcal P$. On the other hand, notice that, for any $P\in\mathcal P$ and
any $\lambda$, $m_P^\lambda$ is constant on $P$ and
$\int_P\Delta_P^\mu v\,d\mu=0$. From this, we deduce that
$m_P^\lambda\Delta_P^\mu v$ is the martingale difference of $v_\lambda$ at
$P$ with respect to $\mu$, and that $v_\lambda$ has $\mu$-mean zero on
every maximal interval of $\mathcal P$. Hence, for any
$n\in\mathbb Z$, the following identity holds $\mu$-almost everywhere:
\[
 \sum_{P\in\mathcal P:\,|P|\ge2^{-n}}m_P^\lambda\Delta_P^\mu v
 =\sum_{\substack{Q\in\mathcal D,\ |Q|=2^{-n-1}\\Q\subset\bigcup\mathcal P}}
   \langle v_\lambda\rangle_Q^\mu\mathbf1_Q ,
\]
whose absolute value is at most $M_\mu^{\mathcal D}v_\lambda$. Thus,
\eqref{eq:relativevectormax} applied to $\{v_\lambda\}_\lambda$ and
\eqref{eq:dinilabeledhaar} give the last estimate for the sums over
$\mathcal P$. These bounds do not depend on $\mathcal P$. Finally, for an
infinite family, applying \eqref{eq:dinilabeledhaar} to the differences of
the sums over two finite subfamilies, and using the fact that
$\|(\sum_{P\notin\mathcal P}|\Delta_P^\mu v|^2)^{1/2}\|_{L^q(\mu)}\to0$
as $\mathcal P$ increases, by the dominated convergence theorem and
Burkholder's estimate for $v$, we find that these sums form a Cauchy
sequence in $L^q(\mu;\ell^2)$. Hence the sums converge in
$L^q(\mu;\ell^2)$, and both estimates hold in the limit. This completes the proof of
Lemma~\ref{lem:relativevector}.
\end{proof}

The following lemma is an ordered version of the testing principle of
Vuorinen \cite[Theorem~5.4]{Vuorinen} for dyadic shifts; for \(p=2\), see
also \cite{NTV} and \cite[Theorem~2.1]{CHL}.

\begin{lemma}\label{lem:pbridge}
Let \(p\in(1,\infty)\), \(w\in A_p^\uparrow\), $\sigma:=w^{-1/(p-1)}$, and let
\(\mathbf S:=\{S_\nu\}_\nu\) be a finite diagonal family on one dyadic system
satisfying Definition~\ref{def:dyadicoperator}(i) and~(ii)
with common parameters \((i,j)\). Then
\begin{equation}\label{eq:mixedpbridge}
 \|\mathbf S(\sigma\cdot)\|_{L^p(\sigma;\ell^2)\to L^p(w;\ell^2)}
 \lesssim_p
 (j+1)\mathcal Q_p(\mathbf S;\sigma,w)
 +(i+1)\mathcal Q_{p'}(\mathbf S^*;w,\sigma)
 +(i+1)(j+1)X ,
\end{equation}
where $X$ is as in \eqref{eq:Xfactors} and the implicit positive constant
depends only on $p$.
\end{lemma}

\begin{proof}
As in Definition~\ref{def:dyadicoperator}, write
\(S_\nu=\sum_{K\in\mathcal F_\nu}S_{\nu,K}\), and let \(k_{\nu,K}\) be the
kernel of \(S_{\nu,K}\). By Definition~\ref{def:dyadicoperator}(i)
and~(ii), we have
\[
 k_{\nu,K}(x,y)
 =\sum_{\substack{I\subset K^-,\ I^{(i+1)}=K\\J\subset K^+,\ J^{(j+1)}=K}}
   a_{\nu,IJK}\frac{\mathbf1_I(y)}{\sqrt{|I|}}\frac{\mathbf1_J(x)}{\sqrt{|J|}}
 \qquad\text{with}\qquad
 |a_{\nu,IJK}|\le\frac{\sqrt{|I||J|}}{|K|} .
\]
Thus, each \(S_\nu(\sigma\,\cdot)\) is a dyadic shift with parameters
\((i+1,j+1)\) of the form \cite[(5.20)]{Vuorinen} with non-cancellative
Haar functions, in which \(I\) always lies in \(K^-\) and \(J\) in \(K^+\),
and \eqref{eq:quadraticlocal} for \(\mathbf S\) and \(\mathbf S^*\) are the
quadratic testing conditions \cite[(5.6) and (5.7)]{Vuorinen} with \(q=p\).
However, \cite[Theorem~5.4]{Vuorinen} also assumes the quadratic
\(\mathscr A_{p,p}^*\) condition \cite[(5.21)]{Vuorinen}, which concerns
both orders \((K^-,K^+)\) and \((K^+,K^-)\) of the children of \(K\), while
\(A_p^\uparrow\) only controls the order \((K^-,K^+)\). In this order, applying \eqref{eq:halfsquare} with
\((J_\gamma,I_\gamma)=(K^-,K^+)\) to \(u_K:=a_K\mathbf1_{K^-}\), we obtain
this condition in the form
\[
 \left\|\left(\sum_K|a_K|^2\Bigl(\frac{\sigma(K^-)}{|K^-|}\Bigr)^2
   \mathbf1_{K^+}\right)^{1/2}\right\|_{L^p(w)}
 \lesssim_p(X_fX_d)^{1/2}
 \left\|\left(\sum_K|a_K|^2\mathbf1_{K^-}\right)^{1/2}\right\|_{L^p(\sigma)} .
\]
As explained after \cite[Theorem~5.4]{Vuorinen}, this condition is used only at the end of the cases of disjoint cubes and of contained cubes of comparable size in the proof of \cite[Theorem~5.1]{Vuorinen}; all the other estimates there use only the
testing conditions, Burkholder's inequality, and Carleson's embedding
theorem. We recall the latter estimates briefly and give the
details for the two cases above, in which the support of \(k_{\nu,K}\) in
\(K^+\times K^-\) shows that only the order \((K^-,K^+)\) occurs.

Let \(\{f_\nu\}_\nu\in L^p(\sigma;\ell^2)\) and
\(\{g_\nu\}_\nu\in L^{p'}(w;\ell^2)\), and let \(D\) denote the maximal
intervals of \(\bigcup_\nu\mathcal F_\nu\). As in \cite[(5.9)]{Vuorinen}, by
\eqref{eq:quadraticlocal}
for \(\mathbf S\) with the coefficients \(\langle f_\nu\rangle_D^\sigma\) and
for \(\mathbf S^*\) with the coefficients \(\langle g_\nu\rangle_D^w\), the
terms involving these means are bounded by
\(\mathcal Q_p(\mathbf S;\sigma,w)+2\mathcal Q_{p'}(\mathbf S^*;w,\sigma)\)
times the product of the norms of \(\{f_\nu\}_\nu\) and \(\{g_\nu\}_\nu\).
Thus, we may assume that \(\langle f_\nu\rangle_D^\sigma=\langle
g_\nu\rangle_D^w=0\) for any \(D\), and, by
Definition~\ref{def:dyadicoperator}(ii), that the Haar expansions
\(f_\nu\mathbf1_D=\sum_{Q\subset D}\Delta_Q^\sigma f_\nu\) and
\(g_\nu\mathbf1_D=\sum_{R\subset D}\Delta_R^w g_\nu\) are finite. We split
the pairings \(\langle S_\nu(\sigma\Delta_Q^\sigma f_\nu),\Delta_R^wg_\nu\rangle_w\)
into the cases \(R^{(j)}\subsetneq Q\) or \(Q^{(i)}\subsetneq R\);
\(R^{(d)}=Q\) for some \(d\in\{0,\ldots,j\}\) or \(Q^{(d)}=R\) for some
\(d\in\{1,\ldots,i\}\); and \(Q\cap R=\varnothing\).

If \(R^{(j)}\subsetneq Q\), then, by Definition~\ref{def:dyadicoperator}(ii),
\(S_{\nu,K}h\) is constant on \(R\) for any \(K\supsetneq R^{(j)}\), and
hence
\[
 \Delta_R^w S_\nu(\sigma\Delta_Q^\sigma f_\nu)
 =\langle\Delta_Q^\sigma f_\nu\rangle_{R^{(j)}}^\sigma
       \Delta_R^w S_\nu(\sigma\mathbf1_{R^{(j)}}) .
\]
From this, as in the case of deeply contained cubes in the proof of \cite[Theorem~5.1]{Vuorinen}, the stopping intervals for the
\(\sigma\)-averages of \(|f_\nu|\), \eqref{eq:quadraticlocal},
and \eqref{eq:relativevectormax} show that these terms are bounded by
\(C_p\mathcal Q_p(\mathbf S;\sigma,w)\) times the product of the norms of
\(\{f_\nu\}_\nu\) and \(\{g_\nu\}_\nu\). Applying this to
\(\mathbf S^{\mathrm{ref}}\) and using \eqref{eq:refpairing},
\eqref{eq:refconstants}, and \eqref{eq:reftest}, we obtain the bound
\(C_p\mathcal Q_{p'}(\mathbf S^*;w,\sigma)\) for the case
\(Q^{(i)}\subsetneq R\).

Next, let \(R^{(d)}=Q\) with a fixed \(d\in\{0,\ldots,j\}\), and let
\[
 G_{\nu,Q}:=\sum_{R:\,R^{(d)}=Q}\Delta_R^w g_\nu
 \qquad\text{and}\qquad
 \Delta_Q^\sigma f_\nu=:\sum_{I\in\{Q^-,Q^+\}}c_{\nu,I}\mathbf1_I .
\]
Notice that \(\mathbf1_{Q\setminus I}S_{\nu,K}(\sigma\mathbf1_I)=0\) for any
\(I\in\{Q^-,Q^+\}\) and any \(K\ne Q\), and hence
\[
 \mathbf1_Q S_\nu(\sigma\mathbf1_I)
 =\mathbf1_I S_\nu(\sigma\mathbf1_I)
        +\mathbf1_{Q\setminus I}S_{\nu,Q}(\sigma\mathbf1_I) .
\]
In \cite[(5.18) and (5.19)]{Vuorinen}, the last term is controlled by the
quadratic condition for both orders of \(Q^-\) and \(Q^+\). Here, by
Definition~\ref{def:dyadicoperator}(i), it vanishes for \(I=Q^+\), and
\[
 |\mathbf1_{Q^+}S_{\nu,Q}(\sigma\mathbf1_{Q^-})|
 \le\frac{\sigma(Q^-)}{|Q|}\mathbf1_{Q^+}
 =\frac12E_Q(\mathbf1_{Q^-}) .
\]
From this, the Cauchy--Schwarz inequality in \((\nu,Q)\),
\eqref{eq:quadraticlocal} for the first term, \eqref{eq:halfsquare} for the
second term, and
\[
 \sum_{\nu,Q}\sum_{I\in\{Q^-,Q^+\}}|c_{\nu,I}|^2\mathbf1_I
   =\sum_{\nu,Q}|\Delta_Q^\sigma f_\nu|^2
 \qquad\text{and}\qquad
 \sum_{\nu,Q}|G_{\nu,Q}|^2\le\sum_{\nu,R}|\Delta_R^w g_\nu|^2 ,
\]
we deduce that these terms are bounded by
\(C_p(\mathcal Q_p(\mathbf S;\sigma,w)+X)\) times the product of the norms
of \(\{f_\nu\}_\nu\) and \(\{g_\nu\}_\nu\). There are \(j+1\) such \(d\).
Applying this to \(\mathbf S^{\mathrm{ref}}\), which has parameters
\((j,i)\), in the same way as above, we find that the terms with
\(Q^{(d)}=R\) and \(d\in\{1,\ldots,i\}\) are bounded by
\(C_pi(\mathcal Q_{p'}(\mathbf S^*;w,\sigma)+X)\) times the same product.

Finally, let \(Q\cap R=\varnothing\). Then only \(K:=Q\vee R\) contributes,
and, by Definition~\ref{def:dyadicoperator}(i), \(Q\subset K^-\) and
\(R\subset K^+\); thus, among the pairs of distinct children of \(K\) in
\cite[(5.23)]{Vuorinen}, only \((K^-,K^+)\) occurs. If
\(Q^{(a)}=K\) with \(a>i\), then, by Definition~\ref{def:dyadicoperator}(ii)
and \(\int\Delta_Q^\sigma f_\nu\,d\sigma=0\), we have
\(S_{\nu,K}(\sigma\Delta_Q^\sigma f_\nu)=0\); similarly, the pairing vanishes
if \(R^{(b)}=K\) with \(b>j\). For any \(a\in\{1,\ldots,i\}\) and
\(b\in\{1,\ldots,j\}\), let
\[
 U_{\nu,K}:=\sum_{\substack{Q\subset K^-\\Q^{(a)}=K}}|\Delta_Q^\sigma f_\nu|
 \qquad\text{and}\qquad
 V_{\nu,K}:=\sum_{\substack{R\subset K^+\\R^{(b)}=K}}|\Delta_R^w g_\nu| .
\]
Since \(|k_{\nu,K}(x,y)|\le|K|^{-1}\mathbf1_{K^+}(x)\mathbf1_{K^-}(y)\), by
\eqref{eq:halfsquare}, the terms with these \(a\) and \(b\) are bounded by
\[
 \frac12\sum_{\nu,K}\int E_K U_{\nu,K}\,V_{\nu,K}\,dw
 \lesssim_p X\|\{U_{\nu,K}\}_{\nu,K}\|_{L^p(\sigma;\ell^2)}
              \|\{V_{\nu,K}\}_{\nu,K}\|_{L^{p'}(w;\ell^2)} .
\]
Since each \(Q\) determines \(K=Q^{(a)}\) and the intervals \(Q\) with
\(Q^{(a)}=K\) are pairwise disjoint, we have
\(\sum_{\nu,K}|U_{\nu,K}|^2\le\sum_{\nu,Q}|\Delta_Q^\sigma f_\nu|^2\), and,
similarly, \(\sum_{\nu,K}|V_{\nu,K}|^2\le\sum_{\nu,R}|\Delta_R^wg_\nu|^2\).
These, together with Lemma~\ref{lem:relativevector}, show that the terms
with these \(a\) and \(b\) are bounded by \(C_pX\) times the product of the
norms of \(\{f_\nu\}_\nu\) and \(\{g_\nu\}_\nu\). Summing over the \(ij\)
pairs \((a,b)\) and adding the above estimates, we obtain
\eqref{eq:mixedpbridge}. This completes the proof of
Lemma~\ref{lem:pbridge}.
\end{proof}

\subsection{Localization of the Quadratic Tests}
\label{sec:quadraticmixed}

In this subsection, we first describe the stopping
construction. Let \(q\in(1,\infty)\), let
\(u\) and \(v\) be locally integrable weights positive almost
everywhere, and let \(\mathcal G\) be either \(\mathcal D\) or the family of
the dyadic intervals whose lengths belong to a fixed set of powers of
\(2\). For any coefficients \(\{a_{i,Q}\}_{i,Q}\) in \eqref{eq:quadraticlocal}, the
intervals \(Q\) with \(a_{i,Q}\ne0\) for some \(i\) are called the
\emph{test intervals}. Write
\(\mathcal Q_q^{\mathcal G}(\mathbf L;u,v)\) for the smallest constant such
that \eqref{eq:quadraticlocal} holds for any coefficients whose test
intervals belong to \(\mathcal G\). Let
\(\{a_{i,Q}\}_{i,Q}\) be finitely supported test coefficients with
\(Q\in\mathcal G\) and let
\[
 G:=\left(\sum_{i,Q}|a_{i,Q}|^2\mathbf1_Q\right)^{1/2}.
\]
Let \(\mathcal G_0\) be the family of all the intervals \(L\in\mathcal G\)
that are contained in a maximal test interval and are not shorter than the
shortest test interval. For any \(L\in\mathcal G_0\), let
\[
 G_L:=\left(\sum_{i,Q\supset L}|a_{i,Q}|^2\right)^{1/2}.
\]
The maximal test intervals are stopping intervals, and, for any stopping
interval \(B\), its stopping children are the maximal \(L\in\mathcal G_0\) with \(L\subsetneq B\) and \(G_L>2G_B\). Let
$\mathscr B$ be the family of all the stopping intervals; for any
$L\in\mathcal G_0$, let
$\pi_G(L)$ be the smallest stopping interval containing $L$; for any
$B\in\mathscr B$, let $\operatorname{ch}_G(B)$ be the set of its stopping
children; and, for any $B,B'\in\mathscr B$ with $B\subset B'$, let
$\operatorname{dist}_G(B,B'):=\#\{B''\in\mathscr B:\ B\subsetneq B''\subset B'\}$. Then
\begin{equation}\label{eq:dinistopbudget}
 G_L\le2G_B\quad\text{if }\pi_G(L)=B,\qquad\text{and}\qquad
 \sum_{B\in\mathscr B}G_B^s\mathbf1_B\lesssim_s G^s
 \quad (s\in(0,\infty)).
\end{equation}
For any finite diagonal family $\{L_i\}_i$ and for any $B\in\mathscr B$, the
\emph{localized operator} $L_{B,i}$ is defined by setting
\[
 L_{B,i}:=\mathbf1_B L_i\mathbf1_B
     -\sum_{B'\in\operatorname{ch}_G(B)}
             \mathbf1_{B'}L_i\mathbf1_{B'} .
\]
For any fixed $i$ and $B$, let
\[
 c_{i,B}^2:=
 \sum_{\substack{Q\supset B\\ \pi_G(Q)\supsetneq B}}
     2^{\operatorname{dist}_G(B,\pi_G(Q))}|a_{i,Q}|^2 .
\]
Let $W_B$ be the vector with the coordinates
\begin{equation}\label{eq:WBdef}
 \{a_{i,Q}\mathbf1_Q L_{B,i}(u\mathbf1_Q)\}_{i,\pi_G(Q)=B}
 \qquad\text{and}\qquad
 \{c_{i,B}L_{B,i}(u\mathbf1_B)\}_{i},
\end{equation}
and let $C_B$ be the vector equal to $W_B$ away from the stopping children
of $B$ and equal to the $v$-average of $W_B$ on each stopping child.

\begin{lemma}\label{lem:dinicompression}
Let \(q\), $u$, $v$, and \(\mathcal G\) be as above, and let
$\{L_i(u\cdot)\}_i$ be a finite diagonal family with the norm $N$ from
$L^q(u;\ell^2)$ to $L^q(v;\ell^2)$. Assume that there exist
$C_f,C_d\in(0,\infty)$ such that, for any \(J\in\mathcal G\) and for any functions supported in \(J\),
\begin{align}
 \|\mathbf1_J\{L_i(u f_{i,j})\}_{i,j}\|_{L^q(v;\ell^2)}
 &\le C_f u(J)^{1/q}
          \|\{f_{i,j}\}\|_{L^\infty(u;\ell^2)},\notag\\
 \|\mathbf1_J\{L_i^*(v g_{i,j})\}_{i,j}\|_{L^{q'}(u;\ell^2)}
 &\le C_d v(J)^{1/q'}
          \|\{g_{i,j}\}\|_{L^\infty(v;\ell^2)}.
 \label{eq:dinidiagonallocal}
\end{align}
Then the following two statements hold.
\begin{enumerate}[(i)]
\item If \(q\in(1,2]\), then
\(\mathcal Q_q^{\mathcal G}(\mathbf L;u,v)\lesssim_q C_f\).
\item Let $q\in(2,\infty)$ and $t:=q'/2$. Assume that, in the above
construction, all the test intervals and all the stopping intervals belong
to \(\mathcal G\), and that there exists
$E\in[0,\infty)$ such that, for any test coefficients,
\[
 \left\|\left(\sum_B|W_B-C_B|_{\ell^2}^2\right)^{1/2}\right\|_{L^q(v)}
 \le E\|G\|_{L^q(u)}.
\]
Then
\begin{equation}\label{eq:diniabstractquadratic}
 \mathcal Q_q^{\mathcal G}(\mathbf L;u,v)
 \lesssim_q C_f+E+C_d^{1-t}N^t .
\end{equation}
\end{enumerate}
Here the implicit positive constants depend only on $q$.
\end{lemma}

\begin{proof}
We first show that the vectors $W_B$ control the quadratic tests. For any
$d\in\mathbb N$, let $\operatorname{anc}_d(B)$ be the $d$th stopping ancestor
of $B$. For any fixed strict stopping ancestor $A$ of $B$, the intervals
$Q\supset B$ with $\pi_G(Q)=A$ form a chain; if $L$ is the smallest of
them, then
\[
 \sum_i\sum_{Q\supset B,\ \pi_G(Q)=A}|a_{i,Q}|^2\le G_L^2\le4G_A^2 .
\]
Since $G_{\operatorname{anc}_d(B)}<2^{-d}G_B$ for any $d\in\mathbb N$, it follows
that
\begin{equation}\label{eq:diniextras}
 \sum_i c_{i,B}^2
 \le4\sum_{d\ge1}2^d G_{\operatorname{anc}_d(B)}^2
 \le4\sum_{d\ge1}2^{-d}G_B^2=4G_B^2.
\end{equation}
For the direct coordinates, if $L_x$ denotes the smallest test interval
$Q\ni x$ with $\pi_G(Q)=B$, then
\[
 \sum_{i}\sum_{\pi_G(Q)=B}|a_{i,Q}|^2\mathbf1_Q(x)\le G_{L_x}^2\le4G_B^2 .
\]

Each test term is a sum of localized operators. To be precise, fix
$x\in Q$ and let $B:=\pi_G(Q)$. If $D\in\mathscr B$ satisfies
$D\subsetneq B$ and $x\in D$, then $D\subsetneq Q$, since otherwise
$Q\subset D$ and hence $\pi_G(Q)\subset D\subsetneq B$. Let
$D_1\supsetneq\cdots\supsetneq D_l$ be all the intervals $D\in\mathscr B$
with $D\subsetneq B$ and $x\in D$, so that
$D_1\in\operatorname{ch}_G(B)$, $D_{k+1}\in\operatorname{ch}_G(D_k)$ for
any $k\in\{1,\ldots,l-1\}$, and no stopping child of $D_l$ contains $x$.
By the definition of the localized operators and $D_1\subset Q\subset B$,
we have
\[
 L_{B,i}(u\mathbf1_Q)(x)=L_i(u\mathbf1_Q)(x)-L_i(u\mathbf1_{D_1})(x),
 \qquad
 L_{D_l,i}(u\mathbf1_{D_l})(x)=L_i(u\mathbf1_{D_l})(x),
\]
and
$L_{D_k,i}(u\mathbf1_{D_k})(x)=L_i(u\mathbf1_{D_k})(x)-L_i(u\mathbf1_{D_{k+1}})(x)$
for any $k\in\{1,\ldots,l-1\}$, where, if $l=0$, the first identity is
replaced by $L_{B,i}(u\mathbf1_Q)(x)=L_i(u\mathbf1_Q)(x)$. Summing these
identities, we obtain
\[
 \mathbf1_QL_i(u\mathbf1_Q)(x)=L_{B,i}(u\mathbf1_Q)(x)
 +\sum_{D\subsetneq B,\ x\in D}L_{D,i}(u\mathbf1_D)(x),
\]
where the summation is taken over the stopping intervals $D$. Along the
chain of descendants, by the Cauchy--Schwarz inequality and the fact that
$\sum_{d\ge1}2^{-d}=1$, we have
\[
 \left|\sum_{D\subsetneq B,\ x\in D}L_{D,i}(u\mathbf1_D)(x)\right|^2
 \le \sum_{D\subsetneq B,\ x\in D}
          2^{\operatorname{dist}_G(D,B)}
             |L_{D,i}(u\mathbf1_D)(x)|^2 .
\]
Summing over $i$ and $Q$, we obtain
\begin{equation}\label{eq:diniWbound}
 \left(\sum_{i,Q}|a_{i,Q}|^2
       |\mathbf1_Q L_i(u\mathbf1_Q)|^2\right)^{1/2}
 \lesssim \left(\sum_B|W_B|_{\ell^2}^2\right)^{1/2}.
\end{equation}
By \eqref{eq:diniextras} and the bound for the direct coordinates, the
vector-valued function
$\{a_{i,Q}\mathbf1_Q\}_{i,\pi_G(Q)=B}\cup\{c_{i,B}\mathbf1_B\}_i$ has the
pointwise $\ell^2$ norm at most $(4G_B^2+4G_B^2)^{1/2}\mathbf1_B\le3G_B\mathbf1_B$.
We apply \eqref{eq:dinidiagonallocal} to this function. For the subtracted terms in the localized operators, the sets $B'$ are pairwise disjoint, and $\sum_{B'}u(B')\le u(B)$. Thus,
\begin{equation}\label{eq:diniWBtest}
 \|W_B\|_{L^q(v;\ell^2)}\lesssim C_f G_B u(B)^{1/q}.
\end{equation}

We now prove (i). If $q\in(1,2]$, then, by \eqref{eq:diniWbound}, the
subadditivity of $t\mapsto t^{q/2}$, \eqref{eq:diniWBtest}, and
\eqref{eq:dinistopbudget}, we have
\[
 \left\|\left(\sum_B|W_B|_{\ell^2}^2\right)^{1/2}\right\|_{L^q(v)}^q
 \le\sum_B\|W_B\|_{L^q(v;\ell^2)}^q
 \lesssim C_f^q\sum_BG_B^qu(B)
 \lesssim_q C_f^q\|G\|_{L^q(u)}^q ,
\]
which implies (i).

Next, we prove (ii). Let $q\in(2,\infty)$ and $r:=q/2$. Since $C_B$ is
obtained from $W_B$ by the conditional expectations with respect to $v$ on
the stopping children of $B$, we have
\[
 \|C_B\|_{L^s(v;\ell^2)}\le\|W_B\|_{L^s(v;\ell^2)}
 \qquad(s\in[1,\infty)).
\]
Thus, it remains to bound the square sum of $C_B$. For any $h\ge0$ in
$L^{r'}(v)$, we form the principal family $\mathscr P$ for $h$ in
$\mathcal G_0$ with respect to $v$, stopping at the doubles of the average;
such a second stopping family was used for positive dyadic operators in
\cite[Section~3]{HV}. Write
$h_P:=\langle h\rangle_P^v$ for any $P\in\mathscr P$, and, for any
$L\in\mathcal G_0$, let $\pi_h(L)$ be the smallest interval of $\mathscr P$
containing $L$. By
Doob's inequality, we find that
\begin{equation}\label{eq:dinihbudget}
 \sum_{P\in\mathscr P} h_P^{r'}v(P)\lesssim_q\|h\|_{L^{r'}(v)}^{r'} .
\end{equation}
For any $B\in\mathscr B$, let
\[
 h_B^0:=h\mathbf1_{B\setminus\bigcup_{B'\in\operatorname{ch}_G(B)}B'}
 +\sum_{\substack{B'\in\operatorname{ch}_G(B)\\\pi_h(B')\subset B}}
   \langle h\rangle_{B'}^v\mathbf1_{B'} .
\]
For a given
$P=\pi_h(B')$, the included children satisfy
\[
 B'\subset P\subset\operatorname{parent}_G(B').
\]
The proper subintervals $B'\subsetneq P$ in this collection are pairwise
disjoint. Indeed, if two of them are nested, then the larger one must
equal $P$. From this, \eqref{eq:dinihbudget}, and the disjointness of the sets $B\setminus\bigcup_{B'\in\operatorname{ch}_G(B)}B'$, we deduce that
\[
 \sum_B\|h_B^0\|_{L^{r'}(v)}^{r'}\lesssim_q \|h\|_{L^{r'}(v)}^{r'} .
\]
By \eqref{eq:diniWBtest} and \eqref{eq:dinistopbudget}, the contribution
of $h_B^0$ satisfies
\[
 \sum_B\int |C_B|_{\ell^2}^2h_B^0\,dv
 \lesssim_q C_f^2\|G\|_{L^q(u)}^2\|h\|_{L^{r'}(v)}.
\]
On the other children $B'$, we have $\pi_h(B')=\pi_h(B)=:P\supsetneq B$, and
hence $\langle h\rangle_{B'}^v\le2h_P$. Since $C_B$ is constant on $B'$, it
follows that
\[
 \int_{B'}|C_B|_{\ell^2}^2h\,dv=|C_B|_{\ell^2}^2\big|_{B'}\,
 \langle h\rangle_{B'}^vv(B')\le2h_P\int_{B'}|C_B|_{\ell^2}^2\,dv ,
\]
and hence the remaining contribution is bounded by
\begin{equation}\label{eq:dinicompressionremain}
 2\sum_{P\in\mathscr P}h_P
       \sum_{\pi_h(B)=P}\|W_B\|_{L^2(v;\ell^2)}^2 .
\end{equation}

We now estimate \eqref{eq:dinicompressionremain}. For any $P$, we index
the coordinates in $W_B$ with $\pi_h(B)=P$ by $\gamma:=(B,i,j)$, where $j$
indexes the coordinates with the same $i$, and let $\mathbf L_P$ act by
$L_{B,i}$ in the coordinate $\gamma$. The two diagonal families used in
this estimate have the entries
\[
 \mathbf1_B L_i\mathbf1_B \quad\text{at }\gamma\qquad\text{and}\qquad
 \mathbf1_{B'}L_i\mathbf1_{B'}\quad\text{at }(\gamma,B'),
 \quad B'\in\operatorname{ch}_G(B).
\]
The second family acts on the functions
$\{\mathbf1_{B'}f_\gamma\}_{\gamma,B'}$ and is recombined by
$\{g_{\gamma,B'}\}\mapsto\{\sum_{B'}\mathbf1_{B'}g_{\gamma,B'}\}_\gamma$.
Both maps are contractions for the pointwise square norm. Indeed, for any
fixed $\gamma$,
\[
 \sum_{B'}|\mathbf1_{B'}f_\gamma|^2\le |f_\gamma|^2
 \qquad\text{and}\qquad
 \left|\sum_{B'}\mathbf1_{B'}g_{\gamma,B'}\right|^2
    =\sum_{B'}\mathbf1_{B'}|g_{\gamma,B'}|^2 .
\]
By Khintchine's inequality in the additional coordinates,
we find that
\[
 \|\{L_i(uf_{i,j})\}_{i,j}\|_{L^q(v;\ell^2)}
 \le C_qN\|\{f_{i,j}\}_{i,j}\|_{L^q(u;\ell^2)} ,
\]
which further implies that
\[
 \|\mathbf L_P(u\cdot)\|_{L^q(u;\ell^2)\to L^q(v;\ell^2)}\lesssim_qN .
\]
On the other hand, for any $\mathbf g=\{g_\gamma\}_\gamma$ supported in
$P$, the adjoint acts by
\[
 \bigl(\mathbf L_P^*(v\mathbf g)\bigr)_\gamma
 =\mathbf1_B L_i^*(v\mathbf1_B g_\gamma)
  -\sum_{B'\in\operatorname{ch}_G(B)}
         \mathbf1_{B'}L_i^*(v\mathbf1_{B'}g_\gamma).
\]
The families $\{\mathbf1_Bg_\gamma\}_\gamma$ and
$\{\mathbf1_{B'}g_\gamma\}_{\gamma,B'}$ are supported in $P$, and their
pointwise $\ell^2$ norms are at most $|\mathbf g|_{\ell^2}$. For each fixed
$\gamma=(B,i,j)$, the intervals $B'\in\operatorname{ch}_G(B)$ are pairwise
disjoint. Thus, by \eqref{eq:dinidiagonallocal}, we have
\[
 \|\mathbf L_P^*(v\mathbf g)\|_{L^{q'}(u;\ell^2)}
 \le 2C_d v(P)^{1/q'}\|\mathbf g\|_{L^\infty(v;\ell^2)} .
\]
Moreover, using the above bound for $\mathbf L_P(u\cdot)$ and duality, we
obtain
\[
 \|\mathbf L_P^*(v\cdot)\|_{L^{q'}(v;\ell^2)\to L^{q'}(u;\ell^2)}\lesssim_qN .
\]
Let $t:=q'/2$. Then $1/2=(1-t)/\infty+t/q'$ and
$(1-t)/q'=1/2-1/q$. By the complex interpolation of the Hilbert-valued
$L^p$ spaces \cite{CalderonInterp} between the last two estimates, we have
\[
 \|\mathbf L_P^*(v\cdot)\|_{L^2(v;\ell^2)\to L^{q'}(u;\ell^2)}
 \lesssim_q \bigl(C_dv(P)^{1/q'}\bigr)^{1-t}N^t
 =C_d^{1-t}N^tv(P)^{1/2-1/q},
\]
and hence, by duality again,
\[
 \|\mathbf L_P(u\cdot)\|_{L^q(u;\ell^2)\to L^2(v;\ell^2)}
 \lesssim_q C_d^{1-t}N^t v(P)^{1/2-1/q}.
\]
For any $P\in\mathscr P$, let $\mathbf f_P$ be the vector with the
coordinates $a_{i,Q}\mathbf1_Q$ and $c_{i,B}\mathbf1_B$ over all the
intervals $B$ with $\pi_h(B)=P$. Since the indicators $\mathbf1_Q$ on the
direct coordinates only decrease the pointwise $\ell^2$ norm, from
\eqref{eq:diniextras}, we deduce that
\[
 \sum_{\pi_h(B)=P}\|W_B\|_{L^2(v;\ell^2)}^2
 \le \|\mathbf L_P(u\mathbf f_P)\|_{L^2(v;\ell^2)}^2
 \qquad\text{and}\qquad
 |\mathbf f_P|_{\ell^2}^2\lesssim
             \sum_{\pi_h(B)=P} G_B^2\mathbf1_B .
\]
Since $G_B$ grows geometrically along each $G$-stopping chain, we have
$(\sum_{B\ni x}G_B^2)^{q/2}\lesssim_q\sum_{B\ni x}G_B^q$, and hence
$\|\mathbf f_P\|_{L^q(u;\ell^2)}^2\lesssim_q(\sum_{\pi_h(B)=P}G_B^qu(B))^{2/q}$.
From this and the interpolation bound, we deduce that
\[
 \sum_{\pi_h(B)=P}\|W_B\|_{L^2(v;\ell^2)}^2
 \lesssim_q
 C_d^{2(1-t)}N^{2t}v(P)^{1/r'}
 \left(\sum_{\pi_h(B)=P}G_B^q u(B)\right)^{1/r}.
\]
Inserting this into \eqref{eq:dinicompressionremain} and applying
H\"older's inequality over $P$, \eqref{eq:dinihbudget}, and
\eqref{eq:dinistopbudget}, we find that \eqref{eq:dinicompressionremain}
is bounded by
\begin{align*}
 &C_qC_d^{2(1-t)}N^{2t}
 \Bigl(\sum_Ph_P^{r'}v(P)\Bigr)^{1/r'}
 \Bigl(\sum_P\sum_{\pi_h(B)=P}G_B^qu(B)\Bigr)^{1/r}
 \le C_q C_d^{2(1-t)}N^{2t}\|G\|_{L^q(u)}^2\|h\|_{L^{r'}(v)} .
\end{align*}
Finally, since
\[
 \left\|\left(\sum_B|C_B|_{\ell^2}^2\right)^{1/2}\right\|_{L^q(v)}^2
 =\sup\left\{\int\sum_B|C_B|_{\ell^2}^2h\,dv:\ h\ge0,\
 \|h\|_{L^{r'}(v)}\le1\right\},
\]
the above estimates, the triangle inequality
$|W_B|_{\ell^2}\le|C_B|_{\ell^2}+|W_B-C_B|_{\ell^2}$, the assumed error
estimate, and \eqref{eq:diniWbound} yield \eqref{eq:diniabstractquadratic}. This
completes the proof of Lemma~\ref{lem:dinicompression}.
\end{proof}

In the applications below, we use the following elementary inequality.
If $N\in[0,\infty)$, $X\in(0,\infty)$, $t\in(0,1)$, and
$C_0,C_1\in(0,\infty)$, then
\begin{equation}\label{eq:sharedabsorption}
 N\le C_0X+C_1X^{1-t}N^t
 \quad\Longrightarrow\quad
 N\le \bigl(2C_0+(2C_1)^{1/(1-t)}\bigr)X .
\end{equation}
Indeed, if $N>2C_0X$, then $N/2<N-C_0X\le C_1X^{1-t}N^t$, which implies
$N^{1-t}\le2C_1X^{1-t}$.

\subsection{The Mixed Dyadic Bound}\label{sec:mixeddyadic}

For any $p\in(1,\infty)$ and $w\in A_p^\uparrow$, let
\(\sigma:=w^{-1/(p-1)}\), \(A:=[w]_{A_p^\uparrow}\), and
\(X=A^{1/p}(B_\sigma^{1/p}+B_w^{1/p'})\) be as in \eqref{eq:Xfactors}.

\begin{theorem}\label{thm:mixeddyadicp}
Let \(p\in(1,\infty)\). Then there exist positive constants \(C_p\) and
\(\kappa_p\), depending only on $p$, such that, for any
\(w\in A_p^\uparrow\) and any finite diagonal family \(\mathbf S\) of
normalized causal dyadic operators with parameters \((i,j)\),
\begin{equation}\label{eq:mixeddyadicp}
 \|\mathbf S(\sigma\cdot)\|_{L^p(\sigma;\ell^2)\to L^p(w;\ell^2)}
 +\mathcal Q_p(\mathbf S;\sigma,w)
 \le C_p(1+i+j)^{\kappa_p}X.
\end{equation}
In particular, \(\|S\|_{L^p(w)\to L^p(w)}\le C_p(1+i+j)^{\kappa_p}X\) for
any normalized causal dyadic operator \(S\) with parameters \((i,j)\).
\end{theorem}

\begin{proof}
Let \(D:=1+i+j\). Fix a finite family \(\mathcal F\) of
dyadic intervals, and let
\[
 N:=\sup_{\mathbf S}\|\mathbf S(\sigma\cdot)\|_{L^p(\sigma;\ell^2)\to L^p(w;\ell^2)},
\]
where the supremum is taken over all the finite diagonal families
\(\mathbf S=\{S_\nu\}_\nu\) of normalized causal dyadic operators with
parameters \((i,j)\) and with \(S_\nu=\sum_{K\in\mathcal F_\nu}S_{\nu,K}\)
for some \(\mathcal F_\nu\subset\mathcal F\). For any such \(\mathbf S\),
any \(\mathbf f=\{f_\nu\}_\nu\), and any \(x\in\mathbb R\), by
Minkowski's inequality and Definition~\ref{def:dyadicoperator}(i), we have
\[
 |\mathbf S(\sigma\mathbf f)(x)|_{\ell^2}
 \le\sum_{K\in\mathcal F}|\mathbf S_K(\sigma\mathbf f)(x)|_{\ell^2}
 \le\sum_{K\in\mathcal F}\frac{\mathbf1_{K^+}(x)}{|K|}
     \int_{K^-}|\mathbf f|_{\ell^2}\,\sigma .
\]
By H\"older's inequality,
\(\int_{K^-}|\mathbf f|_{\ell^2}\sigma\le\sigma(K^-)^{1/p'}\|\mathbf f\|_{L^p(\sigma;\ell^2)}\),
and hence
\begin{equation}\label{eq:Nfinite}
 N\le \sum_{K\in\mathcal F}
       \frac{w(K^+)^{1/p}\sigma(K^-)^{1/p'}}{|K|}
 =\frac12\sum_{K\in\mathcal F}
   \langle w\rangle_{K^+}^{1/p}\langle\sigma\rangle_{K^-}^{1/p'}
 \le \tfrac12\,\#\mathcal F\,A^{1/p}<\infty .
\end{equation}

Since each \(L_i\) in \eqref{eq:dinidiagonallocal} acts on several
functions \(f_{i,j}\), for any \(\mathbf S=\{S_\nu\}_\nu\) as above and any
\(m_\nu\in\mathbb N\), we let
\[
 \mathbf S':=\{S_{\nu,k}\}_{\nu,\,1\le k\le m_\nu}
 \qquad\text{with}\qquad S_{\nu,k}:=S_\nu ;
\]
then \(\mathbf S'\) is again a finite diagonal family of normalized causal
dyadic operators with parameters \((i,j)\) whose index families are
contained in \(\mathcal F\).
Since \(\mathcal F\) is finite, taking \(2^a\) and \(2^b\) smaller and
larger than all the lengths in \(\mathcal F\), respectively, we find that,
for any dyadic interval \(J\) and any \(\mathbf f=\{f_{\nu,k}\}_{\nu,k}\)
supported in \(J\),
\(|\mathbf S'(\sigma\mathbf f)|_{\ell^2}\le\mathbf S'_\#(\sigma\mathbf f)\);
moreover,
\((\mathbf S'^*(w\mathbf g))_{\mathrm{ref}}
=\mathbf S'^{\mathrm{ref}}(w_{\mathrm{ref}}\mathbf g_{\mathrm{ref}})\) and
\(|\mathbf S'^{\mathrm{ref}}(w_{\mathrm{ref}}\mathbf g_{\mathrm{ref}})|_{\ell^2}
\le\mathbf S'^{\mathrm{ref}}_\#(w_{\mathrm{ref}}\mathbf g_{\mathrm{ref}})\).
Thus, the two estimates in Lemma~\ref{lem:vectorlocal} show that
\eqref{eq:dinidiagonallocal} holds with \(L_\nu:=S_\nu\), \(u:=\sigma\),
\(v:=w\), \(q:=p\), any \(\mathcal G\), and
\begin{equation}\label{eq:CfCd}
 C_f\lesssim_p DA^{1/p}B_\sigma^{1/p}=DX_f
 \qquad\text{and}\qquad
 C_d\lesssim_p DA^{1/p}B_w^{1/p'}=DX_d .
\end{equation}

We first consider the case \(p\in(2,\infty)\). Let \(t:=p'/2\). For any
\(r\in\{0,\ldots,j\}\), let
\[
 \mathcal G_r:=\{Q\in\mathcal D:\ \log_2|Q|\equiv r\pmod{j+1}\}
 \qquad\text{and}\qquad
 \mathbf S_r:=\Bigl\{\sum_{K\in\mathcal F_\nu\cap\mathcal G_r}S_{\nu,K}\Bigr\}_\nu ,
\]
so that \(\mathbf S=\sum_{r=0}^j\mathbf S_r\). By
Subsection~\ref{sec:endpoint}, each \(\mathbf S_r\) is of the form in the
definition of \(N\), and hence its norm is at most \(N\). For any dyadic interval
\(Q\), let \(\mathcal L(Q)\) consist of the maximal \(L\in\mathcal G_r\)
contained in \(Q\); these intervals partition \(Q\). Since
\(\mathbf1_QS_{\nu,K}(\sigma\mathbf1_Q)=0\) for any \(K\supsetneq Q\), and
every \(K\in\mathcal G_r\) with \(K\subset Q\) lies in some
\(L\in\mathcal L(Q)\), we have
\[
 \mathbf1_L S_{\nu,r}(\sigma\mathbf1_Q)
 =\mathbf1_L S_{\nu,r}(\sigma\mathbf1_L)
 \qquad(L\in\mathcal L(Q)),
\]
where \(S_{\nu,r}\) denotes the \(\nu\)th coordinate of \(\mathbf S_r\).
For any coefficients \(\{a_{\nu,Q}\}_{\nu,Q}\), let
\(|\widetilde a_{\nu,L}|^2:=\sum_{Q:\,L\in\mathcal L(Q)}|a_{\nu,Q}|^2\).
Then
\begin{align*}
 \sum_{\nu,Q}|a_{\nu,Q}|^2\mathbf1_Q
 &=\sum_\nu\sum_{L\in\mathcal G_r}|\widetilde a_{\nu,L}|^2\mathbf1_L,\\
 \sum_{\nu,Q}|a_{\nu,Q}|^2
         |\mathbf1_Q S_{\nu,r}(\sigma\mathbf1_Q)|^2
 &=\sum_\nu\sum_{L\in\mathcal G_r}|\widetilde a_{\nu,L}|^2
         |\mathbf1_L S_{\nu,r}(\sigma\mathbf1_L)|^2 ,
\end{align*}
and hence
\(\mathcal Q_p(\mathbf S_r;\sigma,w)
=\mathcal Q_p^{\mathcal G_r}(\mathbf S_r;\sigma,w)\).

We apply Lemma~\ref{lem:dinicompression}(ii) to \(\mathbf S_r\) with
\(\mathcal G:=\mathcal G_r\), \(u:=\sigma\), \(v:=w\), and \(q:=p\). Let
\(B\in\mathscr B\), \(B'\in\operatorname{ch}_G(B)\), \(K\in\mathcal G_r\),
and let \(h\) be supported in \(B\). By
Definition~\ref{def:dyadicoperator}(i),
\(\mathbf1_{B'}S_{\nu,K}(\sigma h\mathbf1_{B\setminus B'})=0\) unless
\(K\supsetneq B'\); in this case, \(|K|\ge2^{j+1}|B'|\) since
\(K,B'\in\mathcal G_r\), and hence, by
Definition~\ref{def:dyadicoperator}(ii),
\(S_{\nu,K}(\sigma h\mathbf1_{B\setminus B'})\) is constant on \(B'\). Since
\(L_{B,\nu}(\sigma h)=S_{\nu,r}(\sigma h\mathbf1_{B\setminus B'})\) on
\(B'\), the function \(L_{B,\nu}(\sigma h)\) is constant on \(B'\). Since the indicators \(\mathbf1_Q\) of the test
intervals \(Q\) with \(\pi_G(Q)=B\) are also constant on \(B'\), every
coordinate of \(W_B\) in \eqref{eq:WBdef} is constant on \(B'\), that is,
\(W_B=C_B\). Thus,
the assumption of Lemma~\ref{lem:dinicompression}(ii) holds with \(E=0\),
and, by \eqref{eq:diniabstractquadratic} and \eqref{eq:CfCd},
\[
 \mathcal Q_p(\mathbf S_r;\sigma,w)
 \lesssim_p C_f+C_d^{1-t}N^t
 \lesssim_p DX+(DX)^{1-t}N^t .
\]
By the triangle inequality in \(L^p(w;\ell^2)\),
\(\mathcal Q_p(\mathbf S;\sigma,w)\le\sum_{r=0}^j\mathcal Q_p(\mathbf S_r;\sigma,w)\).
Moreover, Lemma~\ref{lem:dinicompression}(i) applied to \(\mathbf S^*\)
with \(\mathcal G:=\mathcal D\), \(u:=w\), \(v:=\sigma\), and
\(q:=p'\in(1,2)\) gives
\(\mathcal Q_{p'}(\mathbf S^*;w,\sigma)\lesssim_pC_d\lesssim_pDX\).
Therefore,
\begin{equation}\label{eq:Qpbound}
 \mathcal Q_p(\mathbf S;\sigma,w)\lesssim_p D^2\bigl(X+X^{1-t}N^t\bigr)
 \qquad\text{and}\qquad
 \mathcal Q_{p'}(\mathbf S^*;w,\sigma)\lesssim_p DX .
\end{equation}
By \eqref{eq:mixedpbridge} and \eqref{eq:Qpbound}, and taking the supremum
over \(\mathbf S\), we obtain
$
 N\lesssim_p D^3(X+X^{1-t}N^t).
$
Since \(N<\infty\) by \eqref{eq:Nfinite}, \eqref{eq:sharedabsorption} gives
\(N\lesssim_pD^{3/(1-t)}X\), which is independent of \(\mathcal F\).
Substituting this into \eqref{eq:Qpbound}, we obtain
\(\mathcal Q_p(\mathbf S;\sigma,w)\lesssim_pD^{2+3t/(1-t)}X\). This proves
\eqref{eq:mixeddyadicp} with \(\kappa_p:=3/(1-t)\).

We now consider the case \(p\in(1,2]\). By Lemma~\ref{lem:dinicompression}(i)
with \(\mathcal G:=\mathcal D\) and \eqref{eq:CfCd},
\(\mathcal Q_p(\mathbf S;\sigma,w)\lesssim_pC_f\lesssim_pDX\). If \(p=2\),
then, in the same way,
\(\mathcal Q_2(\mathbf S^*;w,\sigma)\lesssim C_d\lesssim DX\), and
\eqref{eq:mixedpbridge} gives \(N\lesssim D^3X\), so we may take
\(\kappa_2=3\). If \(p\in(1,2)\), then
\(\mathbf S^{\mathrm{ref}}\) is a finite diagonal family of normalized
causal dyadic operators with parameters \((j,i)\) on \(-\mathcal D\), and
the case \(p'\in(2,\infty)\) above applies to \(\mathbf S^{\mathrm{ref}}\) with \((p,w,\sigma)\)
replaced by \((p',\sigma_{\mathrm{ref}},w_{\mathrm{ref}})\). By
\eqref{eq:refpairing}, the norm of \(\mathbf S(\sigma\cdot)\) from
\(L^p(\sigma;\ell^2)\) to \(L^p(w;\ell^2)\) equals that of
\(\mathbf S^{\mathrm{ref}}(w_{\mathrm{ref}}\cdot)\) from
\(L^{p'}(w_{\mathrm{ref}};\ell^2)\) to \(L^{p'}(\sigma_{\mathrm{ref}};\ell^2)\),
and, by \eqref{eq:refconstants}, \(X\) is unchanged under this
replacement. Hence \(N\lesssim_pD^{\kappa_{p'}}X\), and we take
\(\kappa_p:=\kappa_{p'}\).

Finally, since
\(\|\sigma f\|_{L^p(w)}=\|f\|_{L^p(\sigma)}\), we have
$
 \|S\|_{L^p(w)\to L^p(w)}=\|S(\sigma\cdot)\|_{L^p(\sigma)\to L^p(w)} .
$
This completes the proof of Theorem~\ref{thm:mixeddyadicp}.
\end{proof}

\section{Proof of Theorem~\ref{thm:sharpap}: Upper Bounds}
\label{sec:dinibounds}

This section is devoted to proving the upper bounds in
Theorem~\ref{thm:sharpap} and contains seven subsections. In
Subsection~\ref{sec:truncations}, we truncate the operator to finitely many dyadic lengths so that, at each point $x$, the integration takes place on a single interval to the left of $x$. In
Subsection~\ref{sec:dinilocaltests}, we establish the local tests for the
truncated operators. In Subsection~\ref{sec:positive}, we apply Theorem~\ref{thm:mixeddyadicp} to the positive causal averaging operators. In
Subsection~\ref{sec:vectormax}, using these averages, we obtain the vector-valued estimates for the one-sided maximal operator and for Hardy-type operators. In Subsection~\ref{sec:diniquadratictests}, we establish the
quadratic tests for the truncated operators. In
Subsection~\ref{sec:martingale}, we bound the norms of the truncated
operators by their quadratic tests. Finally, in Subsection~\ref{sec:dinioperatorlimit}, we prove the upper bounds in Theorem~\ref{thm:sharpap}.

Throughout this section, we normalize \(\|T\|_{2\to2}+C_K\le1\); the factor
\(\|T\|_{2\to2}+C_K\) is restored by homogeneity. Since \(\varpi\) is nondecreasing, for any
\(j\in\mathbb N\), we have
\(\varpi(2^{-j})\log2\le\int_{2^{-j}}^{2^{1-j}}\varpi(t)\,dt/t\), and hence
\[
 \sum_{j\ge1}\varpi(2^{-j})
 \le\frac1{\log 2}\int_0^1\varpi(t)\,\frac{dt}{t}<\infty
\]
by \eqref{eq:dinimodulus}.
For the fixed exponent \(p\in(1,\infty)\), we use \(\sigma:=w^{-1/(p-1)}\),
\(A:=[w]_{A_p^\uparrow}\), and the factors \(X_f\), \(X_d\), and \(X\) in
\eqref{eq:Xfactors}. In particular, \eqref{eq:dinimixedmax} applies to
these weights.

\subsection{Truncated Operators}\label{sec:truncations}

Fix a dyadic system \(\mathcal D\) in which every compact interval is
contained in a dyadic interval. For any \(I=[a,a+h)\in\mathcal D\), let
\[
 b_I:=a-2h\qquad\text{and}\qquad L_I:=(b_{\operatorname{par} I},b_I),
\]
where \(\operatorname{par} I\) denotes the dyadic parent of $I$. Then
\(L_I=(a-4h,a-2h)\) if \(I\) is the left child of \(\operatorname{par}I\), and
\(L_I=(a-5h,a-2h)\) if \(I\) is the right child; in particular, \(L_I\) is a
union, up to endpoints, of two or three dyadic intervals of length \(h\), and
\begin{equation}\label{eq:dinilaggeometry}
 2h\le x-y\le6h\qquad (x\in I,\ y\in L_I).
\end{equation}
For any $h\in2^{\mathbb Z}$ and \(x\in\mathbb R\), write \(I_h(x)\) for the
dyadic interval of length \(h\) containing \(x\). For any \(h_0,h_1\in2^{\mathbb Z}\) with \(h_0\le h_1\), let
\(W:=\{h\in2^{\mathbb Z}:\ h_0\le h\le h_1\}\) and
\begin{equation}\label{eq:dinitruncation}
 \begin{aligned}
 T_W f(x)
 &:=\sum_{\substack{I\in\mathcal D\,\colon\,|I|\in W}}
     \mathbf1_I(x)\int_{L_I}K(x,y)f(y)\,dy\\
 &=\int_{b_{I_{2h_1}(x)}}^{b_{I_{h_0}(x)}}
       K(x,y)f(y)\,dy ,
 \end{aligned}
\end{equation}
where the second equality holds because
\(L_{I_h(x)}=(b_{I_{2h}(x)},b_{I_h(x)})\) for any \(h\), so that these intervals
with \(h\in W\) tile \((b_{I_{2h_1}(x)},b_{I_{h_0}(x)})\). We use these
identities away from the endpoints of the dyadic intervals.

We claim that \((T_W)^{\mathrm{ref}}\) is given by
\eqref{eq:dinitruncation} with \(K(x,y)\) replaced by the kernel
\(\overline{K(-y,-x)}\) of \(T^{\mathrm{ref}}\) and with \(\mathcal D\)
replaced by \(-\mathcal D\). Indeed, if \(y\in(c,c+h)\) belongs to a
dyadic interval of length \(h\), then
\[
 y<b_{I_h(x)}\quad\Longleftrightarrow\quad x>c+3h
 \quad\Longleftrightarrow\quad -x<b_{I_h^{\rm ref}(-y)},
\]
where the first equivalence holds up to endpoints and \(I_h^{\rm ref}(z)\)
denotes the interval of length \(h\) in \(-\mathcal D\) containing \(z\).
Taking the difference of the two endpoint conditions in
\eqref{eq:dinitruncation}, we obtain this form for the kernel of
\((T_W)^{\mathrm{ref}}\), which proves the above claim.

\subsection{Local Tests for the Truncated Operators}\label{sec:dinilocaltests}

Let \(\mathcal H\) be a finite-dimensional
Hilbert space. For any \(\mathcal H\)-valued function \(\mathbf f\) and for any
$x\in\mathbb R$, let
\[
 T_{**}\mathbf f(x)
  :=\sup_{0<r<s}
        \left\|\int_{r<x-y<s}K(x,y)\mathbf f(y)\,dy\right\|_{\mathcal H} .
\]

\begin{lemma}\label{lem:dinilocal}
Let $T$ be an upward Calder\'on--Zygmund operator satisfying
\eqref{eq:dinimodulus} and $\|T\|_{2\to2}+C_K\le1$, let $p\in(1,\infty)$,
$w\in A_p^\uparrow$, and $\sigma:=w^{-1/(p-1)}$, let $X_f$ and $X_d$ be as in
\eqref{eq:Xfactors}, and let \(\mathcal H\) be a finite-dimensional Hilbert space. Then, for any bounded
interval \(D\) and for any measurable \(\mathcal H\)-valued function \(\mathbf a\),
\begin{equation}\label{eq:dinilocal}
 \|\mathbf1_D T_{**}(\sigma\mathbf a\mathbf1_D)\|_{L^p(w)}
 \lesssim_{p,\varpi}
 X_f\sigma(D)^{1/p}\|\mathbf a\|_{L^\infty(\sigma;\mathcal H)} ,
\end{equation}
where the implicit positive constant depends only on $p$ and $\varpi$, and
is independent of \(\mathcal H\). Moreover, let
\[
 (T^*)_{**}\mathbf b(y)
  :=\sup_{0<r<s}
        \left\|\int_{r<x-y<s}\overline{K(x,y)}\mathbf b(x)\,dx\right\|_{\mathcal H}
 \qquad(y\in\mathbb R).
\]
Then, for any measurable \(\mathcal H\)-valued function \(\mathbf b\),
\[
 \|\mathbf1_D(T^*)_{**}(w\mathbf b\mathbf1_D)\|_{L^{p'}(\sigma)}
 \lesssim_{p,\varpi}
 X_d w(D)^{1/p'}\|\mathbf b\|_{L^\infty(w;\mathcal H)} .
\]
\end{lemma}

\begin{proof}
We first establish the unweighted estimates. Write \(T_{r,s}\) for the
double truncation and \(T_r\) for the scalar single truncation. The
scalar bound \(T_{**}f\le2\sup_{r>0}|T_rf|\) follows from
\(T_{r,s}=T_r-T_s\). To use a subadditive modulus, for any $j\in\mathbb N$,
let \(v_j:=\varpi(2^{-j})\), and, for any $t\in[0,1]$, let
\[
 \overline\varpi(t):=\sum_{j\ge1}(v_j-v_{j+1})\min\{1,2^{j+1}t\}.
\]
Then \(\int_0^1\overline\varpi(t)\,dt/t\lesssim\sum_{j\ge1}v_j\), and \(\overline\varpi\) is
increasing and concave with \(\overline\varpi(0)=0\). For any
\(t\in[2^{-n-1},2^{-n}]\) with $n\in\mathbb N$, since \(v_j\to0\) as
\(j\to\infty\) by \eqref{eq:dinimodulus}, we have
\[
 \overline\varpi(t)\ge\sum_{j\ge n}(v_j-v_{j+1})=v_n=\varpi(2^{-n})\ge\varpi(t),
\]
and hence \(\overline\varpi\ge\varpi\) on \([0,1/2]\). By
Cotlar's inequality and the weak endpoint in \cite[Appendix~A of the arXiv
version]{HRT}, we obtain the scalar strong \(L^2\) and weak \((1,1)\)
estimates with this modulus.

We use the orthonormal coordinates \(\mathbf f=(f_j)_j\). Then the
inequality \(T_{**}\mathbf f\le(\sum_j|T_{**}f_j|^2)^{1/2}\) gives the
\(L^2\) bound. The integrals are continuous in the two positive radii, and
hence the suprema can be taken over rational pairs. At each point where
\(T_{**}\mathbf f>\lambda\), one pair \((r,s)\) satisfies
\(\sum_j|T_{r,s}f_j|^2>\lambda^2\). For independent Rademacher signs
\(\{\epsilon_j\}_j\), by the second
and the fourth moment estimates and the Paley--Zygmund inequality, we find
that \(\mathbb P_\epsilon(|T_{r,s}(\sum_j\epsilon_jf_j)|>\lambda/2)\ge3/16\). Thus,
\[
 |\{T_{**}\mathbf f>\lambda\}|
 \le \tfrac{16}{3}\mathbb E_\epsilon|\{T_{**}(\sum_j\epsilon_jf_j)>\lambda/2\}|
 \lesssim_\varpi \lambda^{-1}\mathbb E_\epsilon\|\sum_j\epsilon_jf_j\|_1
 \le C_\varpi\lambda^{-1}\|\mathbf f\|_{L^1(\mathcal H)} .
\]
Both these bounds are uniform in \(\mathcal H\).

We now prove \eqref{eq:dinilocal}. We may assume that
\(\|\mathbf a\|_{L^\infty(\sigma;\mathcal H)}\le1\). Let \(u:=\sigma\mathbf1_D\). Let \(\mathcal D'\) be the image of
the standard dyadic system \(\{2^{-k}[l,l+1):k,l\in\mathbb Z\}\) under the
map \(x\mapsto\inf D+|D|x\), so that \(D\in\mathcal D'\) up to endpoints.
Since the left-hand side of \eqref{eq:dinilocal} involves only
\(T_{**}\), which does not depend on any dyadic system, we may use
\(\mathcal D'\) in place of \(\mathcal D\) in the definitions of \(b_I\),
\(L_I\), and \(I_h(x)\) in Subsection~\ref{sec:truncations} throughout
this proof. Fix \(n\in\mathbb N\) and apply Lemma~\ref{lem:dinidensity}
with \(\mathcal D_0:=\{I\in\mathcal D':\ I\subset D,\ |I|\ge2^{-n}|D|\}\). Fix \(R\in\mathcal R\) satisfying \(m\le a_R<2m\). For any \(I\in\mathcal T(R)\), let
\[
 \boldsymbol\phi_I(x)
 :=\mathbf1_I(x)\int_{L_I} K(x,y)u(y)\mathbf a(y)\,dy .
\]
Then, by \eqref{eq:size} and \eqref{eq:dinilaggeometry},
\(\|\boldsymbol\phi_I(x)\|_{\mathcal H}\le(2h)^{-1}\int_{L_I}u=a_I|L_I|/(2h)\le\frac32a_I\)
for any \(x\in I\) with \(h:=|I|\). For any \(P\in\mathcal T(R)\), let \(E_P\) be the union of the \(L_J\) over all \(J\in\mathcal T(R)\) with \(J\subset P\). If \(I\) is one of these intervals and \(x\in I\), then the partial sum through \(I\) is
\[
 \mathbf A_I(x)=\sum_{I\subset J\subset P}\boldsymbol\phi_J(x)
  =\int_{b_{\operatorname{par}P}}^{b_I}
       K(x,y)u(y)\mathbf a(y)\mathbf1_{E_P}(y)\,dy ,
\]
since every interval between \(I\) and \(P\) lies in \(\mathcal T(R)\) and
\(\bigcup_{I\subset J\subset P}L_J=(b_{\operatorname{par}P},b_I)\) up to
endpoints. In particular, \(\|\mathbf A_I(x)\|_{\mathcal H}\le
T_{**}(u\mathbf a\mathbf1_{E_P})(x)\). Let \(\mathbf A_P^*\) be the supremum of the norms of these partial sums on \(P\). Then the above weak-type \((1,1)\) estimate
of \(T_{**}\) and \eqref{eq:localsourcemass} give
\[
 |\{\mathbf A_P^*>\lambda m\}|\le\frac{C_\varpi}{\lambda m}\int_{E_P}u
 \le\frac{156\,C_\varpi}{\lambda}|P|.
\]
Note that the terms \(\boldsymbol\phi_J\) in \(\mathbf A_I\) use the same intervals \(L_J\) at every point of \(I\). Let \(J\supset I\) with \(|J|=2^j|I|\), \(x,z\in I\), and
\(y\in L_J\). Then \(|x-z|\le|I|\le2^{-j-1}(x-y)\), and hence, by
\eqref{eq:dinismooth},
\(|K(x,y)-K(z,y)|\le(x-y)^{-1}\varpi(2^{-j-1})\le(2^{j+1}|I|)^{-1}\varpi(2^{-j-1})\).
Since \(|L_J|\le3\cdot2^j|I|\) and \(a_J\le4m\), it follows that
\[
 \|\boldsymbol\phi_J(x)-\boldsymbol\phi_J(z)\|_{\mathcal H}
 \le\frac{\varpi(2^{-j-1})}{2^{j+1}|I|}a_J|L_J|\le6m\,\varpi(2^{-j-1}),
\]
and therefore
\[
 \operatorname*{ess\,sup}_{x,z\in I}
       \|\mathbf A_I(x)-\mathbf A_I(z)\|_{\mathcal H}
 \le6m\sum_{j\ge0}\varpi(2^{-j-1})
 \lesssim_{\varpi}m .
\]
Thus, the assumptions of Lemma~\ref{lem:commonlocal} hold with the
constants bounded in terms of $\varpi$, and hence this lemma gives the local estimate for the truncations at the dyadic lengths in \([2^{-n}|D|,|D|]\), uniformly in \(n\).

We now consider the truncations in \(T_{**}\). For any \(x\in D\) and any dyadic
\(h\), we have \(2h\le x-b_{I_h(x)}\le3h\). Let \(0<r<s\), and choose
dyadic \(h_0\) and \(h_1\) such that \(2h_0\le r<4h_0\) and
\(4h_1\le s<8h_1\). If \(h_0\le h_1\), then, by \eqref{eq:size}, replacing \(r\) and \(s\) by \(x-b_{I_{h_0}(x)}\) and
\(x-b_{I_{2h_1}(x)}\) changes the integral by at most
\[
 \frac1{2h_0}\int_{x-4h_0}^xu+\frac1{4h_1}\int_{x-8h_1}^xu\le4M^-u(x).
\]
If \(h_0>h_1\), then \(s<8h_1\le4h_0\le2r\), and hence, by
\eqref{eq:size},
\[
 \int_{r<x-y<s}|K(x,y)|u(y)\,dy\le\frac1r\int_{x-2r}^xu
 \le2M^-u(x).
\]
Moreover, if \(h\ge|D|\) and \(x\in D\), then \(I_h(x)\supset D\) and hence
\(L_{I_h(x)}\cap D=\varnothing\). Letting \(n\to\infty\) and
using the mixed maximal estimate \eqref{eq:dinimixedmax}, we obtain
\eqref{eq:dinilocal}.

Finally, \(T^{\mathrm{ref}}\) is an upward Calder\'on--Zygmund operator
with the kernel \(\overline{K(-y,-x)}\), which satisfies the same
assumptions as \(T\), and
\((T^{\mathrm{ref}})_{**}(\mathbf b_{\mathrm{ref}})=((T^*)_{**}\mathbf b)_{\mathrm{ref}}\).
We apply \eqref{eq:dinilocal} to \(T^{\mathrm{ref}}\) with
\((p,w,\sigma,D)\) replaced by
\((p',\sigma_{\mathrm{ref}},w_{\mathrm{ref}},-D)\). By
\eqref{eq:refconstants}, \(X_f\) is then replaced by \(X_d\), and we obtain
the desired bound for \((T^*)_{**}\). This completes
the proof of Lemma~\ref{lem:dinilocal}.
\end{proof}

\subsection{Positive Causal Averaging Operators}\label{sec:positive}

The positive averaging operators below control the oscillation at the boundaries of the testing intervals.

\begin{lemma}\label{lem:dinipositive}
Let $p\in(1,\infty)$, $w\in A_p^\uparrow$, $\sigma:=w^{-1/(p-1)}$, and let $X$
be as in \eqref{eq:Xfactors}. Let $\mathcal D$ be a dyadic system and, for any $i$, let
\[
 P_i f:=\sum_K\alpha_{i,K}\mathbf1_{K^+}\langle f\rangle_{K^-}
\]
with the coefficients satisfying
\[
 \Lambda:=\sup_{i,Q}\frac{1}{|Q|}
       \sum_{K\subset Q}|\alpha_{i,K}|\,|K|<\infty .
\]
Then, for any \(\{f_i\}_i\in L^p(\sigma;\ell^2)\),
\begin{equation}\label{eq:dinivectorpositive}
 \|\{P_i(\sigma f_i)\}_i\|_{L^p(w;\ell^2)}
 \lesssim_p \Lambda X\|\{f_i\}_i\|_{L^p(\sigma;\ell^2)} ,
\end{equation}
where the implicit positive constant depends only on $p$.
\end{lemma}

\begin{proof}
If $\Lambda=0$, then all the coefficients vanish. Thus, we may assume that
$\Lambda>0$, and we first consider finite families. Write
$P_i^{\mathrm{abs}}$ for the operator with the coefficients
$\{|\alpha_{i,K}|\}_K$. By the Cauchy--Schwarz inequality and
\eqref{eq:weightedembedding}, we find that
\[
 |\langle P_i^{\mathrm{abs}}f,g\rangle|
 \le 2\sum_K|\alpha_{i,K}|\,|K|\langle|f|\rangle_K\langle|g|\rangle_K
 \le 8\Lambda\|f\|_2\|g\|_2 .
\]
Note that, for any subfamily $\mathcal E$,
$(P_i)_{\mathcal E,\#}f\le P_i^{\mathrm{abs}}|f|$ and
$(P_i)^*_{\mathcal E,\#}g\le(P_i^{\mathrm{abs}})^*|g|$. Moreover, taking $Q:=K$
in the definition of $\Lambda$ gives $|\alpha_{i,K}|\le\Lambda$, and the kernel
of $\alpha_{i,K}\mathbf1_{K^+}\langle\cdot\rangle_{K^-}$ is
$2\alpha_{i,K}|K|^{-1}\mathbf1_{K^+}(x)\mathbf1_{K^-}(y)$. Thus, the kernels of
$P_i/(2\Lambda)$ satisfy Definition~\ref{def:dyadicoperator} with
parameters $(0,0)$. Applying Theorem~\ref{thm:mixeddyadicp} to this
diagonal family, we obtain \eqref{eq:dinivectorpositive} for finite
families. Finally, applying the monotone convergence theorem to the operators $P_i^{\mathrm{abs}}$, we extend the above estimate to
arbitrary families and obtain the absolute convergence almost everywhere
for any functions in the stated spaces. This completes the proof of Lemma~\ref{lem:dinipositive}.
\end{proof}

\subsection{Vector-Valued Estimates for Maximal and Hardy-Type Operators}
\label{sec:vectormax}

Fix an odd integer $M_0>16$. For any $j\in\{0,\ldots,M_0-1\}$ and
$k\in\mathbb Z$, let $r_{j,k}\in\{0,\ldots,M_0-1\}$ satisfy
$r_{j,k}\equiv j2^{-k}\pmod{M_0}$, and shift the dyadic intervals of length
$2^k$ by $2^kr_{j,k}/M_0$. Since $2r_{j,k+1}\equiv r_{j,k}\pmod{M_0}$, we
obtain $M_0$ dyadic systems, and, at any dyadic length $L$, the midpoints of
their intervals have the spacing $L/M_0<L/16$. Hence, if $J=(a,b)$ and
$I=(c,d)$ with $b<c$ are such that $(b,c)\cap[d-L/2,a+L/2]$ contains an
interval of length $L/16$, then one of these systems contains an interval $K$
of length $L$ with $J\subset K^-$ and $I\subset K^+$. Moreover, if the
selected intervals $K$, counted with multiplicity, have subsets
$W_K\subset K$ satisfying $|W_K|\ge c|K|$ and $\sum_K\mathbf1_{W_K}\le C_0$,
then, for any interval $R$,
\begin{equation}\label{eq:witnesspacking}
 \sum_{K\subset R}|K|\le c^{-1}\int_R\sum_{K\subset R}
              \mathbf1_{W_K}\le c^{-1}C_0|R| .
\end{equation}

We now prove the vector-valued maximal estimate. Let $h\ge0$ be bounded and
compactly supported. For any $k\in\mathbb Z$ and any component $U=(a,b)$ of
$\{M^-h>2^k\}$, let $E_U:=U\cap\{M^-h\le2^{k+1}\}$. Applying the rising sun
lemma \cite[Lemma~2.1]{Sawyer} to $M^-$ after a reflection, we find that
\[
 \int_a^x h > 2^k(x-a)\qquad (x\in(a,b)).
\]
Let $s\in2^{\mathbb Z}$ be such that $X_{U,s}:=(a+s,a+2s)$ meets $E_U$ in a
set of positive measure. Using the above property of the shifted dyadic
systems with $J:=(a,a+s/2)$ and $I:=X_{U,s}$, we choose an interval $K$ of
length $8s$ with midpoint in $(a+s/2,a+s)$ from one of these systems. Then
$(a,a+2s)\subset K$, which, together with the last estimate, further implies
that
\[
 \langle h\rangle_{K^-}\ge\frac{1}{4s}\int_a^{a+s/2}h
       >\frac{2^k}{8}.
\]
Thus, for almost every $x\in X_{U,s}\cap E_U$, we have
$M^-h(x)\le2^{k+1}<16\,\mathbf1_{K^+}(x)\langle h\rangle_{K^-}$, and hence
$M^-h\le16\sum_{K}\mathbf1_{K^+}\langle h\rangle_{K^-}$ almost everywhere,
where the summation is taken over all the selected intervals $K$.

To apply \eqref{eq:witnesspacking} to these intervals, choose $x\in X_{U,s}\cap E_U$. The one-sided level
set estimate \cite[Lemma~4]{MRRmax}, reflected to $M^-$, gives
\[
 \big|(a+s/2,x)\cap\{M^-h>2^{k+2}\}\big|
 \le \tfrac12(x-a-s/2).
\]
Thus, the set
\[
 W_K:=U\cap(a+s/2,a+2s)\cap\{2^k<M^-h\le2^{k+2}\}
 \subset K
\]
has measure at least $s/4=|K|/32$. At a point of this set, there
are at most two $k$, one component for each $k$, and at most two dyadic
$s$, since $s/2<x-a<2s$. Thus, \eqref{eq:witnesspacking} applies on every
dyadic system. We make the selections separately for each coordinate and apply
\eqref{eq:dinivectorpositive} on each dyadic system. Approximating \(|\sigma f_i|\)
from below by \(\mathbf1_{[-n,n]}\min\{|\sigma f_i|,n\}\le\sigma|f_i|\) with
\(n\in\mathbb N\) and using the monotone convergence
theorem, we obtain, for any \(\{f_i\}_i\in L^p(\sigma;\ell^2)\),
\begin{equation}\label{eq:dinivectormax}
 \|\{M^-(\sigma f_i)\}_i\|_{L^p(w;\ell^2)}
 \lesssim_p X\|\{f_i\}_i\|_{L^p(\sigma;\ell^2)} .
\end{equation}

We next consider Hardy-type operators. For any $b\in\mathbb R$ and $h\ge0$, let
\[
 H_bh(x):=\mathbf1_{(b,\infty)}(x)\int_{-\infty}^b\frac{h(y)}{x-y}\,dy
 \qquad\text{and}\qquad
 H_{B,\mathscr U}h(x):=\sum_{U\in\mathscr U}\mathbf1_U(x)
  \int_{B\cap(b_U-C|U|,b_U)}\frac{h(y)}{x-y}\,dy ,
\]
where $\mathscr U$ consists of pairwise disjoint subintervals of $B$,
$b_U:=\inf U$, and $C\ge4$ is fixed. For $x>b>y$, let $q:=x-b$ and $r:=b-y$. For $r\le q$, the contribution is at most
\[
 \int_{b-q}^{b}\frac{h(y)}{x-y}\,dy
 \le q^{-1}\int_{x-2q}^x h(y)\,dy\le 2M^-h(x),
\]
and, for each local family, there is at most one such contribution at
any point, since $\#\{U\in\mathscr U:x\in U\}\le1$. Now let $r>q$, and let $d\in2^{\mathbb Z}$ satisfy $d\le r<2d$. Then
\[
 y\in(b-2d,b-d],\qquad x\in(b,b+2d),\qquad\text{and}\qquad
 (x-y)^{-1}\le d^{-1} .
\]
Let $L:=8d$. Using
\[
 (b-d,b)\cap[b+2d-L/2,\,b-2d+L/2]=(b-d,b),
\]
which has length $L/8$, we find that one of the above shifted dyadic
systems contains an interval $K$ with $|K|=L$ such that
$(b-2d,b-d)\subset K^-$ and $(b,b+2d)\subset K^+$. Using this, $h\ge0$, and
$|K^-|=4d$, we conclude that
\[
 \mathbf1_{(b,b+2d)}(x)\int_{b-2d}^{b-d}\frac{h(y)}{x-y}\,dy
 \le\mathbf1_{K^+}(x)\frac1d\int_{K^-}h
 =4\,\mathbf1_{K^+}(x)\langle h\rangle_{K^-} .
\] For $H_{B,\mathscr U}$ and $b=b_U$, only $d\le C|U|$ occurs, and the sets
\[
 W_K:=\left(b+\frac{d}{4C},b+\frac{d}{2C}\right)
       \subset K^+\cap U
 \qquad\text{with}\qquad |K|=32C|W_K|
\]
are pairwise disjoint for different $U$ and different dyadic $d$. For $H_b$, we use the same sets with $U:=(b,\infty)$ and $C:=1$.
From \eqref{eq:witnesspacking}, \eqref{eq:dinivectorpositive}, and
\eqref{eq:dinivectormax}, we deduce that, for any
\(\{f_i\}_i\in L^p(\sigma;\ell^2)\),
\begin{equation}\label{eq:dinivectorhardy}
 \|\{H_i(\sigma |f_i|)\}_i\|_{L^p(w;\ell^2)}
 \lesssim_{p,C} X\|\{f_i\}_i\|_{L^p(\sigma;\ell^2)},
 \qquad H_i\in\{H_{b_i},H_{B_i,\mathscr U_i}\}.
\end{equation}

\subsection{Quadratic Tests for the Truncated Operators}
\label{sec:diniquadratictests}

We first show that the truncation $T_W$ in \eqref{eq:dinitruncation} has
finite norm. Fix $h\in W$. For any dyadic interval $I=[a,a+h)$, the dyadic
intervals $J$ forming $L_I$ have length $h$, and their left endpoints are
$a-3h$, $a-4h$, or $a-5h$. Since $J\subset(a-5h,a)$, $I\subset(a,a+5h)$, and,
by \eqref{eq:size} and \eqref{eq:dinilaggeometry}, $|K(x,y)|\le(2h)^{-1}$
for any $x\in I$ and $y\in J$, H\"older's inequality gives
\[
 \int_I\left|\int_J K(x,y)f(y)\,d\sigma(y)\right|^p\,dw(x)
 \le \frac{w(I)\sigma(J)^{p-1}}{(2h)^p}\int_J |f|^p\,d\sigma
 \le A\Bigl(\frac52\Bigr)^p\int_J |f|^p\,d\sigma .
\]
For any fixed $k\in\{3,4,5\}$, the dyadic intervals $I$ are pairwise
disjoint, and so are the corresponding intervals $J$ with the left endpoint
$a-kh$. Summing over $I$, over $k\in\{3,4,5\}$, and then over $h\in W$, we
obtain
\begin{equation}\label{eq:dinifinitenorm}
 N_W:=\|T_W(\sigma\cdot)\|_{L^p(\sigma)\to L^p(w)}
       \lesssim_p (\# W) A^{1/p}<\infty .
\end{equation}

By \eqref{eq:dinitruncation}, we have \(|T_Wf|\le T_{**}f\), and
\(|(T_W)^{\mathrm{ref}}g|\le(T^{\mathrm{ref}})_{**}g\). 
Thus, Lemma~\ref{lem:dinilocal} gives
\eqref{eq:dinidiagonallocal} for the family whose coordinates are all equal
to \(T_W\), with \(C_f\lesssim_{p,\varpi}X_f\) and
\(C_d\lesssim_{p,\varpi}X_d\). Moreover, by the proof of
Lemma~\ref{lem:dinicompression}, the localized operators of \(T_W\) have
norm \(O_p(N_W)\).

Let $U$ be a stopping child of $B$. Then each test
interval $Q$ with $\pi_G(Q)=B$ satisfies $Q\cap U=\varnothing$ or
$Q\supsetneq U$, and hence $\mathbf1_Q$ is constant on $U$. Let
$b:=\inf U$. For any $x\in U$ and any $f$, we have
$L_{B,i}(f)(x)=L_i(f\mathbf1_{B\setminus U})(x)$, and, by causality, only the
part of $f\mathbf1_{B\setminus U}$ on $(-\infty,b)$ contributes. Thus, every
coordinate of $W_B$ on $U$ has the form
$x\mapsto\int_{B\cap(-\infty,b)}K_W(x,y)\sigma(y)g(y)\,dy$ with
$|g|_{\ell^2}\le3G_B$, by \eqref{eq:diniextras} and the bound for the direct
coordinates. For any
$x,x'\in U$ and
$y<b-C|U|$, the two endpoint conditions in \eqref{eq:dinitruncation} do not depend on $x\in U$. Indeed, if an endpoint length $h$ is not less than
$|U|$, this follows from dyadic nesting; if $h<|U|$, then
\[
 b_{I_h(x)}\ge x-3h>b-3|U|>y\qquad(x\in U).
\]
Thus, on the annuli
\(S_j:=\{y\in B:2^j C|U|\le b-y<2^{j+1}C|U|\}\) with \(j\in\mathbb Z_+\), we
have \(|x-x'|/(x-y)\le2^{-j}/C\), and hence, by \eqref{eq:dinismooth}, for
any \(z\in U\),
\begin{align*}
 &\left|\int_{B\cap(-\infty,b-C|U|)}[K_W(x,y)-K_W(x',y)]\sigma(y)g(y)\,dy\right|\\
 &\qquad\le3G_B\sum_{j\ge0}\frac{\varpi(2^{-j}/C)}{2^jC|U|}\sigma(S_j)
 \le12G_B\sum_{j\ge0}\varpi(2^{-j}/C)\,M^-(\sigma\mathbf1_B)(z)
 \le C_{\varpi}G_BM^-(\sigma\mathbf1_B)(z),
\end{align*}
where we used \(S_j\subset(z-2^{j+2}C|U|,z)\) and
\[
 \sum_{j\ge0}\varpi(2^{-j}/C)
 \le\sum_{j\ge1}\varpi(2^{-j})
 \le\frac1{\log2}\int_0^1\varpi(t)\,\frac{dt}{t}
 \qquad(C\ge4).
\]
For the near part, by
\eqref{eq:size}, we have
\[
 \left|\int_{B\cap(b-C|U|,b)}K_W(x,y)\sigma(y)g(y)\,dy\right|
 \le3G_BH_{B,\operatorname{ch}_G(B)}(\sigma\mathbf1_B)(x)\qquad(x\in U).
\]
Let
\[
 \Phi_B:=H_{B,\operatorname{ch}_G(B)}(\sigma\mathbf1_B)
                  +C_{\varpi}M^-(\sigma\mathbf1_B).
\]
Combining the last two estimates, we find that, for any $x,x'\in U$,
\[
 |W_B(x)-W_B(x')|_{\ell^2}
 \lesssim G_B\big(\Phi_B(x)+\Phi_B(x')\big).
\]
Taking the $w$-average in $x'$ over $U$, we then obtain
\[
 |W_B-C_B|_{\ell^2}\mathbf1_U
 \lesssim G_B\mathbf1_U\big(\Phi_B+\langle\Phi_B\rangle_U^w\big).
\]
Since the stopping children $U$ of $B$ are pairwise disjoint dyadic
intervals, we have
\(\sum_U\mathbf1_U\langle\Phi_B\rangle_U^w\le M_w^{\mathcal D}\Phi_B\), which,
together with \eqref{eq:relativevectormax} for \(\mu:=w\,dx\) applied to
\(\{G_B\Phi_B\}_B\), further implies that
\[
 \left\|\left(\sum_B |W_B-C_B|_{\ell^2}^2\right)^{1/2}\right\|_{L^p(w)}
 \lesssim_p\left\|\left(\sum_B G_B^2\Phi_B^2\right)^{1/2}\right\|_{L^p(w)} .
\] Applying
\eqref{eq:dinivectormax} and \eqref{eq:dinivectorhardy} to the functions $\{G_B\mathbf1_B\}_B$ and using \eqref{eq:dinistopbudget}, we find that
\[
 \left\|\left(\sum_B G_B^2\Phi_B^2\right)^{1/2}\right\|_{L^p(w)}
 \lesssim_{p,\varpi} X
           \|\{G_B\mathbf1_B\}\|_{L^p(\sigma;\ell^2)}
 \lesssim_{p,\varpi} X\|G\|_{L^p(\sigma)} .
\]
Consequently, Lemma~\ref{lem:dinicompression} proves that, for any
$p\in(2,\infty)$ and $t:=p'/2$,
\begin{equation}\label{eq:diniquadratic}
 \mathcal Q_p(T_W;\sigma,w)+\mathcal Q_{p'}(T_W^*;w,\sigma)
 \lesssim_{p,\varpi} X+X^{1-t}N_W^t .
\end{equation}
When $p=2$, the right-hand side of \eqref{eq:diniquadratic} can be replaced
by $C_{\varpi}X$. When $p\in(1,2)$, applying the case $p'\in(2,\infty)$ to
\((T_W)^{\mathrm{ref}}\) with \(w\) replaced by \(\sigma_{\mathrm{ref}}\),
and using \eqref{eq:refpairing}, \eqref{eq:refconstants}, and
\eqref{eq:reftest}, we obtain \eqref{eq:diniquadratic} with $t:=p/2$ and
with the same \(X\) and \(N_W\). Since \(N_W\) is finite by \eqref{eq:dinifinitenorm},
\eqref{eq:sharedabsorption} bounds \(N_W\) once \(N_W\) is bounded by the
two quadratic tests and $X$, which is the content of the next
subsection.

\subsection{The Weighted Martingale Estimate}\label{sec:martingale}

Throughout this subsection, let
\(\mathcal Q_p(T_W):=\mathcal Q_p(T_W;\sigma,w)\) and
\(\mathcal Q_{p'}(T_W^*):=\mathcal Q_{p'}(T_W^*;w,\sigma)\), where the
testing constants are as in \eqref{eq:quadraticlocal}. We bound the norm of $T_W$ by its quadratic
tests as follows.

\begin{lemma}\label{lem:dinibridge}
Let $p\in(1,\infty)$ and $w\in A_p^\uparrow$. Then, for
any set \(W\) of dyadic lengths as in \eqref{eq:dinitruncation},
\begin{equation}\label{eq:dinibridge}
 N_W\lesssim_{p,\varpi}
 X+\mathcal Q_p(T_W)+\mathcal Q_{p'}(T_W^*),
\end{equation}
where $N_W$ is as in \eqref{eq:dinifinitenorm} and the implicit positive
constant depends only on $p$ and $\varpi$.
\end{lemma}

To prove Lemma~\ref{lem:dinibridge}, we first record the
geometry of the intervals $L_I$ and the choice of the parameters \(n_k\). For any dyadic interval
\(I\) of length \(h\), the interval \(L_I\) in
\eqref{eq:dinitruncation} is a union of two or three dyadic intervals \(J\) of length
\(h\). Throughout this subsection, \((I,J)\) denotes such a pair with
\(h\in W\). For any fixed \(J\), there are at most three corresponding
\(I\) of length \(h\), and, since \(J\subset L_I\), \eqref{eq:dinilaggeometry}
gives \(2h\le x-y\le6h\) for any \(x\in I\) and \(y\in J\). For any fixed
\(x\), the intervals \(L_{I_h(x)}\) over all \(h\in2^{\mathbb Z}\) partition \((-\infty,x)\) up to endpoints, since
\[
 2h\le x-b_{I_h(x)}\le3h,\qquad
 \lim_{h\downarrow0} b_{I_h(x)}=x,\qquad\text{and}\qquad
 \lim_{h\uparrow\infty} b_{I_h(x)}=-\infty .
\]
Thus, for almost every \(y<x\), there exists a unique \(h\in2^{\mathbb Z}\) such
that \(y\in L_{I_h(x)}\), and the pair \((x,y)\) occurs in the sum for
\(T_W\) exactly when \(h\in W\).

We next fix the parameters used in the proof. Let \(\Omega_0:=\Omega_1:=1\) and,
for any integer \(n\ge2\), let
\(\Omega_n:=\min\{1,\varpi(2^{-n})+2^{-n}\}\). Then
\(\{\Omega_n\}_{n\in\mathbb Z_+}\) is nonincreasing and
\(2^{-n}\le\Omega_n\le1\); it bounds the kernel oscillations at the relative
dyadic resolution \(2^{-n}\) (see \eqref{eq:KWosc} below). For any
$k\in\mathbb Z_+$, let
\[
 n_k:=\min\{n\in\mathbb Z_+:\Omega_n\le2^{-k}\},\qquad
 \beta_k:=2^{-k},\qquad\text{and}\qquad r_k:=n_{k+1}+10 .
\]
If \(n_k=n_{k+1}\), then the range \([n_k,n_{k+1})\) is empty, and these ranges cover all the depths, since \(n_0=0\) and \(n_k\to\infty\) as $k\to\infty$. Moreover,
\begin{equation}\label{eq:dinibands}
 \Theta_\varpi:=\sum_{k\ge0}\beta_kr_k
 \lesssim 1+\sum_{n\ge0}\Omega_n
 \lesssim 1+\int_0^1\varpi(t)\,\frac{dt}{t}.
\end{equation}
Indeed, \(n_{k+1}>n\) if and only if \(\Omega_n>2^{-k-1}\), and hence
\(\sum_{k:n_{k+1}>n}2^{-k}\le4\Omega_n\). For any \(k\in\mathbb Z_+\), consider the Haar intervals \(Q\) with
\[
             |Q|=h2^{-n},\qquad n_k\le n<n_{k+1},
\]
and, for any \(s\in\{0,\ldots,r_k-1\}\), consider the class of \(h\in2^{\mathbb Z}\) with \(\log_2h\equiv s\pmod{r_k}\). Since \(r_k>n_{k+1}\), in each such class, each Haar interval \(Q\) determines at most one \(h\) with
\(|Q|\le h<2^{n_{k+1}}|Q|\). The resulting multiplicities of the dyadic intervals
\(I\) and \(J\) are counted explicitly where they are used below.

We also need an oscillation estimate for the kernel \(K_W\) of \(T_W\). Its two endpoint conditions in \eqref{eq:dinitruncation} have the form \(y<b_{I_h(x)}\). Let \(x\) and \(x'\)
belong to a common dyadic interval of length \(d2^{-n}\) and assume that
\(d\le x-y\le6d\) and \(d\le x'-y\le6d\). If \(h\ge d2^{-n}\), then such a condition does not depend on the point of that dyadic interval. If \(h<d2^{-n}\) and \(n\ge2\), then
\[
 3h<d\le\min\{x-y,x'-y\},
\]
and hence the condition holds at both points. Thus, the two endpoint conditions agree
when \(n\ge2\), and the regularity of \(K\) gives
\begin{equation}\label{eq:KWosc}
 |K_W(x,y)-K_W(x',y)|\lesssim\Omega_n/d .
\end{equation}
For \(n\in\{0,1\}\), \eqref{eq:size} gives directly
\(|K_W(x,y)|+|K_W(x',y)|\le2/d=2\Omega_n/d\).
Applying the same argument to the kernel \(\overline{K_W(-y,-x)}\) of
\((T_W)^{\mathrm{ref}}\) on \(-\mathcal D\), we also obtain
\(|K_W(x,y)-K_W(x,y')|\lesssim\Omega_n/d\) whenever \(y\) and \(y'\) belong
to a common dyadic interval of length \(d2^{-n}\) with \(n\ge2\),
\(d\le x-y\le6d\), and \(d\le x-y'\le6d\).

We now prove Lemma~\ref{lem:dinibridge}.

\begin{proof}[Proof of Lemma~\ref{lem:dinibridge}]
By density, it suffices to show that
\(|\langle T_W(\sigma f),g\rangle_w|\) is bounded by the right-hand side of
\eqref{eq:dinibridge} for any bounded compactly supported functions \(f\)
and \(g\) with \(\|f\|_{L^p(\sigma)}=\|g\|_{L^{p'}(w)}=1\). Splitting \(f\)
and \(g\) into their real and imaginary parts, we may assume that \(f\) and
\(g\) are real-valued. Fix a dyadic interval \(D\) containing
\(\operatorname{supp}f\cup\operatorname{supp}g\), and let
\(f_D:=f-\langle f\rangle_D^\sigma\mathbf1_D\) and
\(g_D:=g-\langle g\rangle_D^w\mathbf1_D\). Then
\[
 \langle T_W(\sigma f),g\rangle_w
 =\langle f\rangle_D^\sigma\langle\mathbf1_DT_W(\sigma\mathbf1_D),g\rangle_w
 +\langle g\rangle_D^w\langle f_D,\mathbf1_DT_W^*(w\mathbf1_D)\rangle_\sigma
 +\langle T_W(\sigma f_D),g_D\rangle_w .
\]
Since \(|T_W h|\le T_{**}h\) and \(|T_W^*h|\le(T^*)_{**}h\) (see
Subsection~\ref{sec:diniquadratictests}), Lemma~\ref{lem:dinilocal} with
\(\mathbf a:=1\) and \(\mathbf b:=1\), H\"older's inequality, and
\(|\langle f\rangle_D^\sigma|\sigma(D)^{1/p}\le1\) and
\(|\langle g\rangle_D^w|w(D)^{1/p'}\le1\) show that the first two terms on
the right-hand side are bounded by \(CX_f\) and \(2CX_d\), respectively.
For the remaining pairing, replace \(f,g\) by \(f_D,g_D\) and keep the
notation \(f,g\). We have
\[
 \langle f\rangle_D^\sigma=\langle g\rangle_D^w=0,
 \qquad
 \|f\|_{L^p(\sigma)}\le2,\qquad
 \|g\|_{L^{p'}(w)}\le2 .
\]
By density and the finite norm bound
\eqref{eq:dinifinitenorm}, replacing \(f\) and \(g\), respectively, by their
conditional expectations with respect to \(\sigma\) and \(w\) on the dyadic
subintervals of \(D\) of a fixed length, we may assume that the means on
\(D\) and the above norm bounds are preserved. In this case, we have
\[
 f=\sum_{P\subset D}\Delta_P^\sigma f
 \qquad\text{and}\qquad
 g=\sum_{Q\subset D}\Delta_Q^wg ,
\]
where both sums are finite. In what follows, for the square functions and
the coordinatewise maxima of the Haar partial sums of \(f\) and \(g\), we
use Lemma~\ref{lem:relativevector} with \(\mu:=\sigma\) and \(\mu:=w\),
respectively. We bound \(\langle T_W(\sigma f),g\rangle_w\) in the
following five steps.

\emph{Step 1: Partition of the Haar pairings.} Write
\(f_P:=\Delta_P^\sigma f\), \(g_Q:=\Delta_Q^w g\), and
\(\mathcal B(a,b):=\langle T_W(\sigma a),b\rangle_w\). When \(Q\subsetneq P\),
write \(U\) and \(U'\) for the child of \(P\) containing \(Q\) and its
sibling, respectively. When \(P\subsetneq Q\), write \(V\) and \(V'\) for the
child of \(Q\) containing \(P\) and its sibling, respectively. By causality, we have
\begin{align*}
 \sum_{P,Q}\mathcal B(f_P,g_Q)
 &=\sum_{P<Q}\mathcal B(f_P,g_Q)\\
 &\quad+\sum_P\left[
     \sum_{U\in\operatorname{ch}(P)}
          \mathcal B(\mathbf1_U f_P,\mathbf1_U g_P)
     +\mathcal B(\mathbf1_{P^-}f_P,\mathbf1_{P^+}g_P)\right]\\
 &\quad+\sum_{Q\subsetneq P}
      \left[\mathcal B(\mathbf1_U f_P,g_Q)
           +\mathcal B(\mathbf1_{U'} f_P,g_Q)\right]\\
 &\quad+\sum_{P\subsetneq Q}
      \left[\mathcal B(f_P,\mathbf1_V g_Q)
           +\mathcal B(f_P,\mathbf1_{V'}g_Q)\right].
\end{align*}
In each of the last two sums, the smaller Haar interval lies in \(U\) or in \(V\), respectively; the first term restricts the function of the larger Haar interval to this child, and the second one restricts it to the sibling. By \eqref{eq:refpairing},
\(\mathcal B(a,b)=\overline{\langle (T_W)^{\mathrm{ref}}(w_{\mathrm{ref}}b_{\mathrm{ref}}),a_{\mathrm{ref}}\rangle_{\sigma_{\mathrm{ref}}}}\),
and hence the reversed containment \(P\subsetneq Q\) for \(T_W\) is the
above containment for \((T_W)^{\mathrm{ref}}\) with
\((\sigma,w,f,g)\) replaced by
\((w_{\mathrm{ref}},\sigma_{\mathrm{ref}},g_{\mathrm{ref}},f_{\mathrm{ref}})\).

\emph{Step 2: The terms with disjoint intervals or with the sibling.} We first consider
the disjoint intervals \(P<Q\). For a pair \((I,J)\) as above whose rectangle
\(I\times J\) meets \(Q\times P\), let \(L:=P\vee Q\) and let \(b\) be its midpoint. By
\eqref{eq:dinilaggeometry} and \(x,y\in L\), the points
\((x,y)\in(I\times J)\cap(Q\times P)\) satisfy \(2h\le x-y<|L|\). Thus,
\(h<|L|/2\); since \(J\cap P\ne\varnothing\), \(P\subset L^-\), and
\(|J|=h\le|L^-|\), dyadic nesting gives \(J\subset L^-\), and similarly
\(I\subset L^+\). In particular, \(I\vee J=L\).

For the case \(J\subsetneq P\), we collect the admissible coarse Haar intervals on the left into
\[
 f_L:=\sum_{\substack{P\subset L^-\\
                 \operatorname{dist}(P,b)\le6|P|}}\Delta_P^\sigma f ,
\]
and
\[
 g_L:=\sum_{\substack{Q\subset L^+\\
                 \operatorname{dist}(Q,b)\le6|Q|}}\Delta_Q^w g .
\] Each Haar interval occurs in at most
seven of these projections, that is, for any \(P\),
\[
 \#\{L:\ P\subset L^-,\ \operatorname{dist}(P,b_L)\le6|P|\}\le7 ,
\]
where \(b_L\) is the midpoint of \(L\). Indeed, \(b_L\) is an endpoint of a dyadic interval of
length \(|P|\) in \([\sup P,\sup P+6|P|]\), and the midpoint of a dyadic
interval determines this interval. Moreover, if \(J\subsetneq P\subset L^-\),
then \(\operatorname{dist}(P,b)\le\operatorname{dist}(J,b)\le6h<6|P|\), so that
every such \(P\) is admissible; since the Haar terms supported in \(J\) have
mean zero there, we obtain
\(\langle f_L\rangle_J^\sigma=\sum_{J\subsetneq P\subset L^-}(\Delta_P^\sigma f)|_J\).
When \(Q\supsetneq I\) as well, applying \eqref{eq:size}, we obtain the bound
\[
 \sum_L\iint_{L^+\times L^-}\frac{|f_L(y)|\,|g_L(x)|}{x-y}
                 \,d\sigma(y)\,dw(x).
\]
Indeed, on each rectangle,
\[
 \frac{1}{h}\int_J|f_L|\,d\sigma\int_I|g_L|\,dw
 \le 6\iint_{I\times J}\frac{|f_L(y)|\,|g_L(x)|}{x-y}\,
                                      d\sigma(y)\,dw(x),
\]
and, for almost every \((x,y)\), at most one \(h\in W\) gives
\((x,y)\in I\times J\). The Hardy-type estimate \eqref{eq:dinivectorhardy} and
\eqref{eq:dinilabeledhaar} give the bound \(CX\|f\|_{L^p(\sigma)}
\|g\|_{L^{p'}(w)}\). The same reduction applies to the nested intervals in
the opposite children of \(P=L\) with \(f_L:=\Delta_L^\sigma f\). In that
case, \(2h\le x-y\le |L|\), so that \(h\le |L|/2\) and \(I\) and \(J\) are
contained in the opposite children.

Suppose next that \(J\subsetneq P\) and \(Q\subset I\). Fix
\(m\in\mathbb Z_+\) and restrict to \(|Q|=2^{-m}h\) and \(Q\subset I\).
The sum of the coarse Haar terms on $J$ equals $\langle f_L\rangle_J^\sigma$.
By \(\int_Q\Delta_Q^wg\,dw=0\) and \eqref{eq:KWosc} with \(d:=2h\), we have
\begin{align*}
 &\left|\int_Q\int_JK(x,y)\langle f_L\rangle_J^\sigma
          \Delta_Q^wg(x)\,d\sigma(y)\,dw(x)\right|\\
 &\qquad\le\frac{C\Omega_m}{h}\sigma(J)|\langle f_L\rangle_J^\sigma|
                    \int_Q|\Delta_Q^wg|\,dw\\
 &\qquad\le\frac{C\Omega_m}{h}\int_J|f_L|\,d\sigma
                    \int_Q|\Delta_Q^wg|\,dw .
\end{align*}
Since \(x-y\ge2h\), we have \(b-y\ge h\) or \(x-b>h\). We split according to
\(b-y\ge h\) or \(b-y<h\); these conditions select whole \(J\), since \(b\)
is an endpoint of a dyadic interval of length \(h\). In the first case, \(h\le b-y\le6h\). For fixed \(L\) and \(y\), there are
at most three pairs \((h,J)\) with \(y\in J\) and \(h\le b-y\le6h\), and, for
each of them, at most three \(I\) with \(J\subset L_I\). Hence
\[
 \sum_{(L,h,I,J)}|\mathbf1_Jf_L|^2\le9\sum_L|f_L|^2 .
\]
At fixed \(m\), each \(Q\) determines \(h=2^m|Q|\) and the dyadic interval
\(I\supset Q\) of length \(h\); moreover, there are at most three \(J\) with
\(J\subset L_I\), and \(L=I\vee J\). Since the intervals \(Q\) in each sum below
are pairwise disjoint, it follows that
\[
 \sum_{(L,h,I,J)}\Biggl(\sum_{\substack{Q\subset I\\|Q|=2^{-m}h}}
                        |\Delta_Q^w g|\Biggr)^2
 \le3\sum_Q|\Delta_Q^wg|^2 .
\]
We apply \eqref{eq:dinivectormax} to the functions \(\mathbf1_Jf_L\) and use
these two estimates. In the second case, \(h<x-b\le6h\). For fixed \(L\) and
\(x\), there are at most three pairs \((h,I)\) with \(x\in I\) and
\(h<x-b\le6h\), and, for each of them, at most three \(J\). We sum the
coordinates over these triples \((h,I,J)\) and apply the Hardy-type
estimate \eqref{eq:dinivectorhardy} to \(f_L\). By the Cauchy--Schwarz
inequality and the above count for \(Q\), we have
\[
 \sum_L\Biggl(\sum_{(h,I,J)}\sum_{\substack{Q\subset I\\|Q|=2^{-m}h}}
                        |\Delta_Q^w g|\Biggr)^2
 \le27\sum_Q|\Delta_Q^wg|^2 ,
\]
where, for each \(L\), the triples \((h,I,J)\) are those in the second case.
Each case costs at most
\(CX\Omega_m\|f\|_{L^p(\sigma)}\|g\|_{L^{p'}(w)}\), which is summable over
\(m\). Applying the above estimate to \((T_W)^{\mathrm{ref}}\) with
\((\sigma,w,f,g)\) replaced by
\((w_{\mathrm{ref}},\sigma_{\mathrm{ref}},g_{\mathrm{ref}},f_{\mathrm{ref}})\)
and using \eqref{eq:refpairing} and \eqref{eq:refconstants}, we obtain the
estimate for the case \(P\subset J\) and \(Q\supsetneq I\). For the terms \(\mathcal B(f_P,\mathbf1_{V'}g_Q)\) with \(P\subsetneq Q\), we
apply both estimates above to \((T_W)^{\mathrm{ref}}\) in the same way.

On the terms with \(P\subset J\) and \(Q\subset I\), we subtract both
weighted means from the kernel. Let
\[
 K_{I,J}^0:=(1-E_J^\sigma)(1-E_I^w)K
 \qquad\text{and}\qquad
 E_n:=E_n^wE_n^\sigma ,
\]
where \(E_n^w\) and \(E_n^\sigma\) average on the dyadic intervals in \(I\) and in \(J\), respectively, at resolution \(h2^{-n}\). Since \(n_0=0\) and \(E_0K_{I,J}^0=0\), the function
\(K_{I,J}^0\) is the sum over \(k\) of
\((E_{n_{k+1}}-E_{n_k})K_{I,J}^0\), and, by \eqref{eq:KWosc} in both variables,
\[
 |(E_{n_{k+1}}-E_{n_k})K_{I,J}^0|
 \le2\sup_{n\ge n_k}|E_nK_{I,J}^0-K_{I,J}^0|
 \le\frac{C\Omega_{n_k}}h\le\frac{C\beta_k}h .
\]
Let
\[
 f_{J,k}:=\sum_{\substack{P\subset J\\|P|>2^{-n_{k+1}}h}}
             \Delta_P^\sigma f
 \qquad\text{and}\qquad
 g_{I,k}:=\sum_{\substack{Q\subset I\\|Q|>2^{-n_{k+1}}h}}
             \Delta_Q^w g .
\]
Since the detail \((E_{n_{k+1}}-E_{n_k})K_{I,J}^0\) is constant on the dyadic intervals of
length \(2^{-n_{k+1}}h\) in each variable, we have
\[
 \iint_{I\times J}(E_{n_{k+1}}-E_{n_k})K_{I,J}^0\,f\,g\,d\sigma\,dw
 =\iint_{I\times J}(E_{n_{k+1}}-E_{n_k})K_{I,J}^0\,f_{J,k}\,g_{I,k}\,d\sigma\,dw .
\]
For a fixed class of lengths \(h\) as above and any Haar interval \(P\), the length
\(|P|\) fixes at most one \(h\) in that class with
\(|P|\le h<2^{n_{k+1}}|P|\), the dyadic interval \(J\supset P\) of length \(h\) is unique,
and there are at most three dyadic intervals \(I\). Similarly, for any Haar
interval \(Q\) of \(g\), the length \(|Q|\) fixes at most one \(h\) in that
class with \(|Q|\le h<2^{n_{k+1}}|Q|\), the dyadic interval \(I\supset Q\) of length
\(h\) is unique, and there are at most three dyadic intervals \(J\). Thus, by \eqref{eq:halfsquare} and
\eqref{eq:dinilabeledhaar}, we find that
\begin{align*}
 &\sum_{(I,J)\,\text{in the class}}
   \left|\iint_{I\times J}
     (E_{n_{k+1}}-E_{n_k})K_{I,J}^0
               f_{J,k}g_{I,k}\,d\sigma\,dw\right|\\
 &\qquad \lesssim \beta_k\sum_{I,J}\int_I
                 \langle\sigma |f_{J,k}|\rangle_J |g_{I,k}|\,dw
 \lesssim_p \beta_k X\|f\|_{L^p(\sigma)}
                                  \|g\|_{L^{p'}(w)} .
\end{align*}
Summing over the \(r_k\) classes and then over \(k\), we obtain the bound
\(\sum_k r_k\beta_kX\|f\|_{L^p(\sigma)}\|g\|_{L^{p'}(w)}
=\Theta_\varpi X\|f\|_{L^p(\sigma)}\|g\|_{L^{p'}(w)}\).

Finally, let \(P=Q\). Write \(d_P\) for the constant value of
\(f_P:=\Delta_P^\sigma f\) on \(P^-\). By \eqref{eq:size}, we have
\[
 |\mathcal B(\mathbf1_{P^-}f_P,\mathbf1_{P^+}g_P)|
 \le\int H_{P,\{P^+\}}(\sigma |d_P|\mathbf1_{P^-})\,
                \mathbf1_{P^+}|g_P|\,dw .
\]
Notice that
\[
 \sum_P |d_P|^2\mathbf1_{P^-}\le\sum_P|\Delta_P^\sigma f|^2
 \qquad\text{and}\qquad
 \sum_P \mathbf1_{P^+}|g_P|^2\le\sum_P|\Delta_P^w g|^2 .
\]
Summing the estimate for \(\mathcal B(\mathbf1_{P^-}f_P,\mathbf1_{P^+}g_P)\) over \(P\)
and applying H\"older's inequality, \eqref{eq:dinivectorhardy}, and
Lemma~\ref{lem:relativevector}, we conclude that
\[
 \sum_P|\mathcal B(\mathbf1_{P^-}f_P,\mathbf1_{P^+}g_P)|
 \le CX\|f\|_{L^p(\sigma)}\|g\|_{L^{p'}(w)} .
\]
 On the other hand, for any
\(P\) and any child \(U\) of \(P\), let \(a_U\) be the constant value of
\(\Delta_P^\sigma f\) on \(U\). Then we have
\[
 \sum_P\sum_{U\in\operatorname{ch}(P)}
   \mathcal B(\mathbf1_Uf_P,\mathbf1_Ug_P)
 =\sum_P\sum_{U\in\operatorname{ch}(P)}
   a_U\bigl\langle\mathbf1_UT_W(\sigma\mathbf1_U),g_P\bigr\rangle_w .
\]
By the Cauchy--Schwarz inequality, H\"older's inequality, and
\eqref{eq:quadraticlocal} with the coefficients \(\{a_U\}_U\), its
absolute value is at most
\[
 \mathcal Q_p(T_W)
 \Bigl\|\Bigl(\sum_{P,U}|a_U|^2\mathbf1_U\Bigr)^{1/2}\Bigr\|_{L^p(\sigma)}
 \Bigl\|\Bigl(\sum_P|g_P|^2\Bigr)^{1/2}\Bigr\|_{L^{p'}(w)}
 \lesssim_p\mathcal Q_p(T_W)\|f\|_{L^p(\sigma)}\|g\|_{L^{p'}(w)} ,
\]
where, in the last step, we used
\(\sum_{P,U}|a_U|^2\mathbf1_U=\sum_P|\Delta_P^\sigma f|^2\) and
Lemma~\ref{lem:relativevector}.

\emph{Step 3: The terms within one child and the stopping construction.}
We first treat the terms \(\mathcal B(\mathbf1_Uf_P,g_Q)\) with \(Q\subsetneq P\); the terms \(\mathcal B(f_P,\mathbf1_Vg_Q)\) with \(P\subsetneq Q\) are treated at the end of the proof. Let \(U\) be the child of the Haar interval of \(f\) containing \(Q\), and let
\[
 c_U:=\langle f\rangle_U^\sigma
                  -\langle f\rangle_{\operatorname{par}U}^\sigma
 \qquad\text{and}\qquad
 P_U^w g:=\sum_{Q\subset U}\Delta_Q^w g .
\]
Then the contribution under consideration is
\begin{equation}\label{eq:dinisamechild}
                  \sum_{U\subsetneq D}c_U
                        \langle T_W(\sigma\mathbf1_U),P_U^w g\rangle_w .
\end{equation}

The stopping construction must control both Haar coefficients and
their sums over several generations. We specify the functions used for this
purpose before choosing the stopping intervals. For any \(h\in W\) and any \(k\in\mathbb Z_+\), let
\[
 f_{h,k}:=\sum_{h2^{-n_{k+1}}\le |P|\le2h}\Delta_P^\sigma f
 \qquad\text{and}\qquad
 V_1:=\left(\sum_{k,h}\beta_k
              |M_\sigma^{\mathcal D} f_{h,k}|^2\right)^{1/2}.
\]
For any left endpoint \(b>\inf D\) that occurs among the subintervals of
\(D\), let \(R_b\) be the largest dyadic subinterval of \(D\) starting at
\(b\), and let
\[
 f_b:=\sum_{\substack{U\subset R_b\\\inf U=b}}
                  \Delta_{\operatorname{par}U}^\sigma f,\qquad
 V_2:=\left(\sum_b |M_\sigma^{\mathcal D} f_b|^2\right)^{1/2},\qquad\text{and}\qquad
 V:=|f|+V_1+V_2 .
\]
For any Haar interval \(P\) and any \(k\), we have
\(\#\{h:\ h2^{-n_{k+1}}\le|P|\le2h\}\le n_{k+1}+2\le r_k\), and hence
\[
 \sup_P\sum_{k,h}\beta_k\mathbf1_{\{h2^{-n_{k+1}}\le|P|\le2h\}}
 \le\sum_k\beta_kr_k=\Theta_\varpi ,
\]
where $\Theta_\varpi<\infty$ by \eqref{eq:dinibands}. Moreover, each Haar interval appears in at most two of the \(f_b\), since
\(b\) is either its left endpoint or its midpoint. By
\eqref{eq:relativevectormax} and \eqref{eq:dinilabeledhaar}, we find that
\begin{equation}\label{eq:dinivaux}
        \|V\|_{L^p(\sigma)}
          \lesssim_p(1+\Theta_\varpi^{1/2})\|f\|_{L^p(\sigma)} .
\end{equation}

Let \(\mathcal F\) be the principal intervals of \(V\) with respect to
\(\sigma\), starting at \(D\). It suffices to consider the dyadic subintervals of \(D\) that are not
shorter than the shortest Haar interval in the finite Haar expansions of
\(f\) and \(g\). A stopping child of
\(F\) is a maximal strict subinterval whose average of \(V\) is more than
four times that on \(F\). Write \(\pi(U)\) for the smallest principal
interval containing \(U\) and \(\widehat S\) for the principal parent of
\(S\), and let
\[
 \alpha_S:=\langle f\rangle_{\operatorname{par}S}^\sigma
 \qquad\text{and}\qquad
 v_F:=\langle V\rangle_F^\sigma .
\]
Since \(\operatorname{par}S\subset\widehat S\) is not contained in any stopping
child of \(\widehat S\), we have
\(|\alpha_S|\le\langle V\rangle_{\operatorname{par}S}^\sigma\le4v_{\widehat S}\);
similarly, \(\langle V\rangle_U^\sigma\le4v_{\pi(U)}\). Moreover,
\(v_F>4v_{\widehat F}\) for any \(F\in\mathcal F\setminus\{D\}\), and hence
\[
 \sum_F v_F^2\mathbf1_F\le\frac{16}{15}(M_\sigma^{\mathcal D}V)^2.
\]
This, together with Doob's inequality, further implies that
\begin{equation}\label{eq:diniprincipalbudget}
 \|\{v_F\mathbf1_F\}_F\|_{L^p(\sigma;\ell^2)}
 \lesssim_p \|V\|_{L^p(\sigma)} .
\end{equation}

On a fixed chain through \(Q\), since
\(c_U=\langle f\rangle_U^\sigma-\langle f\rangle_{\operatorname{par}U}^\sigma\),
the sum of \(c_U\) over the intervals \(U\) between a principal interval
\(F\) and its principal parent \(\widehat F\) is the difference of the averages of \(f\) at the two
ends. With \(\alpha_D:=0\), this gives
\begin{align}
 \eqref{eq:dinisamechild}
  ={}&\sum_{F\in\mathcal F}\sum_{\pi(Q)=F}
       \langle f\rangle_Q^\sigma
       \langle T_W(\sigma\mathbf1_F),\Delta_Q^w g\rangle_w
       +\mathcal D_{\mathrm{stop}}-\mathcal E,                       \label{eq:diniDE}\\
 \mathcal D_{\mathrm{stop}}:={}&
      \sum_{S\in\mathcal F\setminus\{D\}}\alpha_S
         \langle T_W(\sigma\mathbf1_{\widehat S\setminus S}),
                                              P_S^w g\rangle_w,\notag\\
 \mathcal E:={}&
      \sum_{U\subsetneq D}c_U
         \langle T_W(\sigma\mathbf1_{\pi(U)\setminus U}),
                                              P_U^w g\rangle_w.\notag
\end{align}
Indeed, we first insert \(T_W(\sigma\mathbf1_{\pi(U)})\). Let
\(F_0\supsetneq\cdots\supsetneq F_m=\pi(Q)\) be the principal chain. Then the
coefficient sums are \(\alpha_{F_{j+1}}-\alpha_{F_j}\) for any \(j<m\) and
\(\langle f\rangle_Q^\sigma-\alpha_{F_m}\) in the last interval. Summing by
parts, we obtain \eqref{eq:diniDE}. We now show that the first term of
\eqref{eq:diniDE} is at most
\(C\mathcal Q_p(T_W)\|V\|_{L^p(\sigma)}\|g\|_{L^{p'}(w)}\). To this end, we
assign to each \(\Delta_Q^wg\) the index \(F:=\pi(Q)\), and use
\eqref{eq:dinilabeledhaar} with the coefficients
\(\langle f\rangle_Q^\sigma/v_F\), which are uniformly bounded (with value
zero if \(v_F=0\)), and with the testing functions \(v_F\mathbf1_F\).

\emph{Step 4: The term between a principal interval and its principal parent.} In
\(\mathcal D_{\mathrm{stop}}\), write \(F:=\widehat S\) and \(b:=\inf S\). If
\(\inf F=b\), then \(F\setminus S\subset[\sup S,\infty)\) and the summand vanishes
by causality. For any fixed \(b\), there exists at most one remaining
\(S\). Indeed, if \(S_1\supsetneq S_2\) are principal intervals with
\(\inf S_1=\inf S_2=b\), then \(S_2\subsetneq\widehat S_2\subset S_1\), and hence
\(\inf\widehat S_2=b\).

We first take all \(Q\subset S\) with \(\inf Q=b\), before splitting the integration in \(y\). On \(Q\), we have the signed identity
\[
 \mathbf1_Q T_W(\sigma\mathbf1_{F\setminus S})
  =\mathbf1_Q\bigl(T_W(\sigma\mathbf1_F)
                   -T_W(\sigma\mathbf1_S)\bigr),
\]
and each such \(Q\) occurs in at most one term. We apply the local
quadratic tests with the indices \(F\) and \(S\), respectively. In the first term, since \(|\alpha_S|\le4v_F\), the coefficients on the
side of \(g\) are at most \(4v_F\). In the second term, using the fact that
the stopping children \(S\) of any \(F\) are pairwise disjoint, we find that
\[
 \sum_S |\alpha_S|^2\mathbf1_S\le 16\sum_F v_F^2\mathbf1_F .
\]
Thus, we conclude that this contribution is at most
\(C\mathcal Q_p(T_W)\|V\|_{L^p(\sigma)}\|g\|_{L^{p'}(w)}\).

For the remaining \(Q\), we split the integration in \(y\) into the two
parts \(0<b-y<|S|\) and \(b-y\ge|S|\). For the first part, since
\(Q\subset S\) and \(\inf Q>b=\inf S\), we have
\(\operatorname{dist}(Q,b)\ge|Q|\), and hence there exists a unique
\(m\in\mathbb Z_+\) such that
\[
 2^m|Q|\le \operatorname{dist}(Q,b)<2^{m+1}|Q| .
\] For
any \(x,z\in Q\) and \(y<b\), both \(x-y\) and \(z-y\) are not less than
\(2^m|Q|\). An endpoint condition with \(h\ge|Q|\) does not depend on the point of \(Q\). For
\(h<|Q|\) and \(m\ge1\), we have \(b_{I_h(x)}\ge x-3h>x-2^m|Q|\ge b>y\), and hence the condition holds at both points. Therefore, by \eqref{eq:dinismooth}
and \(|x-z|\le|Q|\le2^{-m}(x-y)\),
\(|K_W(x,y)-K_W(z,y)|\le\varpi(2^{-m})/(x-y)\) for \(m\ge1\). For \(m=0\), we use
\eqref{eq:size} and \(x-y\le(z-y)+|Q|\le2(z-y)\). Using
\(\int_Q\Delta_Q^wg\,dw=0\), we then obtain the bound
\[
 C\bigl(\mathbf1_{\{m=0\}}+\mathbf1_{\{m\ge1\}}\varpi(2^{-m})\bigr)
 \int_Q |\Delta_Q^w g(x)|
     \int_{b-|S|<y<b}\frac{\mathbf1_F(y)}{x-y}
                      \,d\sigma(y)\,dw(x).
\]
For any fixed \(S\), \(x\), and \(m\), at most two such \(Q\) contain \(x\),
since \(2^m|Q|\le x-b<(2^{m+1}+1)|Q|\). For any fixed \(Q\) and \(m\), an
admissible \(S\) satisfies \(|S|\ge2^m|Q|\), and hence \(b=\inf S\) is an endpoint of a dyadic interval of length \(2^m|Q|\) with \(\inf Q-2^{m+1}|Q|<b\le\inf Q-2^m|Q|\); thus,
there is at most one such \(b\), and, as shown at the beginning of this
step, at most one remaining \(S\) for each \(b\).

For any \(F\) and \(m\), let
\[
 G_{F,m}:=\sum_S\sum_Q|\Delta_Q^w g| ,
\]
where \(S\) runs over the stopping children of \(F\) with
\(\inf S>\inf F\), and \(Q\) runs over the
remaining intervals \(Q\subset S\) with
\(2^m|Q|\le\operatorname{dist}(Q,\inf S)<2^{m+1}|Q|\). Since these \(S\) are
pairwise disjoint, at most two such \(Q\) contain any point for fixed \(S\)
and \(m\), and each \(Q\) occurs for at most one \(S\), we have
\[
 \sum_F|G_{F,m}|^2\le2\sum_Q|\Delta_Q^w g|^2 .
\]
Moreover, \(|\alpha_S|\le4v_F\). Summing the above bound over \(Q\) and
\(S\), and applying \eqref{eq:dinivectorhardy} to \(\{v_F\mathbf1_F\}_F\) and
Lemma~\ref{lem:relativevector} to \(\{G_{F,m}\}_F\), and then summing over
\(m\), we find that this part is bounded by a constant multiple of
\[
 \Bigl(1+\sum_{m\ge1}\varpi(2^{-m})\Bigr)X
 \bigl\|\{v_F\mathbf1_F\}_F\bigr\|_{L^p(\sigma;\ell^2)}\|g\|_{L^{p'}(w)},
\]
which, together with \eqref{eq:diniprincipalbudget} and
\(\sum_{m\ge1}\varpi(2^{-m})<\infty\), further implies that this part is at
most \(CX\|V\|_{L^p(\sigma)}\|g\|_{L^{p'}(w)}\).

For the far part, we decompose \(\{y:\ b-y\ge|S|\}\) into
dyadic annuli. More precisely, let \(F:=\widehat S\) and \(b:=\inf S\). For any
\(j\in\mathbb Z_+\), let \(d:=2^j|S|\),
\[
 A_{S,d}:=F\cap\{y:\ d\le b-y<2d\},
 \qquad\text{and}\qquad
 u_{S,d}(x):=\int_{A_{S,d}}K_W(x,y)\,d\sigma(y),\quad x\in S.
\]
If \(A_{S,d}\neq\varnothing\), then \(|S|\le d\le|F|\). Moreover,
for any \(x\in S\) and \(y\in A_{S,d}\), we have \(b\le x<b+|S|\le b+d\) and
\(b-2d<y\le b-d\), and hence
\[
 d\le x-y\le3d .
\] Write \(E_{S,d,n}^w\) for the
conditional expectation in \(x\) on \(S\) at resolution
\(\min\{|S|,2^{-n}d\}\). For any \(Q\subset S\), moving the expectation to
the second factor gives
\[
 \langle E_{S,d,n}^w u,\Delta_Q^w g\rangle_w
 =\mathbf1_{\{n>\log_2(d/|Q|)\}}\langle u,\Delta_Q^w g\rangle_w ,
\]
since \(\Delta_Q^w g\) averages to zero on \(Q\) and its ancestors and is
constant on the children of \(Q\). Thus, the initial constant vanishes in
the pairing. Let
\[
 \begin{aligned}
 u_{S,d}^k
   &:=(E_{S,d,n_{k+1}}^w-E_{S,d,n_k}^w)u_{S,d}
 \qquad\text{and}\qquad
 G_{S,d,k}
   :=\sum_{\substack{Q\subset S,\ \inf Q>b\\
                 n_k\le\log_2(d/|Q|)<n_{k+1}}}\Delta_Q^w g .
 \end{aligned}
\]
Then the far part equals
\[
 \sum_{S,d,k}\alpha_S\bigl\langle u_{S,d}^k,G_{S,d,k}\bigr\rangle_w ,
\]
where the sum runs over \(S\) with \(b>\inf F\), since the intervals \(Q\)
with \(\inf Q=b\) have been treated above. Since \(A_{S,d}\subset(x-3d,x)\) for any \(x\in S\), by \eqref{eq:KWosc}, we have, for any \(x\in S\),
\[
 |u_{S,d}^k(x)|\le C\beta_k\,\frac{\sigma(A_{S,d})}{d}
             \le 3C\beta_k M^-(\sigma\mathbf1_F)(x) .
\]
Next, we count the coordinates \((S,d,k)\). On the one hand, for any fixed
\(F\) and \(x\), at most one stopping child \(S\) of \(F\) contains \(x\).
Moreover, \(u_{S,d}^k\neq0\) implies
\[
 |S|\le d<2^{n_{k+1}}|S| .
\]
Since this range contains \(n_{k+1}<r_k\) dyadic values, for any fixed \(S\), \(k\), and \(s\in\{0,\ldots,r_k-1\}\), there is at most one such \(d\) with \(\log_2d\equiv s\pmod{r_k}\). On the other hand, for any fixed \(Q\) and \(k\),
\(\Delta_Q^wg\) appears in \(G_{S,d,k}\) only if
\[
 |Q|2^{n_k}\le d<|Q|2^{n_{k+1}},
\]
and hence, for any \(s\), there is again at most one such \(d\) with \(\log_2d\equiv s\pmod{r_k}\). For such a \(d\), at most two principal intervals \(S\)
in the chain through \(Q\) satisfy \(|S|\le d\le|\widehat S|\).
Applying the Cauchy--Schwarz inequality over the coordinates \((S,d,k)\),
with a factor \(\sqrt{\beta_k}\) on each side, and H\"older's inequality, we
find that the absolute value of the far part is at most
\[
 \Bigl\|\Bigl(\sum_{S,d,k}\beta_k^{-1}|\alpha_S u_{S,d}^k|^2\Bigr)^{1/2}
       \Bigr\|_{L^p(w)}
 \Bigl\|\Bigl(\sum_{S,d,k}\beta_k|G_{S,d,k}|^2\Bigr)^{1/2}
       \Bigr\|_{L^{p'}(w)} .
\]
By \eqref{eq:dinilabeledhaar}, we find that the second factor is at most
\(C\Theta_\varpi^{1/2}\|g\|_{L^{p'}(w)}\). On the other hand, using
\(|\alpha_S|\le4v_F\), \eqref{eq:dinivectormax}, and
\eqref{eq:diniprincipalbudget}, we conclude that the first factor is at most
\[
 C\Theta_\varpi^{1/2}
 \left\|\left(\sum_F|M^-(v_F\sigma\mathbf1_F)|^2\right)^{1/2}
                      \right\|_{L^p(w)}
 \lesssim_p \Theta_\varpi^{1/2}X\|V\|_{L^p(\sigma)} .
\]
This proves the desired estimate for \(\mathcal D_{\mathrm{stop}}\).

\emph{Step 5: The term within a principal interval.} We first establish an
estimate for the sums of conditional averages. Fix
\(F\) and \(x\). For each \(\lambda\) in a finite index set, let \(U_\lambda\)
be a dyadic interval with \(x\in U_\lambda\) and \(\pi(U_\lambda)=F\), and let
\(a_\lambda:=\langle f_{e(\lambda)}\rangle_{U_\lambda}^\sigma\). Let \(U_*\)
be the smallest of the intervals \(U_\lambda\). Then, for any
\(t_\lambda\ge0\) and any \(\tau_e\ge\sum_{\lambda:\,e(\lambda)=e}t_\lambda\),
\begin{equation}\label{eq:dinisamplebudget}
 \sum_\lambda t_\lambda |a_\lambda|^2
 \le \operatorname*{ess\,inf}_{z\in U_*}
                  \sum_e \tau_e\bigl(M_\sigma^{\mathcal D} f_e(z)\bigr)^2 .
\end{equation}
Indeed, \(U_*\subset U_\lambda\) for any \(\lambda\), and hence each relative
maximal function bounds the corresponding average on all of \(U_*\). The
same estimate holds if \(|a_\lambda|\) is the largest of the absolute
averages of \(f_{e(\lambda)}\) over several intervals containing \(U_*\),
and the empty sum is zero. If the square
root of the function on the right-hand side is at most \(C V\), then the
square root of the sum on the left-hand side is at most
\(C\langle V\rangle_{U_*}^\sigma\le4Cv_F\).

We first take the entire part of \(\mathcal E\) with \(\inf U=\inf Q=b\).
The term vanishes if \(b=\inf D\). For \(b>\inf D\), the maximal
interval \(R_b\) starting at \(b\) is a right child. Let
\(L_b:=\operatorname{par}R_b\). If the term is nonzero, then
\(\pi(U)\) contains \(L_b\), and hence \(\pi(U)=\pi(L_b)\). The intervals
\(U\) contributing to a fixed \(Q\) form the initial segment of the chain
starting at \(R_b\), truncated at its last member \(U_Q\) still containing
\(Q\); they stop before entering a strictly smaller principal interval, and
the segment is empty if \(R_b\) itself is principal. Thus,
\[
 a_Q:=\sum_U c_U=\langle f_b\rangle_{U_Q}^\sigma .
\]
For any such \(U\), we have \(U\setminus U_Q\subset[\sup U_Q,\infty)\), and hence,
by causality, \(\mathbf1_QT_W(\sigma\mathbf1_U)=\mathbf1_QT_W(\sigma\mathbf1_{U_Q})\).
Hence the contribution equals
\[
 \sum_Q a_Q
   \left\langle T_W(\sigma\mathbf1_{\pi(L_b)})
                   -T_W(\sigma\mathbf1_{U_Q}),\Delta_Q^w g\right\rangle_w .
\]
For the first term, we use
\(|a_Q|\le\langle V_2\rangle_{U_Q}^\sigma\le4v_{\pi(L_b)}\) and use
\(\pi(L_b)\) as the index. For the second term, given \(a_Q\ne0\), choose
\(\nu\in\mathbb Z\) with \(2^\nu<|a_Q|\le2^{\nu+1}\). Let \(U_{b,\nu}\) be the
largest interval \(U\subset R_b\) with \(\inf U=b\), \(\pi(U)=\pi(L_b)\),
and \(\langle|f_b|\rangle_U^\sigma>2^\nu\). Then \(U_{b,\nu}\supset U_Q\) and, by
the same causality argument,
\(\mathbf1_QT_W(\sigma\mathbf1_{U_Q})=\mathbf1_QT_W(\sigma\mathbf1_{U_{b,\nu}})\). We use the
coefficient \(2^\nu\) for the test function on \(U_{b,\nu}\) and multiply the corresponding martingale difference of \(g\) by \(a_Q/2^\nu\); each \(Q\)
occurs in just one such coordinate. Since \(M_\sigma^{\mathcal D}f_b>2^\nu\) on
\(U_{b,\nu}\) and \(U_{b,\nu}\) decreases as \(\nu\) increases, the estimate for the test functions follows from
\[
 \sum_{b,\nu}2^{2\nu}\mathbf1_{U_{b,\nu}}
       \le \frac43\sum_b|M_\sigma^{\mathcal D}f_b|^2\le\frac43V_2^2 .
\]
Thus, the entire fixed endpoint part is bounded by
\(C\mathcal Q_p(T_W)\|V\|_{L^p(\sigma)}\|g\|_{L^{p'}(w)}\).

In what follows, we assume \(\inf U\ne\inf Q\). We use the rectangles
\((I,J)\) from \eqref{eq:dinitruncation} with \(x\in Q\cap I\), and let
\(F:=\pi(U)\). A nonzero term requires \(J\cap(F\setminus U)\ne\varnothing\).
If \(U\subset I\), then any \(F\) meeting \(J\) must contain \(I\), and
\(J\subset F\) follows from dyadic nesting at length \(h\). If
\(I\subsetneq U\), then \(I\subset F\) and \(J\subset F\) by the same
length comparison; in this case, \(J\cap U=\varnothing\), since a nonempty
intersection would give \(J\subset U\). In both cases,
\[
 U\subset I\vee J\subset F\qquad\text{and}\qquad F=\pi(I\vee J).
\]
We separate the cases \(U\subset I\) and \(I\subsetneq U\).

\emph{Case 1: \(U\subset I\), including the equality.} In this case,
\(Q\subset I\) and the dyadic interval \(J\) is disjoint from \(U\). For any
fixed \(I\), \(J\), and \(Q\), let \(F:=\pi(I\vee J)\) and sum over all \(U\) with \(Q\subset U\subset I\), \(\pi(U)=F\), and \(\inf U\ne\inf Q\), including the intervals with \(c_U=0\). If \(\pi(I)\ne F\), then there is no such \(U\). Otherwise, along the chain from \(I\) to \(Q\), each of the
conditions \(\pi(U)=F\) and \(\inf U\ne\inf Q\) selects an initial
segment. If the intersection is nonempty, write \(U_Q\) for its last
interval. Since
\(c_U=\langle f\rangle_U^\sigma-\langle f\rangle_{\operatorname{par}U}^\sigma\),
the sum of these coefficients is
\begin{equation}\label{eq:dinifartelescope}
 C_Q:=\sum_{U}c_U
    =\langle f\rangle_{U_Q}^\sigma
             -\langle f\rangle_{\operatorname{par}I}^\sigma
     =\langle f_{h,k}\rangle_{U_Q}^\sigma
       \qquad (n_k\le\log_2(h/|Q|)<n_{k+1}).
\end{equation}
When there is no such \(U\), we let \(C_Q:=0\). For the last equality, the Haar
intervals whose martingale differences appear in this sum are precisely the
intervals \(P\) with
\(U_Q\subsetneq P\subset\operatorname{par} I\), whose lengths lie in the
defining range \([h2^{-n_{k+1}},2h]\) of \(f_{h,k}\).

The kernel factor \(u_{I,J}(x):=\int_JK(x,y)\,d\sigma(y)\) on \(I\) has the
conditional expectation differences
\[
 u_{I,J}^k:=(E_{n_{k+1}}^w-E_{n_k}^w)u_{I,J}
 \qquad\text{with}\qquad |u_{I,J}^k|
             \le C\beta_k\frac{\sigma(J)}h\le 6C\beta_k M^-(\sigma\mathbf1_F)\quad\text{on }I ,
\]
by \eqref{eq:KWosc} with \(d:=2h\) and \(J\subset(x-6h,x)\). Moreover, for any
\(Q\subset I\), \(\langle u_{I,J}^k,\Delta_Q^wg\rangle_w=0\) unless
\(n_k\le\log_2(h/|Q|)<n_{k+1}\). In the following sums and maxima,
\(Q\) and \(Q'\) run over the intervals in the finite Haar expansion of
\(g\) that are contained in \(I\) and satisfy this length condition.
Let
\[
 v_Q:=\max_{Q'\supset Q}|C_{Q'}|,
 \qquad m_Q:=C_Q/v_Q,
 \qquad v_*(x):=\max_{Q\ni x}|C_Q|,
\]
with ratio zero if \(v_Q=0\) and with \(\max\varnothing:=0\).
For all other \(Q\), put \(m_Q=0\). On the finite chain
\(Q_1\supsetneq\cdots\supsetneq Q_N\) containing \(x\), we have
\(v_{Q_1}\le\cdots\le v_{Q_N}=v_*(x)\). Summation by parts gives
\begin{equation}\label{eq:diniabel}
 \left|\sum_Q C_Q\Delta_Q^w g\right|
 \le 2v_*\sup_j
              \left|\sum_{Q\text{ through level }j}
                             m_Q\Delta_Q^w g\right|.
\end{equation}
Indeed, with \(S_j=\sum_{r=1}^j m_{Q_r}\Delta_{Q_r}^wg\) and \(S_0=0\),
\[
 \sum_{j=1}^N C_{Q_j}\Delta_{Q_j}^wg
 =v_*(x)S_N+\sum_{j=1}^{N-1}(v_{Q_j}-v_{Q_{j+1}})S_j
 \quad\text{at }x.
\]
For an empty chain both sides of \eqref{eq:diniabel} vanish. The multipliers
\(m_Q\) are constant on their Haar intervals.

For any fixed \(F\) and \(x\), choose a maximizing \(Q\ni x\) for each
index \(\lambda\) with \(v_*(x)>0\). In \eqref{eq:dinifartelescope},
\(x\in Q\subset U_Q\), \(\pi(U_Q)=F\), and \(|U_Q|\ge|Q|\).
Thus \(U_Q\) is not shorter than the shortest Haar interval in the
expansions of \(f\) and \(g\), so
\(\langle V\rangle_{U_Q}^\sigma\le4v_F\).
We apply \eqref{eq:dinisamplebudget} to these \(U_Q\), with \(e:=(h,k)\)
and \(t_\lambda:=\beta_k\).
There is one \(I\) for each pair \((h,x)\) and there are at most three
\(J\), and hence we may use \(\tau_{(h,k)}:=3\beta_k\). Since \(V_1\le V\),
we obtain
\[
 \left(\sum_{(k,h,I,J)\,\text{with }F}
                  \beta_k v_*^2\mathbf1_I(x)\right)^{1/2}
 \lesssim v_F.
\]
On the other hand, we consider the side of \(g\). For any fixed \(Q\), \(k\), and \(s\in\{0,\ldots,r_k-1\}\), there are at most three indices \((h,I,J)\) with \(\log_2h\equiv s\pmod{r_k}\). Indeed, \(h\) is determined by \(|Q|\) and \(s\), \(I\) is the dyadic interval of length \(h\) containing
\(Q\), and at most three intervals \(J\) occur. For any
\(\lambda:=(k,h,I,J)\), let \(m_Q^\lambda\) be the multiplier \(m_Q\) in
\eqref{eq:diniabel} for this index, and let
\[
 g_\lambda^*:=\sup_j\left|\sum_{Q\text{ through level }j}
                             m_Q^\lambda\Delta_Q^w g\right| .
\]
Since \(|m_Q^\lambda|\le1\) and \(s\) takes \(r_k\) values for each \(k\), we have
\[
 \sup_Q\sum_\lambda\beta_k|m_Q^\lambda|^2
 \le3\sum_k r_k\beta_k=3\Theta_\varpi .
\]
From this and the last estimate in Lemma~\ref{lem:relativevector}, applied
to the multipliers \(\{\sqrt{\beta_k}m_Q^\lambda\}_\lambda\), we deduce that
\[
 \Bigl\|\Bigl(\sum_\lambda\beta_k|g_\lambda^*|^2\Bigr)^{1/2}
       \Bigr\|_{L^{p'}(w)}
 \le C\Theta_\varpi^{1/2}\|g\|_{L^{p'}(w)} .
\]
Moreover, by \eqref{eq:diniabel} and the bound for \(u_{I,J}^k\), this part
is bounded by a constant multiple of
\[
 \int\sum_\lambda\beta_k\,v_*\mathbf1_I\,
      M^-(\sigma\mathbf1_{\pi(I\vee J)})\,g_\lambda^*\,dw .
\]
Applying the Cauchy--Schwarz inequality in \(\lambda\), the above estimate
for \(v_*\), and H\"older's inequality, we find that this integral is at most
\[
 C\Bigl\|\Bigl(\sum_F|M^-(v_F\sigma\mathbf1_F)|^2\Bigr)^{1/2}
       \Bigr\|_{L^p(w)}
 \Bigl\|\Bigl(\sum_\lambda\beta_k|g_\lambda^*|^2\Bigr)^{1/2}
       \Bigr\|_{L^{p'}(w)} ,
\]
which, together with \eqref{eq:dinivectormax},
\eqref{eq:diniprincipalbudget}, and the estimate for \(g_\lambda^*\) above,
further implies that this part is bounded by
\(C\Theta_\varpi^{1/2}X\|V\|_{L^p(\sigma)}\|g\|_{L^{p'}(w)}\).

\emph{Case 2: \(I\subsetneq U\).} If \(J\subset U\), then the term is zero.
Otherwise, \(J\) lies to the left of \(b:=\inf U\) and \(b\le x\le b+6h\).
The intervals \(U\) with \(\inf U=b\) that contribute to this term again start at \(R_b\) and form an
initial chain in \(\pi(I\vee J)=F\), subject to containing \(I\) and \(Q\)
and strictly containing \(I\). Their coefficient is
\(\langle f_b\rangle_{U_*'}^\sigma\) at the last such interval \(U_*'\). In
the case \(Q\subset I\), this coefficient depends on \(I\), \(J\), and
\(b\), and is independent of \(Q\). We only keep the martingale differences of \(g\) with \(\inf Q\ne b\). For any fixed \(I\) and \(h\), the possible \(b\) are
endpoints of dyadic intervals of length \(h\) in \([\inf I-6h,\inf I]\), and hence there are at
most seven of them.

We first consider the case \(Q\subset I\), and use the same differences
\(u_{I,J}^k\). For an index \(\lambda:=(k,h,I,J,b)\) with a nonempty chain, write \(F_\lambda:=\pi(I\vee J)\) and
\(a_\lambda:=\langle f_b\rangle_{U_\lambda}^\sigma\), where \(U_\lambda\) is
its last interval. Let
\begin{gather*}
 \mathcal K_\lambda:=\{Q\text{ in the Haar expansion of }g:Q\subset I,\ \inf Q\ne b,\
               n_k\le\log_2(h/|Q|)<n_{k+1}\},\\
 \mathcal U_\lambda:=\bigcup_{Q\in\mathcal K_\lambda} Q,\qquad\text{and}\qquad
 G_\lambda:=\sum_{Q\in\mathcal K_\lambda}\Delta_Q^w g.
\end{gather*}
Then the contribution is \(\sum_\lambda a_\lambda
\langle u_{I,J}^k,G_\lambda\rangle_w\). If \(x\in \mathcal U_\lambda\), then some
\(Q\in\mathcal K_\lambda\) contains \(x\). Since \(b\) is an endpoint of a dyadic interval of
length \(|Q|\) and \(\inf Q>b\), we have
\[
 2^{-n_{k+1}}h<|Q|\le x-b\le6h
 \qquad\text{and}\qquad
 \frac{x-b}{6}\le h<2^{n_{k+1}}(x-b).
\]
The ratio of the two bounds for \(h\) is \(6\cdot 2^{n_{k+1}}<2^{r_k}\).
Hence, for any fixed \(x\), \(b\), \(k\), and \(s\in\{0,\ldots,r_k-1\}\), there is at most one \(h\) with \(\log_2h\equiv s\pmod{r_k}\); for each \(h\), the interval \(I\) is unique,
and at most three \(J\) occur. Conversely, any fixed \(Q\), \(k\), and \(s\) with \(Q\in\mathcal K_\lambda\) determine at most one \(h\), then one
\(I\), at most three \(J\), and at most seven endpoints \(b\) of dyadic intervals of length \(h\). The
forward count gives \(\sum_{\lambda:\,b_\lambda=b}\beta_{k(\lambda)}\lesssim \Theta_\varpi\)
for the indices \(\lambda\) with \(F_\lambda=F\) and \(x\in\mathcal U_\lambda\). Applying
\eqref{eq:dinisamplebudget} with \(e:=b\) and the defining square function
\(V_2\), we obtain
\[
 \left(\sum_{\lambda:\,F_\lambda=F}
           \beta_{k(\lambda)} |a_\lambda|^2
                    \mathbf1_{\mathcal U_\lambda}(x)\right)^{1/2}
       \le C\Theta_\varpi^{1/2}v_F .
\]
Using the reverse count and \eqref{eq:dinilabeledhaar}, we find that
\[
 \sup_Q\sum_{\lambda:\,Q\in\mathcal K_\lambda}\beta_{k(\lambda)}
   \lesssim \Theta_\varpi
 \qquad\text{and}\qquad
 \left\|\{\sqrt{\beta_{k(\lambda)}}G_\lambda\}_\lambda
               \right\|_{L^{p'}(w;\ell^2)}
   \lesssim_p \Theta_\varpi^{1/2}\|g\|_{L^{p'}(w)} .
\]
Using this, the Cauchy--Schwarz inequality, \eqref{eq:dinivectormax}, and
\eqref{eq:diniprincipalbudget}, we obtain the desired bound in this case.

We now consider the case \(I\subsetneq Q\). Since \(Q\) and \(U\) have no
common left endpoint, we have \(|Q|\le x-b\le6h\), and hence
\(|Q|/h\in\{2,4\}\). In this case, we include the ratio \(|Q|/h\) in the
index, and we use \(\mathbf1_I\Delta_Q^w g\) on the side of \(g\) without
using its cancellation. By \eqref{eq:size} and \eqref{eq:dinilaggeometry}, its kernel
factor satisfies \(|u_{I,J}|\le(2h)^{-1}\sigma(J)\le3M^-(\sigma\mathbf1_F)\) on
\(I\). At any fixed \(Q\), there are at most \(6\cdot3\cdot7=126\) possible
indices, since \(Q\) contains at most six dyadic intervals \(I\subset Q\) with \(|Q|/h\in\{2,4\}\),
and each dyadic interval has at most three \(J\) and seven \(b\). For any fixed \(x\) and
\(b\), there are at most three possible \(h\), since \(h<x-b\le6h\). In
\eqref{eq:dinisamplebudget}, we use \(e:=b\), \(t_\lambda:=1\), and
\(\tau_b:=18\). Then the square function on the side of \(f\) is bounded by
\[
 C\left(\sum_F v_F^2[M^-(\sigma\mathbf1_F)]^2\right)^{1/2},
\]
and the reverse count bounds the factor involving \(g\) by the martingale square function.
This completes the estimate of \(\mathcal E\).

From the estimates in Steps 1 through 5, \eqref{eq:dinivaux}, and
\eqref{eq:diniprincipalbudget}, we deduce that
\[
 \left|\langle T_W(\sigma f),g\rangle_w-
       \sum_{P\subsetneq Q}\mathcal B(f_P,\mathbf1_Vg_Q)\right|
 \lesssim_{p,\varpi}
 \bigl(X+\mathcal Q_p(T_W)+\mathcal Q_{p'}(T_W^*)\bigr)
                 \|f\|_{L^p(\sigma)}\|g\|_{L^{p'}(w)} .
\]
It remains to estimate the sum over \(P\subsetneq Q\) with the larger
Haar interval restricted to its child \(V\) containing \(P\). By
\eqref{eq:refpairing}, we have
\[
 \mathcal B(f_P,\mathbf1_Vg_Q)
 =\overline{\bigl\langle (T_W)^{\mathrm{ref}}
    (w_{\mathrm{ref}}\mathbf1_{-V}\Delta_{-Q}^{w_{\mathrm{ref}}}g_{\mathrm{ref}}),
       \Delta_{-P}^{\sigma_{\mathrm{ref}}}f_{\mathrm{ref}}
                       \bigr\rangle_{\sigma_{\mathrm{ref}}}} .
\]
Here \(-V\) is the child of \(-Q\) containing \(-P\) in the reflected
dyadic system, up to endpoints. Hence Steps 3 through 5 apply to
\((T_W)^{\mathrm{ref}}\) with \((p,\sigma,w,f,g)\) replaced by
\((p',w_{\mathrm{ref}},\sigma_{\mathrm{ref}},g_{\mathrm{ref}},f_{\mathrm{ref}})\).
By \eqref{eq:refconstants}, this replacement keeps \(X\). Moreover, since
\(((T_W)^{\mathrm{ref}})^*=(T_W^*)^{\mathrm{ref}}\), \eqref{eq:reftest} gives
\[
 \mathcal Q_{p'}\bigl((T_W)^{\mathrm{ref}};w_{\mathrm{ref}},\sigma_{\mathrm{ref}}\bigr)
 =\mathcal Q_{p'}(T_W^*)
 \qquad\text{and}\qquad
 \mathcal Q_p\bigl(((T_W)^{\mathrm{ref}})^*;\sigma_{\mathrm{ref}},w_{\mathrm{ref}}\bigr)
 =\mathcal Q_p(T_W),
\]
that is, this replacement interchanges \(\mathcal Q_p(T_W)\) and
\(\mathcal Q_{p'}(T_W^*)\). Thus,
\[
 \left|\sum_{P\subsetneq Q}\mathcal B(f_P,\mathbf1_Vg_Q)\right|
 \lesssim_{p,\varpi}
 \bigl(X+\mathcal Q_p(T_W)+\mathcal Q_{p'}(T_W^*)\bigr)
                 \|f\|_{L^p(\sigma)}\|g\|_{L^{p'}(w)} .
\]
Combining the two estimates, we obtain the desired bound for the full
pairing \(\langle T_W(\sigma f),g\rangle_w\).
Notice that all the above bounds are independent
of the finite Haar expansions of \(f\) and \(g\) and of the choice of the top
interval \(D\). Together with the first two mean terms and the norm bounds of
the mean-zero parts, the density argument and \eqref{eq:dinifinitenorm} give
\eqref{eq:dinibridge}. This completes the proof of
Lemma~\ref{lem:dinibridge}.
\end{proof}

\subsection{Proof of the Upper Bounds}\label{sec:dinioperatorlimit}

\begin{proof}[Proof of Theorem~\ref{thm:sharpap}: upper bounds]
We first show that \(\sup_W N_W\lesssim_{p,\varpi}X\) for any
\(p\in(1,\infty)\). Let \(p\ne2\) and \(t:=\min\{p,p'\}/2\in(0,1)\). By
\eqref{eq:dinifinitenorm}, \eqref{eq:diniquadratic}, and
\eqref{eq:dinibridge}, we find that
\[
 N_W\le C_{p,\varpi}\bigl(X+X^{1-t}N_W^t\bigr),
\]
which, together with \eqref{eq:sharedabsorption}, further implies that
\(N_W\lesssim_{p,\varpi}X\). When \(p=2\), the same two estimates give
\(N_W\lesssim_{\varpi} X\) directly. Thus,
\(\sup_W N_W\lesssim_{p,\varpi}X\) for any \(p\in(1,\infty)\).

For any $n\in\mathbb N$, let $W_n$ consist of the dyadic lengths in $[2^{-n},2^n]$,
where the truncations are taken on the dyadic system \(\mathcal D\) fixed
in Subsection~\ref{sec:truncations}. By \eqref{eq:dinitruncation}, we have
$\sup_n|T_{W_n}f|\le T_{**}f$. By the unweighted \(L^2\) bound and the
separability of \(L^2\), there exists a subsequence
\(\{T_{W_{n_j}}\}_{j\in\mathbb N}\) with a weak operator limit \(S\),
independent of the test pair. If $f$ and $g$ are bounded and compactly
supported with $\operatorname{dist}(\operatorname{supp}f,\operatorname{supp}g)>0$, then the positive distances $x-y$ in their kernel pairing lie in
$[\delta,D_0]$ for some $0<\delta\le D_0$. The two endpoint distances in
\eqref{eq:dinitruncation} satisfy
\[
 x-b_{I_{2^{-n}}(x)}\le3\cdot2^{-n}
 \qquad\text{and}\qquad
 x-b_{I_{2^{n+1}}(x)}\ge4\cdot2^n .
\]
Thus, if \(3\cdot2^{-n}<\delta\) and \(4\cdot2^n>D_0\), then
\(T_{W_n}f(x)=\int_{\mathbb R}K(x,y)f(y)\,dy\) for any \(x\in\operatorname{supp}g\).
Consequently, by \eqref{eq:kernelrep}, we obtain
\[
 \langle Sf,g\rangle=\lim_{j\to\infty}\langle T_{W_{n_j}}f,g\rangle
                   =\langle Tf,g\rangle .
\]
For any compactly supported \(f\), the preceding identity against the tests
outside \(\operatorname{supp}f\) shows that \(T-S\) has kernel vanishing off
the diagonal. Applying \cite[Proposition~4.3]{HLYY} to \(T-S\) and the zero
operator, whose common kernel satisfies the H\"older condition, we find
that \(T-S\) is the multiplication by a function whose \(L^\infty\) norm equals \(\|T-S\|_{2\to2}\lesssim_\varpi1\).

Note that the map $g\mapsto g/w$ is an onto isometry from $L^{p'}(\sigma)$
to $L^{p'}(w)$. For any bounded compactly supported $f$ and $g$, the local
integrability of $\sigma$ (see Subsection~\ref{sec:defdyadic}) makes $g/w$ an admissible weighted test. Using the
same subsequence, we find that
\[
 \|g/w\|_{L^{p'}(w)}=\|g\|_{L^{p'}(\sigma)}
 \qquad\text{and}\qquad
 |\langle Sf,g\rangle|
 =\lim_{j\to\infty} |\langle T_{W_{n_j}}f,g\rangle|
 \lesssim_{p,\varpi}X\|f\|_{L^p(w)}\|g\|_{L^{p'}(\sigma)} .
\]
Using this, the density of the bounded compactly supported functions in
\(L^{p'}(\sigma)\), and duality, we conclude that \(S\) extends to a bounded
operator on \(L^p(w)\) with
\(\|Sf\|_{L^p(w)}\lesssim_{p,\varpi}X\|f\|_{L^p(w)}\). Moreover, since
\(A\ge1\) and \(B_w\ge1\), we have \(X\ge A^{1/p}B_w^{1/p'}\ge1\). Using this
and the fact that \(T-S\) is the multiplication by a function with
\(L^\infty\) norm \(\|T-S\|_{2\to2}\lesssim_\varpi1\), we obtain
\[
 \|Tf\|_{L^p(w)}\le\|Sf\|_{L^p(w)}+\|T-S\|_{2\to2}\|f\|_{L^p(w)}
 \lesssim_{p,\varpi}X\|f\|_{L^p(w)} .
\]
Restoring the homogeneity, we then obtain \eqref{eq:intromixedbound}. In particular, the
extension agrees with the original $L^2$ action on bounded compactly
supported functions.

Finally, by \eqref{eq:FWcharacteristics} and the fact that \(A\ge1\), we
find that
\[
 X=A^{1/p}\bigl(B_\sigma^{1/p}+B_w^{1/p'}\bigr)
 \lesssim_p A^{\frac1p+\frac1{p(p-1)}}+A^{\frac1p+\frac1{p'}}
 =A^{\frac1{p-1}}+A
 \le2A^{\max\{1,\frac1{p-1}\}},
\]
which further implies \eqref{eq:introapbound}. This completes the proof of
the upper bounds in Theorem~\ref{thm:sharpap}.
\end{proof}

\section{A Representation by Causal Shifts}\label{sec:representation}

This section is devoted to proving Theorem~\ref{thm:fullrepresentation}
and contains six subsections. Recall that Hyt\"onen's representation
averages dyadic shifts and paraproducts over random dyadic systems
\cite[Theorem~4.2]{Hytonen}. In our setting, we use the order of the kernel
to put the two Haar functions of each shift in opposite halves of their
common interval. Throughout this section, the kernel satisfies the
H\"older condition \eqref{eq:smooth}. In Subsection~\ref{sec:T1}, we
recall the distributions $T1$ and $T^*1$. In Subsection~\ref{sec:reproduce},
we establish a reproducing formula with one-sided convolution kernels. In
Subsection~\ref{sec:AO}, we prove the almost orthogonality with causal
support. In Subsection~\ref{sec:randomcontainment}, we first treat the case
$T1=T^*1=0$ modulo constants. In Subsection~\ref{sec:bmoparaproducts}, we
bound the causal paraproducts in \eqref{eq:causalpara} and recover the two
distributions by averaging them. Finally, in Subsection~\ref{sec:fullproof}, we prove
Theorem~\ref{thm:fullrepresentation}.

\subsection{The Distributions \texorpdfstring{$T1$ and $T^*1$}{T1 and T*1}}\label{sec:T1}

As in the $T(1)$ theorem of David and Journ\'e
\cite{DJ}, we take $T1$ and $T^*1$ in $\operatorname{BMO}_2$ modulo
constants. Let $\chi\in C_c^\infty(\mathbb R)$ equal $1$ on $[-1,1]$ and,
for any $N\in\mathbb N$ and $x\in\mathbb R$, let $\chi_N(x):=\chi(x/N)$. For
any smooth compactly supported function $g$ with $\int g=0$, let
\[
 \langle T1,g\rangle:=\lim_{N\to\infty}\langle T\chi_N,g\rangle ,
\]
and use the same definition for $T^*1$.

\begin{lemma}\label{lem:bmovalues}
Let $T$ be an upward Calder\'on--Zygmund operator satisfying
\eqref{eq:smooth}. Then the limits defining $\langle T1,g\rangle$ and
$\langle T^*1,g\rangle$ exist and are independent of the choice of $\chi$. Moreover, these limits define the representatives $b:=T1$ and
$c:=T^*1$, which satisfy
\[
 \|b\|_{\operatorname{BMO}_2}+\|c\|_{\operatorname{BMO}_2}
 \lesssim_\alpha \|T\|_{2\to2}+C_K ,
\]
where the implicit positive constant depends only on $\alpha$.
\end{lemma}

\begin{proof}
We use the necessity argument of David and Journ\'e \cite{DJ}. For any
interval \(I\) with center \(x_I\), let
\[
 b_I(x):=T\mathbf1_{4I}(x)
       +\int_{(4I)^c}[K(x,y)-K(x_I,y)]\,dy,\qquad x\in I,
\]
be the local representative of \(T1\) on \(I\). Let \(g\) be supported in
\(I\) with \(\int g=0\), and let $N$ satisfy \(\chi_N=1\) on \(4I\). Using
\eqref{eq:kernelrep}, we find that
\[
 \langle T\chi_N,g\rangle
 =\langle T\mathbf1_{4I},g\rangle+
   \int_I\overline{g(x)}\int_{(4I)^c}
       [K(x,y)-K(x_I,y)]\chi_N(y)\,dy\,dx .
\]
By \eqref{eq:smooth}, we have
\[
 |K(x,y)-K(x_I,y)|\lesssim C_K |I|^\alpha |y-x_I|^{-1-\alpha}
 \qquad(x\in I,\ y\notin4I),
\]
which justifies the dominated convergence theorem, also for any uniformly bounded family of smooth functions equal to one on exhausting intervals. Patching
\(b_I\) modulo constants gives \(b\) with
\[
 |I|^{-1/2}\inf_{a\in\mathbb C}\|b-a\|_{L^2(I)}
 \le |I|^{-1/2}\|T\mathbf1_{4I}\|_{L^2(I)}+C_\alpha C_K
 \le |I|^{-1/2}\|T\|_{2\to2}|4I|^{1/2}+C_\alpha C_K
 = 2\|T\|_{2\to2}+C_\alpha C_K .
\]
Since \(\|T^*\|_{2\to2}=\|T\|_{2\to2}\) and the kernel
\(\overline{K(y,x)}\) of \(T^*\) satisfies \eqref{eq:smooth} with the same
\(C_K\), the above argument applied to \(T^*\) gives \(c\) with
\(\|c\|_{\operatorname{BMO}_2}\le2\|T\|_{2\to2}+C_\alpha C_K\). This
completes the proof of Lemma~\ref{lem:bmovalues}.
\end{proof}

\subsection{A Reproducing Formula with One-Sided Kernels}\label{sec:reproduce}

We use a version of the Calder\'on reproducing formula \cite{CalderonInterp} with one-sided convolution kernels, so that inserting the formula on either side of $T$ preserves its direction.
Reproducing formulas with kernels supported in given sets also appear in
\cite{Rychkov,DPWW}. Fix $L:=32$ and a real nonnegative function
$\rho\in C_c^\infty((L,L+1))$ with $\int\rho=1$. This function is fixed
throughout this section, and hence the dependence of the constants on
$\rho$ is not indicated in Theorem~\ref{thm:fullrepresentation}. Let
\[
 \psi:=\rho',\qquad \psi_t(x):=t^{-1}\psi(x/t),
 \qquad\text{and}\qquad Q_tf:=\psi_t*f .
\]
The normalization constant is
\begin{equation}\label{eq:cconstant}
 c_\rho:=\int_0^\infty(\rho*\rho)(u)u^{-2}\,du\in(0,\infty).
\end{equation}

\begin{lemma}\label{lem:reproduce}
For any $0<\varepsilon<M<\infty$, let
\[
 R_{\varepsilon,M}:=c_\rho^{-1}\int_\varepsilon^M Q_tQ_t\,\frac{dt}{t},
\]
where $c_\rho$ is as in \eqref{eq:cconstant}. Then $\{R_{\varepsilon,M}\}$ are uniformly bounded on $L^2(\mathbb R)$ and
converge strongly to the identity as $\varepsilon\downarrow0$ and
$M\uparrow\infty$.
\end{lemma}

\begin{proof}
Let $a(x):=(\rho*\rho)'(x)/x$ for any $x\in(0,\infty)$ and $a(x):=0$ otherwise, and
let $a_t(x):=t^{-1}a(x/t)$. By differentiation and integration by
parts, we find that
\[
 \partial_t a_t(x)=-t^{-2}(\rho*\rho)''(x/t)=-t^{-1}(\psi_t*\psi_t)(x)
 \qquad\text{and}\qquad
 \int a=\int_0^\infty(\rho*\rho)(u)u^{-2}\,du=c_\rho .
\]
Since \(\|Q_tQ_t\|_{2\to2}\le\|\psi\|_1^2\), the convolution integral is
absolutely convergent in the operator norm on every compact subinterval of \((0,\infty)\). Therefore,
\[
 R_{\varepsilon,M}f=c_\rho^{-1}(a_\varepsilon*f-a_M*f)
 \qquad\text{and}\qquad \|R_{\varepsilon,M}\|_{2\to2}\le 2c_\rho^{-1}\|a\|_1 .
\]
By the continuity of translations in $L^2$, we have
$a_\varepsilon*f\to c_\rho f$. For any $f\in L^1\cap L^2$,
$\|a_M*f\|_2\le M^{-1/2}\|a\|_2\|f\|_1$. The density and the uniform $L^2$
bound then give the limit as \(M\uparrow\infty\) for any $f\in L^2$. This completes the
proof of Lemma~\ref{lem:reproduce}.
\end{proof}

\subsection{Almost Orthogonality with Causal Support}\label{sec:AO}

In this subsection, we establish the almost orthogonality of the
operators $Q_sTQ_t$. To this end, we combine the standard decay estimates
between wavelet scales \cite{HytLappas,DPWW} with the one-sided supports of
the functions $\psi_t$. We first show that the condition $K(x,y)=0$ for any
$x<y$ in \eqref{eq:kernelrep} implies the following support property of
$T$.

\begin{lemma}\label{lem:causality}
Let $T$ be a bounded linear operator on $L^2(\mathbb R)$
satisfying \eqref{eq:kernelrep} with $K(x,y)=0$ for any $x<y$. Then, for any
$a\in\mathbb R$ and $f\in L^2(\mathbb R)$,
\begin{equation}\label{eq:halflinecausality}
 \mathbf1_{(-\infty,a)}T(\mathbf1_{(a,\infty)}f)=0
 \qquad\text{and}\qquad
 \mathbf1_{(-\infty,a)}Tf
 =\mathbf1_{(-\infty,a)}T(\mathbf1_{(-\infty,a)}f).
\end{equation}
In particular, if $\operatorname{supp}f\subset[a,\infty)$, then
$\operatorname{supp}Tf\subset[a,\infty)$.
\end{lemma}

\begin{proof}
The kernel pairing vanishes for any $f\in C_c^\infty((a,\infty))$ and
$g\in C_c^\infty((-\infty,a))$. By density and the $L^2$ boundedness,
we obtain the first identity in \eqref{eq:halflinecausality}. Splitting $f$
at $a$, we then obtain the second one. This completes the proof of
Lemma~\ref{lem:causality}.
\end{proof}

For any
$s,t\in(0,\infty)$, let $B_{s,t}(u,v)$ be the kernel of $Q_sTQ_t$ given by
the pairing
\[
 B_{s,t}(u,v):=\big\langle T[\psi_t(\cdot-v)],\psi_s(u-\cdot)\big\rangle .
\]
Since $\operatorname{supp}\psi_t(\cdot-v)\subset[v+Lt,v+(L+1)t]$ and
$\operatorname{supp}\psi_s(u-\cdot)\subset[u-(L+1)s,u-Ls]$, the support of $\psi_s(u-\cdot)$ lies to the left of that of $\psi_t(\cdot-v)$ whenever $u-Ls\le v+Lt$. Thus,
Lemma~\ref{lem:causality} gives
\begin{equation}\label{eq:causalgap}
 B_{s,t}(u,v)=0\qquad\text{if }u-v<L(s+t).
\end{equation}

\begin{lemma}\label{lem:AO}
Let $T$ be an upward Calder\'on--Zygmund operator satisfying
\eqref{eq:smooth} and $T1=T^*1=0$ modulo constants, and let
$\delta\in(0,\alpha)$. Then, for any $s,t\in(0,\infty)$ and
$u,v\in\mathbb R$,
\begin{equation}\label{eq:AO}
 |B_{s,t}(u,v)|\lesssim_{\rho,\alpha,\delta}(\|T\|_{2\to2}+C_K)
 \frac{\min\{s,t\}^\delta}{(s+t+|u-v|)^{1+\delta}},
\end{equation}
where the implicit positive constant depends only on $\rho$, $\alpha$, and
$\delta$.
\end{lemma}

\begin{proof}
We use the cancellation argument in \cite[proof of Lemma~4.16]{DPWW}.
Suppose that $s\le t$. Write $f_t:=\psi_t(\cdot-v)$ and $g_s:=\psi_s(u-\cdot)$.
Let $x_0$ be the midpoint of $(u-(L+1)s,u-Ls)$ and let $c:=f_t(x_0)$.
Choose $\eta_s\in C_c^\infty(\mathbb R)$ with $0\le\eta_s\le1$ such that
$\eta_s(x)=1$ for any $|x-x_0|\le4s$ and $\eta_s$ is supported where
$|x-x_0|<8s$. Since $\langle T1,g_s\rangle=0$, we have
\[
 \begin{aligned}
 B_{s,t}(u,v)
 &=\langle T((f_t-c)\eta_s),g_s\rangle\\
 &\quad+\iint [K(x,y)-K(x_0,y)](f_t(y)-c)(1-\eta_s(y))
                         \overline{g_s(x)}\,dy\,dx .
 \end{aligned}
\]
As in the proof of Lemma~\ref{lem:bmovalues}, this identity follows from
applying \(T\) to \(f_t-c\chi_N\), using \(\int g_s=0\) on the separated
tail, and letting \(N\to\infty\). Since
\(|f_t(y)-c|\lesssim\min\{|y-x_0|/t^2,1/t\}\), we have
\(\|(f_t-c)\eta_s\|_2\lesssim s^{3/2}/t^2\), while \(\|g_s\|_2\lesssim s^{-1/2}\)
and \(\|g_s\|_1\lesssim1\). From these, the $L^2$ boundedness of $T$,
\eqref{eq:smooth} with \(|x-x_0|\le s/2\le|y-x_0|/8\), and
\(s^\alpha r^{-1-\alpha}\le s^\delta r^{-1-\delta}\) for \(r\ge s\), we deduce that
\begin{align*}
 |B_{s,t}(u,v)|
 &\lesssim \|T\|_{2\to2}s/t^2+
   C_Ks^\delta\int_0^\infty\min\{r/t^2,1/t\}\,\frac{dr}{r^{1+\delta}}\\
 &\lesssim_\delta(\|T\|_{2\to2}+C_K)s^\delta t^{-1-\delta}.
\end{align*}
For \(s>t\), we write
\(B_{s,t}(u,v)=\overline{\langle T^*g_s,f_t\rangle}\) and apply the above
argument to \(T^*\), with \((f_t,g_s,s,t)\) replaced by
\((g_s,f_t,t,s)\) and with \(T^*1=0\) in place of \(T1=0\); this gives the
above bound with \(s\) and \(t\) interchanged. When
$r:=|u-v|\ge4(L+1)(s+t)$, any $x\in\operatorname{supp}g_s$ and
$y\in\operatorname{supp}f_t$ satisfy $|x-y|\ge r/2$; subtracting the kernel value
at the center of the smaller of the two supports and using \eqref{eq:smooth}, we instead
obtain the bound $C C_K\min\{s,t\}^\delta r^{-1-\delta}$. Since
$s+t+r\simeq t$ when $s\le t$ and $r<4(L+1)(s+t)$, and $s+t+r\simeq r$ otherwise,
combining the two bounds, we obtain \eqref{eq:AO}. This completes the proof
of Lemma~\ref{lem:AO}.
\end{proof}

\subsection{Random Dyadic Systems and Haar Coefficients}\label{sec:randomcontainment}

The supports of $\psi_t(v-\cdot)$ and $\psi_s(\cdot-u)$ are separated by the
support condition \eqref{eq:causalgap}. Containing them in one random dyadic system
and assigning each Haar pair to its smallest common interval preserve
their order.

\begin{theorem}\label{thm:representation}
Let $T$ be an upward Calder\'on--Zygmund operator satisfying
\eqref{eq:smooth} and $T1=T^*1=0$ modulo constants, and let
$\delta\in(0,\alpha)$. Then there exist normalized causal shifts
$\{S_\omega^{ij}\}_{i,j\in\mathbb N}$ of the form \eqref{eq:shift} such that,
for any $f,g\in L^2(\mathbb R)$,
\begin{equation}\label{eq:representation}
 \langle Tf,g\rangle=C_{\rho,\alpha,\delta}(\|T\|_{2\to2}+C_K)
 \mathbb E_\omega\sum_{i,j\ge1}2^{-\delta\max\{i,j\}}
           \langle S_\omega^{ij}f,g\rangle ,
\end{equation}
where the positive constant $C_{\rho,\alpha,\delta}$ depends only on
$\rho$, $\alpha$, and $\delta$. Moreover, for any $\omega$,
\[
 \sum_{i,j\ge1}2^{-\delta\max\{i,j\}}\|S_\omega^{ij}\|_{2\to2}<\infty .
\]
\end{theorem}

\begin{proof}
Let $0<\varepsilon<M<\infty$. By the definition of $R_{\varepsilon,M}$ in Lemma~\ref{lem:reproduce}, we have
\begin{equation}\label{eq:fourfactors}
 R_{\varepsilon,M}TR_{\varepsilon,M}
 =c_\rho^{-2}\int_\varepsilon^M\int_\varepsilon^M
            Q_s[Q_sTQ_t]Q_t\,\frac{dt}{t}\frac{ds}{s},
\end{equation}
where the operator integral is well defined, since $t\mapsto\psi_t$ is
continuous in $L^1(\mathbb R)$ and $\|Q_t\|_{2\to2}\le\|\psi\|_1$ for any
$t\in(0,\infty)$. Let $f$ and $g$ be compactly supported bounded functions,
and fix $s$ and $t$. Notice that
\[
 Q_t(Q_tf)=\int(Q_tf)(v)\,\psi_t(\cdot-v)\,dv
 \qquad\text{and}\qquad
 Q_s^*(Q_s^*g)=\int(Q_s^*g)(u)\,\psi_s(u-\cdot)\,du ,
\]
where $(Q_tf)(v)=\langle f,\psi_t(v-\cdot)\rangle$ and
$\overline{(Q_s^*g)(u)}=\langle\psi_s(\cdot-u),g\rangle$. From this and the
$L^2$ boundedness of $T$, we deduce that
\begin{equation}\label{eq:fixedscalepairing}
 \langle Q_s[Q_sTQ_t]Q_t f,g\rangle
 =\iint B_{s,t}(u,v)\langle f,\psi_t(v-\cdot)\rangle
                          \langle\psi_s(\cdot-u),g\rangle\,du\,dv.
\end{equation}
Moreover, the integral in \eqref{eq:fixedscalepairing} converges absolutely,
since $Q_tf$ and $Q_s^*g$ are compactly supported and
\[
 |B_{s,t}(u,v)|\le\|T\|_{2\to2}\|\psi_t\|_2\|\psi_s\|_2
 =\|T\|_{2\to2}\|\psi\|_2^2(st)^{-1/2} .
\]

Next, we place the supports of these functions in random
dyadic systems. Let $B_{s,t}(u,v)\ne0$ and $d:=u-v$. Then
$d\ge L(s+t)$ by \eqref{eq:causalgap}. Notice that $\psi_t(v-\cdot)$ and
$\psi_s(\cdot-u)$ are supported, respectively, in
\[
 I_*:=(v-(L+1)t,v-Lt)\qquad\text{and}\qquad J_*:=(u+Ls,u+(L+1)s).
\]
Hence $\inf J_*-\sup I_*=d+L(s+t)$, and the smallest interval containing
$I_*\cup J_*$ has length
\[
 D_*:=d+(L+1)(s+t)\le d+\frac{L+1}{L}d=d+\frac{33}{32}d\le3d .
\]
We use the random dyadic systems
\cite[Section~9.1]{NTVnonhom}\cite[Section~2]{Hytonen}
\[
 \mathcal D^\omega:=\{2^{-k}[m,m+1)+\theta_k(\omega):k,m\in\mathbb Z\}
 \qquad\text{with}\qquad \theta_k(\omega):=\sum_{\ell>k}2^{-\ell}\omega_\ell,
\]
where $\{\omega_\ell\}_\ell$ are independent uniform bits. At the
side lengths in $[8t,16t)$, $[8s,16s)$, and $[8D_*,16D_*)$, respectively, we require $I_*$, $J_*$, and the smallest interval containing $I_*\cup J_*$ to lie in single dyadic intervals of these lengths.
Since, for any $k$, $\theta_k(\omega)$ is uniformly distributed in
$[0,2^{-k})$, the probability that an endpoint of a dyadic interval
of length $\ell$ meets an interval $J$ is at most $|J|/\ell$; hence each
requirement fails with probability at most $1/8$. Thus, the event $E$ that all three
requirements hold has \(\pi_E:=\mathbb P(E)\ge5/8\). Denote these dyadic intervals by
$I_0$, $J_0$, and $K_0$. Since $|K_0|\ge8D_*>16(s+t)>\max\{|I_0|,|J_0|\}$ and
$I_*\cup J_*\subset K_0$, the nesting gives $I_0,J_0\subset K_0$. Moreover,
\[
 |I_0\setminus I_*|+|J_0\setminus J_*|<16(s+t)<d+L(s+t)=\inf J_*-\sup I_*,
\]
and hence $I_0<J_0$.

Let \(E:=\varnothing\) when \(B_{s,t}=0\). With \(\mathbf1_E/\pi_E:=0\) when
\(\pi_E=0\), we have
\[
 \mathbb E_\omega\!\left[\frac{\mathbf1_E}{\pi_E} B_{s,t}(u,v)\right]
 =B_{s,t}(u,v),
\]
and we use this identity in \eqref{eq:fixedscalepairing}. Both these functions have integral zero and expand in the cancellative Haar functions of the dyadic intervals $I_0$ and $J_0$, respectively. For any Haar intervals $I\subset I_0$ and $J\subset J_0$,
we assign the coefficient directly to $K:=I\vee J$. On the nonzero part of
its integrand, $I$ meets $I_*$ and $J$ meets $J_*$. Hence
\begin{equation}\label{eq:containerdistance}
 d+L(s+t)\le |K|\le |K_0|<48d,
 \qquad I\subset K^-,\qquad\text{and}\qquad J\subset K^+ ,
\end{equation}
where $K$ exists since both intervals lie in $K_0$ and are disjoint.

We next define the coefficients. On \(E\), let \(\Theta_{IJK}^\omega\) be
\(\pi_E^{-1}\) times the indicator of the event \(I\subset I_0\cap K^-\)
and \(J\subset J_0\cap K^+\); these are the pairs with \(K=I\vee J\). Let
\(\Theta_{IJK}^\omega:=0\) outside \(E\), and let
\begin{align}\label{eq:explicitcoefficient}
 a_{IJK}^\omega
 :=c_\rho^{-2}\int_0^\infty\int_0^\infty\iint
 \Theta_{IJK}^\omega B_{s,t}(u,v)
 \langle\psi_t(v-\cdot),h_I\rangle
 \langle\psi_s(\cdot-u),h_J\rangle
 \,du\,dv\,\frac{dt}{t}\frac{ds}{s}.
\end{align}
The truncated coefficients are defined by the same integral with
$s,t\in[\varepsilon,M]$. Note that all the pairings of Haar functions with $\psi_t$ and $\psi_s$ in this formula are real. To control their absolute integrals, let $a:=|I|$,
$b:=|J|$, and $R:=|K|$. By the Haar cancellation, we have
\[
 |\langle\psi_t(v-\cdot),h_I\rangle|\lesssim_\rho a^{3/2}/t^2
 \qquad\text{and}\qquad
 |\langle\psi_s(\cdot-u),h_J\rangle|\lesssim_\rho b^{3/2}/s^2 .
\]
The containment gives $a<16t$ and $b<16s$. The variables $v$ and $u$ lie in
$I+[Lt,(L+1)t]$ and $J-[Ls,(L+1)s]$ when the pairings are nonzero, so that
their ranges have lengths at most $17t$ and $17s$. From \eqref{eq:AO} and
\eqref{eq:containerdistance}, it follows that the coefficient integral in
absolute value is at most
\[
 C(\|T\|_{2\to2}+C_K)\frac{\sqrt{ab}}{R}
 \int_{b/16}^{\infty}\int_{a/16}^{\infty}
      \frac{b}{s}\frac{a}{t}\left(\frac{\min\{s,t\}}R\right)^\delta
      \frac{dt}{t}\frac{ds}{s}.
\]
For $a\le b$, we replace $\min\{s,t\}^\delta$ by $t^\delta$ and separate
the integrals, which gives the bound
$16^{2-\delta}(a/R)^\delta/(1-\delta)$.
Interchanging the roles of $s$ and $t$, we obtain the bound
$16^{2-\delta}(b/R)^\delta/(1-\delta)$ for the case $b<a$. Thus, we have
\begin{equation}\label{eq:coefficientdecay}
 |a_{IJK}^\omega|
 \lesssim_{\rho,\alpha,\delta}(\|T\|_{2\to2}+C_K)
 \frac{\sqrt{|I||J|}}{|K|}
 \left(\frac{\min\{|I|,|J|\}}{|K|}\right)^\delta .
\end{equation}
Notice that the above argument bounds the integral in
\eqref{eq:explicitcoefficient} with the integrand replaced by its absolute
value. Hence \eqref{eq:coefficientdecay} also holds for this integral and for
the same integral with $(s,t)$ restricted to any measurable subset of
$(0,\infty)^2$; in particular, it holds for the truncated coefficients.

Next, we normalize the coefficients. If $|I|=2^{-i}|K|$ and
$|J|=2^{-j}|K|$ with $i,j\in\mathbb N$, then
\[
 \frac{\min\{|I|,|J|\}}{|K|}=2^{-\max\{i,j\}},
\]
and hence the last factor in \eqref{eq:coefficientdecay} equals
$2^{-\delta\max\{i,j\}}$. Let $C_{\rho,\alpha,\delta}$ be the implicit
constant in \eqref{eq:coefficientdecay}, and let
\[
 S_\omega^{ij}f:=\frac{2^{\delta\max\{i,j\}}}
                     {C_{\rho,\alpha,\delta}(\|T\|_{2\to2}+C_K)}
 \sum_{K\in\mathcal D^\omega}
 \sum_{\substack{I\subset K^-,\ |I|=2^{-i}|K|\\J\subset K^+,\ |J|=2^{-j}|K|}}
 a_{IJK}^\omega\langle f,h_I\rangle h_J .
\]
Let $S_{\omega,\varepsilon,M}^{ij}$ be defined in the same way with the
truncated coefficients. If $\|T\|_{2\to2}+C_K=0$, then we let all these
shifts be zero. By \eqref{eq:coefficientdecay}, $S_\omega^{ij}$ and
$S_{\omega,\varepsilon,M}^{ij}$ are of the form \eqref{eq:shift}, and hence,
by \eqref{eq:shiftnormalization}, they satisfy the contraction and the
maximal truncation estimates for every subfamily. From the above
construction, we deduce that, for any fixed $\varepsilon$ and $M$ and for any
compactly supported bounded $f$ and $g$,
\begin{equation}\label{eq:restrictedrepresentation}
 \langle R_{\varepsilon,M}TR_{\varepsilon,M}f,g\rangle
 =C_{\rho,\alpha,\delta}(\|T\|_{2\to2}+C_K)
 \mathbb E_\omega\sum_{i,j\ge1}2^{-\delta\max\{i,j\}}
           \langle S_{\omega,\varepsilon,M}^{ij}f,g\rangle .
\end{equation}

We now justify the rearrangements in the above construction.
Let $f$ and $g$ be compactly supported bounded functions. By the
Cauchy--Schwarz inequality and Bessel's inequality, we have
\[
 \begin{aligned}
 \sum_{I\subset I_0}
   |\langle f,h_I\rangle\langle\psi_t(v-\cdot),h_I\rangle|
   &\le\|f\|_2\|\psi_t\|_2=\|f\|_2\|\psi\|_2t^{-1/2},\\
 \sum_{J\subset J_0}
   |\langle\psi_s(\cdot-u),h_J\rangle\langle h_J,g\rangle|
   &\le\|g\|_2\|\psi_s\|_2=\|g\|_2\|\psi\|_2s^{-1/2}.
 \end{aligned}
\]
Moreover, if these two sums are nonzero, then $I_0$ meets
$\operatorname{supp}f$ and $J_0$ meets $\operatorname{supp}g$. Since
$I_*\subset I_0$, $J_*\subset J_0$, $|I_0|<16t$, and $|J_0|<16s$, it follows
that, for $s,t\le M$,
\[
 v\in V_M:=\operatorname{supp}f+[-49M,49M]
 \qquad\text{and}\qquad
 u\in U_M:=\operatorname{supp}g+[-49M,49M].
\]
Using this, the bound for $|B_{s,t}(u,v)|$, and $\pi_E^{-1}\le8/5$ on $E$,
we find that, uniformly in $\omega$, the absolute value of the integrand is
at most
\[
 C\|T\|_{2\to2}\|\psi\|_2^4\|f\|_2\|g\|_2(st)^{-1}
 \mathbf1_{V_M}(v)\mathbf1_{U_M}(u),
\]
which is integrable over $[\varepsilon,M]^2\times\mathbb R^2$ with respect to
$\frac{ds}{s}\frac{dt}{t}\,du\,dv$. Thus, we may expand
\eqref{eq:fixedscalepairing} in the Haar functions, insert it into
\eqref{eq:fourfactors}, and regroup the resulting terms according to
$K=I\vee J$.

We now show the measurability in $\omega$. Indexing the dyadic intervals of
$\mathcal D^\omega$ by $(k,m)$, we find that their endpoints and Haar
functions are measurable in $\omega$. Moreover, since
$(t,v)\mapsto\psi_t(\cdot-v)$ is continuous in $L^2(\mathbb R)$, we find that
the map $(s,t,u,v)\mapsto B_{s,t}(u,v)$ is continuous. In addition, the
choices of the side lengths are Borel, and the conditions defining $E$ are
countable unions of inequalities between endpoints. From this, we deduce
that $\mathbf1_E$ is jointly measurable, which, together with the
integration in $\omega$, further implies that $\pi_E(s,t,u,v)$ is
measurable. Therefore, the coefficient integrals indexed by $(k,m)$ and the
scalar pairings of the finite sums of shifts are measurable in $\omega$.
Exhausting the intervals and using the orthogonality at each complexity, we
find that the scalar pairings of the shifts are also measurable in
$\omega$, and hence the expectation in \eqref{eq:restrictedrepresentation}
is well defined. This, combined with \eqref{eq:shiftnormalization} and
Lemma~\ref{lem:reproduce}, further implies that
\eqref{eq:restrictedrepresentation} holds for any $f,g\in L^2(\mathbb R)$.

Finally, we let $\varepsilon\downarrow0$ and $M\uparrow\infty$. By the
absolute integrability in \eqref{eq:explicitcoefficient} and the dominated
convergence theorem, each truncated coefficient converges to the
corresponding coefficient $a_{IJK}^\omega$. Testing first on finite Haar
combinations and then using the density and the contraction bound in
\eqref{eq:shiftnormalization}, we find that, on any fixed dyadic system,
for any $f,g\in L^2(\mathbb R)$ and $i,j\in\mathbb N$,
\[
 \lim_{\varepsilon\downarrow0,\ M\uparrow\infty}
 \langle S_{\omega,\varepsilon,M}^{ij}f,g\rangle
 =\langle S_\omega^{ij}f,g\rangle .
\]
Moreover, by \eqref{eq:shiftnormalization}, we have
\[
 2^{-\delta\max\{i,j\}}\bigl|\langle S_{\omega,\varepsilon,M}^{ij}f,g\rangle\bigr|
 \le2^{-\delta\max\{i,j\}}\|f\|_2\|g\|_2
 \qquad\text{and}\qquad
 \sum_{i,j\ge1}2^{-\delta\max\{i,j\}}
 =\sum_{n\ge1}(2n-1)2^{-\delta n}<\infty .
\]
Using this and the dominated convergence theorem, we may take the limit
inside the series and the expectation in
\eqref{eq:restrictedrepresentation}. On the other
hand, by Lemma~\ref{lem:reproduce} and the uniform bounds on
$R_{\varepsilon,M}$, we have $R_{\varepsilon,M}TR_{\varepsilon,M}\to T$
strongly, and hence the left-hand side of
\eqref{eq:restrictedrepresentation} tends to $\langle Tf,g\rangle$. This proves \eqref{eq:representation} and hence
completes the proof of Theorem~\ref{thm:representation}.
\end{proof}

\subsection{Causal Paraproducts}\label{sec:bmoparaproducts}

The causal paraproducts below recover the two BMO symbols with the same direction as $T$. We use the sibling
averages proposed by Chen et al.\ \cite[Section~5, item~(7)]{CHL} in the
reflected orientation. For any $b\in\operatorname{BMO}_2$ and any dyadic
interval $Q$, let $\beta_Q:=\langle b,h_Q\rangle$, and, for any right child
$Q$, let $R_Q$ be its left sibling. Then the causal paraproduct in
\eqref{eq:causalpara} is
\[
 \Pi_b^\uparrow f
  =\sum_{Q\text{ a right child}}\beta_Q\langle f\rangle_{R_Q}h_Q .
\]

\begin{lemma}\label{lem:parabound}
Let $b\in\operatorname{BMO}_2$, $p\in(1,\infty)$, and $w\in A_p^\uparrow$.
Then, uniformly in the dyadic system,
\begin{equation}\label{eq:parabound}
 \|\Pi_b^\uparrow\|_{L^p(w)\to L^p(w)}
 \lesssim_p \|b\|_{\operatorname{BMO}_2}X,
\end{equation}
where $X$ is as in \eqref{eq:Xfactors} and the implicit positive constant
depends only on $p$.
\end{lemma}

\begin{proof}
Let $B:=\|b\|_{\operatorname{BMO}_2}$. Since the operator vanishes for
$B=0$, we may assume that $B>0$. For any dyadic interval $J$, by the
orthogonality of the Haar functions,
\begin{equation}\label{eq:paracarleson}
 \sum_{Q\subset J}|\beta_Q|^2
 =\int_J|b-\langle b\rangle_J|^2\le B^2|J| .
\end{equation}
If $R_Q\subsetneq J$, then $Q\subset J$; moreover, there is at most one $Q$
with $R_Q=J$, namely the right sibling of $J$, and, for it,
$|\beta_Q|^2\le B^2|Q|=B^2|J|$ by \eqref{eq:paracarleson}. Hence, we have
\[
 \sum_{Q:\,R_Q\subset J}|\beta_Q|^2\le2B^2|J| .
\]
For any dyadic interval $J$, let $a_J:=\sum_{Q:\,R_Q=J}|\beta_Q|^2$. Then,
for any dyadic interval $U$,
\[
 \sum_{J\subset U}a_J=\sum_{Q:\,R_Q\subset U}|\beta_Q|^2\le2B^2|U| .
\]
From this and \eqref{eq:weightedembedding} with the Lebesgue measure and
$C_\mu:=2B^2$, we deduce that, for any $f\in L^2(\mathbb R)$,
\begin{equation}\label{eq:paraembedding}
 \sum_{Q\text{ a right child}}|\beta_Q|^2|\langle f\rangle_{R_Q}|^2
 \le8B^2\|f\|_2^2 .
\end{equation}

For any finite family $\mathcal A$ of right children, let
\[
 \Pi_{\mathcal A}f:=\sum_{Q\in\mathcal A}\beta_Q\langle f\rangle_{R_Q}h_Q .
\]
We now show that $(4\sqrt8B)^{-1}\Pi_{\mathcal A}$ is a normalized causal
dyadic operator with parameters $(0,1)$. For any right child $Q$, let
$K:=Q^{(1)}$, so that $Q=K^+$ and $R_Q=K^-$. The term with index $Q$ has the kernel $\beta_Qh_Q(x)\mathbf1_{R_Q}(y)/|R_Q|$. Since
$|\beta_Q|\le B|Q|^{1/2}$ by \eqref{eq:paracarleson} and
$|h_Q|=|Q|^{-1/2}\mathbf1_Q$, we have
\[
 \Bigl|\beta_Qh_Q(x)\frac{\mathbf1_{R_Q}(y)}{|R_Q|}\Bigr|
 \le\frac{B}{|Q|}\mathbf1_{K^+}(x)\mathbf1_{K^-}(y)
 =\frac{2B}{|K|}\mathbf1_{K^+}(x)\mathbf1_{K^-}(y).
\]
Moreover, this kernel is constant in $y$ on each child of $K$, and constant
in $x$ on each child of $Q=K^+$, that is, on each generation $2$ descendant
of $K$. Thus, since $4\sqrt8B\ge2B$, the operator
$(4\sqrt8B)^{-1}\Pi_{\mathcal A}$ satisfies
Definition~\ref{def:dyadicoperator}(i) and~(ii) with $(i,j)=(0,1)$.

It remains to verify Definition~\ref{def:dyadicoperator}(iii).
Since any subfamily of $\mathcal A$ is again a finite family of right
children, it suffices to consider $\mathcal A$ itself. By the orthogonality of
the Haar functions and \eqref{eq:paraembedding}, we have
\[
 \|\Pi_{\mathcal A}f\|_2
 =\Bigl(\sum_{Q\in\mathcal A}|\beta_Q|^2|\langle f\rangle_{R_Q}|^2\Bigr)^{1/2}
 \le\sqrt8B\|f\|_2 .
\]
Let $E_\ell$ denote the conditional expectation on the dyadic intervals of
length $\ell$. Since $|Q|=|K|/2$, for any integers $m<n$,
\[
 \sum_{Q\in\mathcal A:\,2^m\le|K|<2^n}\beta_Q\langle f\rangle_{R_Q}h_Q
 =\bigl(E_{2^{m-2}}-E_{2^{n-2}}\bigr)\Pi_{\mathcal A}f .
\]
Hence the maximal truncation of $\Pi_{\mathcal A}f$ is at most
$2\sup_\ell|E_\ell\Pi_{\mathcal A}f|$, which, together with Doob's
inequality, further implies that its $L^2$ norm is at most
\[
 2\Bigl\|\sup_\ell|E_\ell\Pi_{\mathcal A}f|\Bigr\|_2
 \le4\|\Pi_{\mathcal A}f\|_2\le4\sqrt8B\|f\|_2 .
\]
On the other hand, the adjoint of the term with index $Q$ is
$g\mapsto\overline{\beta_Q}\langle g,h_Q\rangle\mathbf1_{R_Q}/|R_Q|$. Let
$\varphi$ be a nonnegative function with $\|\varphi\|_2=1$. By the
Cauchy--Schwarz inequality and \eqref{eq:paraembedding} with $f$ replaced by
$\varphi$, we have
\[
 \int\sum_{Q\in\mathcal A}|\beta_Q|\,|\langle g,h_Q\rangle|
   \frac{\mathbf1_{R_Q}}{|R_Q|}\,\varphi
 =\sum_{Q\in\mathcal A}|\beta_Q|\,|\langle g,h_Q\rangle|\,
   \langle\varphi\rangle_{R_Q}
 \le\sqrt8B\Bigl(\sum_{Q\in\mathcal A}|\langle g,h_Q\rangle|^2\Bigr)^{1/2}
 \le\sqrt8B\|g\|_2 .
\]
By duality, this implies that
\[
 \Bigl\|\sum_{Q\in\mathcal A}|\beta_Q|\,|\langle g,h_Q\rangle|
   \frac{\mathbf1_{R_Q}}{|R_Q|}\Bigr\|_2\le\sqrt8B\|g\|_2 .
\]
Since the maximal truncation of the adjoint is pointwise bounded by the
function on the left-hand side, its $L^2$ norm is at most
$\sqrt8B\|g\|_2$. This proves the claim. Moreover, let \(\{\mathcal A_n\}_{n\in\mathbb N}\) be an increasing sequence
of finite families of right children whose union is the family of all
right children. Using the above estimates, we find that, for any
\(n\in\mathbb N\) and any finite family \(\mathcal A\) of right children with
\(\mathcal A\cap\mathcal A_n=\varnothing\),
\[
 \|\Pi_{\mathcal A}f\|_2
 \le\Bigl(\sum_{Q\notin\mathcal A_n}|\beta_Q|^2|\langle f\rangle_{R_Q}|^2\Bigr)^{1/2}
 \qquad\text{and}\qquad
 \|\Pi_{\mathcal A}^*g\|_2
 \le\sqrt8B\Bigl(\sum_{Q\notin\mathcal A_n}|\langle g,h_Q\rangle|^2\Bigr)^{1/2},
\]
where \(Q\) runs over the right children. By \eqref{eq:paraembedding} and
Bessel's inequality, both right-hand sides tend to zero as \(n\to\infty\).
From this, we deduce that \(\{\Pi_{\mathcal A_n}f\}_n\) and
\(\{\Pi_{\mathcal A_n}^*g\}_n\) are Cauchy sequences in \(L^2(\mathbb R)\), and
hence the partial sums of \(\Pi_b^\uparrow\) and of its adjoint converge
strongly in \(L^2(\mathbb R)\).

Using the claim and applying Theorem~\ref{thm:mixeddyadicp} with
$(i,j)=(0,1)$, we find that every finite partial sum $\Pi_{\mathcal A}$ of
$\Pi_b^\uparrow$ satisfies
$\|\Pi_{\mathcal A}\|_{L^p(w)\to L^p(w)}\lesssim_pBX$. Let $f$ and $g$ be
bounded compactly supported functions. Letting $\mathcal A$ increase and
using the strong $L^2$ convergence, we obtain
\[
 |\langle\Pi_b^\uparrow f,g\rangle|
 =\lim_{\mathcal A}|\langle\Pi_{\mathcal A}f,g\rangle|
 \lesssim_pBX\|f\|_{L^p(w)}\|g\|_{L^{p'}(\sigma)} .
\]
Using this, the duality between $L^p(w)$ and $L^{p'}(\sigma)$ with respect
to $\langle\cdot,\cdot\rangle$, and the density of the bounded compactly
supported functions in both spaces, we conclude \eqref{eq:parabound}. Finally, we show that the weighted extension of $\Pi_b^\uparrow$
coincides with $\Pi_b^\uparrow$ on the bounded compactly supported functions.
Every $h\in L^p(w)$ is locally integrable. Indeed, by H\"older's
inequality, for any bounded interval $J$,
\[
 \|h\|_{L^1(J)}=\int_J|h|w^{1/p}w^{-1/p}
 \le\|h\|_{L^p(w)}\sigma(J)^{1/p'} .
\]
Hence, for any bounded compactly supported $f$, the weighted extension of
$\Pi_b^\uparrow$ at $f$ and the function $\Pi_b^\uparrow f\in L^2(\mathbb R)$
have the same pairings with all bounded compactly supported functions, and
hence they coincide.
This completes the proof of Lemma~\ref{lem:parabound}.
\end{proof}

Notice that, for any fixed \(\omega\), the kernel of
\(\Pi_{b,\omega}^\uparrow\) has jumps at the endpoints of the Haar intervals.
In the following proposition, we average over \(\omega\) to obtain the
regularity of the kernel. The factor $2$ below comes from the independent
bit that determines the right children.

\begin{proposition}\label{prop:generalpara}
Let $b\in\operatorname{BMO}_2$. For any $f,g\in L^2(\mathbb R)$, let
\[
 \langle P_b^\uparrow f,g\rangle:=2\mathbb E_\omega
        \langle\Pi_{b,\omega}^\uparrow f,g\rangle
 \qquad\text{and}\qquad
 \langle P_b^\downarrow f,g\rangle:=2\mathbb E_\omega
        \langle\Pi_{b,\omega}^\downarrow f,g\rangle .
\]
Then $P_b^\uparrow$ is an upward Calder\'on--Zygmund operator whose kernel
$K_P$ satisfies \eqref{eq:size} and \eqref{eq:smooth} with $\alpha=1$, and
\begin{align}
 \|P_b^\uparrow\|_{2\to2}+C_{K_P}
 &\lesssim\|b\|_{\operatorname{BMO}_2},\label{eq:paraczo}\\
 P_b^\uparrow1=b\qquad\text{and}\qquad (P_b^\uparrow)^*1&=0
 \quad\text{modulo constants}.\label{eq:paravalues}
\end{align}
Moreover, for any $p\in(1,\infty)$ and $w\in A_p^\uparrow$,
\begin{equation}\label{eq:paraweighted}
 \|P_b^\uparrow\|_{L^p(w)\to L^p(w)}
 \lesssim_p\|b\|_{\operatorname{BMO}_2}X .
\end{equation}
Furthermore, $P_b^\downarrow$ satisfies \eqref{eq:paraczo} and
\eqref{eq:paravalues} with $\uparrow$ replaced by $\downarrow$, and its kernel
satisfies \eqref{eq:size} and \eqref{eq:smooth} with $\alpha=1$ and vanishes
for any $x>y$.
\end{proposition}

\begin{proof}
Let $B:=\|b\|_{\operatorname{BMO}_2}$. Since $\int h_Q=0$, we have $\beta_Q=\langle b+c,h_Q\rangle$ for any constant $c$, and hence the operators do not change when a constant is added to $b$. Let
$f,g\in L^2(\mathbb R)$. Then the function
$\omega\mapsto\langle\Pi_{b,\omega}^\uparrow f,g\rangle$ is measurable, since
it is the limit of finite sums of measurable functions. Moreover, by the
bound $\|\Pi_{\mathcal A}f\|_2\le\sqrt8B\|f\|_2$ in the proof of
Lemma~\ref{lem:parabound}, we have, for any $\omega$,
\[
 |\langle\Pi_{b,\omega}^\uparrow f,g\rangle|\le\sqrt8B\|f\|_2\|g\|_2 .
\]
Hence
\[
 \langle P_b^\uparrow f,g\rangle
 =2\mathbb E_\omega\langle\Pi_{b,\omega}^\uparrow f,g\rangle
 \qquad\text{satisfies}\qquad
 |\langle P_b^\uparrow f,g\rangle|\le2\sqrt8B\|f\|_2\|g\|_2 .
\]
Similarly, for any bounded compactly supported $f$ and $g$, by
\eqref{eq:parabound},
\[
 |\langle P_b^\uparrow f,g\rangle|
 \le2\sup_\omega\|\Pi_{b,\omega}^\uparrow\|_{L^p(w)\to L^p(w)}
    \|f\|_{L^p(w)}\|g\|_{L^{p'}(\sigma)}
 \lesssim_pBX\|f\|_{L^p(w)}\|g\|_{L^{p'}(\sigma)} .
\]
Since $L^{p'}(\sigma)$ is the dual of $L^p(w)$ with respect to the pairing
$\langle\cdot,\cdot\rangle$ and the bounded compactly supported functions
are dense in both spaces, we obtain \eqref{eq:paraweighted}.

We next prove \eqref{eq:paraczo}. At length $\ell$, the kernel of the
paraproduct \(\Pi_{b,\omega}^\uparrow\) is
\[
 k_{\omega,\ell}(x,y)=
 \sum_{\substack{Q\text{ right}\\|Q|=\ell}}
      \beta_Qh_Q(x)\frac{\mathbf1_{R_Q}(y)}{\ell}
 \qquad\text{with}\qquad
 |k_{\omega,\ell}(x,y)|\le
       \frac B\ell\mathbf1_{\{0<x-y\le2\ell\}}.
\]
Then $K_P:=2\sum_\ell\mathbb E_\omega k_{\omega,\ell}$ satisfies
$|K_P(x,y)|\le2\sum_{\ell\ge|x-y|/2}B/\ell\le8B/|x-y|$, where the summation is
taken over dyadic $\ell$. The sum and the expectation converge absolutely for $x$ and $y$ in
compact sets at positive distance, and hence $P_b^\uparrow$ satisfies
\eqref{eq:kernelrep} with the kernel $K_P$.
If $|h|\le|x-y|/2$, then a change from $x$ to $x+h$ in the kernel at length $\ell$
requires an endpoint or a midpoint of a length-$\ell$ interval to meet the
segment, which has probability at most $C\min\{1,|h|/\ell\}$. Moreover, by the size estimate, a nonzero difference also requires
$2\ell\ge\min\{|x-y|,|x+h-y|\}\ge|x-y|/2$. Using these, we find that
\[
 |K_P(x+h,y)-K_P(x,y)|
 \lesssim B|h|\sum_{\ell\ge|x-y|/4}\ell^{-2}
 \lesssim B|h|/|x-y|^2 .
\]
On the other hand, if $|h|\le|x-y|/2$, then a change from $y$ to $y+h$ in
the kernel at length $\ell$ requires an endpoint of a sibling interval $R_Q$
of length $\ell$ to meet the segment between $y$ and $y+h$, which has
probability at most $C\min\{1,|h|/\ell\}$. Using this and the above
argument, we conclude that
$|K_P(x,y+h)-K_P(x,y)|\lesssim B|h|/|x-y|^2$, which proves
\eqref{eq:paraczo}.

We now identify the two distributions. Let $g$ be a smooth function with
$\int g=0$ supported in an interval $U$ of length $d$, and let
$E_\ell^\omega$ be the conditional expectation on the intervals of
$\mathcal D^\omega$ of length $\ell$. If $\ell>d$, then
$E_\ell^\omega g=0$ except when a boundary meets $U$, which is an event of
probability at most $d/\ell$; on that event, at most two adjacent dyadic intervals
$C_1$ and $C_2$ contribute, and, since $\int g=0$,
\[
 |\langle b,E_\ell^\omega g\rangle|
 =\Bigl|\bigl(\langle b\rangle_{C_1}-\langle b\rangle_{C_2}\bigr)\int_{C_1}g\Bigr|
 \le4B\|g\|_1 ,
\]
where we used the BMO estimate on $C_1\cup C_2$. Thus,
\[
 \mathbb E_\omega|\langle b,E_\ell^\omega g\rangle|
 \lesssim B\|g\|_1d/\ell .
\]
For \(r\le1\), the following estimate is uniform in \(\omega\):
\[
 |\langle b,E_r^\omega g-g\rangle|
 \le r\|g'\|_\infty\|b\|_{L^1(U+[-1,1])}.
\]
At each dyadic length \(\ell\),
\[
 E_{\ell/2}^\omega-E_\ell^\omega
 =\sum_{|Q|=\ell}\langle\,\cdot\,,h_Q\rangle h_Q .
\]
Summing this identity over the dyadic lengths \(\ell\) from \(2r\) to \(R\), we find that, as
\(r\downarrow0\) and \(R\uparrow\infty\) through dyadic lengths,
\[
 \mathbb E_\omega\sum_{r<|Q|\le R}\beta_Q\langle h_Q,g\rangle
 =\mathbb E_\omega\langle b,E_r^\omega g-E_R^\omega g\rangle
 \longrightarrow\langle b,g\rangle .
\]
For $Q=2^{-k}[m,m+1)+\theta_k(\omega)$, $Q$ is a right child if and only
if $m-\omega_k$ is odd, while the product $\beta_Q\langle h_Q,g\rangle$
depends only on $\{\omega_j\}_{j>k}$. Since $\omega_k$ is independent of
$\{\omega_j\}_{j>k}$ and takes each value with probability $1/2$, we have,
for any dyadic length $\ell$,
\[
 2\mathbb E_\omega\sum_{\substack{|Q|=\ell\\Q\text{ right}}}
   \beta_Q\langle h_Q,g\rangle
 =\mathbb E_\omega\sum_{|Q|=\ell}\beta_Q\langle h_Q,g\rangle .
\]

It remains to compare the reconstructed sum with the definition of
$P_b^\uparrow1$ and $(P_b^\uparrow)^*1$ in Subsection~\ref{sec:T1}, which,
by Lemma~\ref{lem:bmovalues}, does not depend on the choice of the function
$\chi$ there. Take a uniformly bounded smooth compactly supported function
$\chi_R$ equal to $1$ on $[-R,R]$, with $U\subset[-R/4,R/4]$ and $d<R/8$.
Notice that $\langle h_Q,g\rangle=0$ unless $Q$ meets $U$, and
$\langle g\rangle_{R_Q}=0$ unless $R_Q$ meets $U$. We first consider the lengths $\ell\le R/4$. In this case, if $Q\cup R_Q$ meets $U$, then, since
$|Q\cup R_Q|=2\ell\le R/2$ and $U\subset[-R/4,R/4]$, we have
$Q\cup R_Q\subset[-3R/4,3R/4]$, and hence
\[
 \langle\chi_R\rangle_{R_Q}=1
 \qquad\text{and}\qquad
 \langle h_Q,\chi_R\rangle=0 .
\]
Thus, all the terms with $\ell\le R/4$ in the sum below vanish. On the other
hand, let $\ell>R/4$. Since $\int g=0$, the pairings $\langle h_Q,g\rangle$
and $\langle g\rangle_{R_Q}$ vanish unless an endpoint of a dyadic interval
of length $\ell$ or the midpoint of $Q$ meets $U$. This event has
probability at most $Cd/\ell$, and, on this event, for each of the two terms
below, the sum over the right children $Q$ with $|Q|=\ell$ has at most two
nonzero terms. Moreover, by \eqref{eq:paracarleson}, we have
$|\beta_Q|\le B\ell^{1/2}$, and
\[
 |\langle h_Q,g\rangle|\le\ell^{-1/2}\|g\|_1,\qquad
 |\langle g\rangle_{R_Q}|\le\ell^{-1}\|g\|_1,\qquad\text{and}\qquad
 |\langle h_Q,\chi_R\rangle|\le\|\chi_R\|_\infty\ell^{1/2} .
\]
Since $\chi_R$ is uniformly bounded, each nonzero term is at most
$CB\|g\|_1$. Summing over the dyadic lengths $\ell>R/4$, we conclude that
\[
 \begin{aligned}
 &\mathbb E_\omega\sum_{Q\text{ right}}
 \Bigl(
 |\beta_Q\langle h_Q,g\rangle(\langle\chi_R\rangle_{R_Q}-1)|
 +|\beta_Q\langle g\rangle_{R_Q}\langle h_Q,\chi_R\rangle|
 \Bigr)\\
 &\qquad\lesssim B\|g\|_1\sum_{\ell>R/4}\frac d\ell
 \lesssim B\|g\|_1\frac dR .
 \end{aligned}
\]
Applying this to finitely many lengths and then using the preceding
reconstruction and the strong $L^2$ limits for $\chi_R$ and $g$, we obtain
\[
 |\langle P_b^\uparrow\chi_R,g\rangle-\langle b,g\rangle|
 +|\langle (P_b^\uparrow)^*\chi_R,g\rangle|
 \lesssim B\|g\|_1d/R ,
\]
which proves \eqref{eq:paravalues}. The assertions for $P_b^\downarrow$
follow in the same way, with the right children replaced by the left
children, that is, with $m-\omega_k$ even in the above parity argument. This completes the proof of
Proposition~\ref{prop:generalpara}.
\end{proof}

\subsection{Proof of Theorem~\ref{thm:fullrepresentation}}\label{sec:fullproof}

In this subsection, we prove Theorem~\ref{thm:fullrepresentation}.
To this end, we subtract the averaged paraproducts from $T$ and then apply
Theorem~\ref{thm:representation}. We also show that
Theorem~\ref{thm:fullrepresentation} gives a second proof of
\eqref{eq:intromixedbound} for H\"older kernels.

\begin{proof}[Proof of Theorem~\ref{thm:fullrepresentation}]
Let $b:=T1$ and $c:=T^*1$, and let
\[
 T^0:=T-P_b^\uparrow-(P_c^\downarrow)^* .
\]
The kernels of $P_b^\uparrow$ and $(P_c^\downarrow)^*$ vanish for
any $x<y$. Moreover, by Proposition~\ref{prop:generalpara}, these kernels
satisfy \eqref{eq:smooth} with $\alpha=1$, and hence, since
$|h|/|x-y|\le(|h|/|x-y|)^\alpha$ for $|h|\le|x-y|$, they also satisfy
\eqref{eq:smooth} with the given $\alpha\in(0,1]$. By \eqref{eq:paravalues},
we have, modulo constants,
\[
 T^01=b-b-0=0
 \qquad\text{and}\qquad
 (T^0)^*1=c-0-c=0 .
\]
On the other hand, from \eqref{eq:paraczo} and Lemma~\ref{lem:bmovalues}, we
deduce that
\[
 \|T^0\|_{2\to2}+C_{K(T^0)}
 \lesssim\|T\|_{2\to2}+C_K+\|b\|_{\operatorname{BMO}_2}
          +\|c\|_{\operatorname{BMO}_2}
 \lesssim_\alpha \|T\|_{2\to2}+C_K .
\]
Let \(C_\alpha\) be the implicit constant in this estimate, that is,
\(\|T^0\|_{2\to2}+C_{K(T^0)}\le C_\alpha(\|T\|_{2\to2}+C_K)\). Applying
Theorem~\ref{thm:representation} to \(T^0\), we obtain normalized causal
shifts \(\{S_\omega^{0,ij}\}_{i,j\in\mathbb N}\) such that, for any
\(f,g\in L^2(\mathbb R)\),
\[
 \langle T^0f,g\rangle
 =C_{\rho,\alpha,\delta}\bigl(\|T^0\|_{2\to2}+C_{K(T^0)}\bigr)
 \mathbb E_\omega\sum_{i,j\ge1}2^{-\delta\max\{i,j\}}
           \langle S_\omega^{0,ij}f,g\rangle .
\]
Let
\[
 \theta:=\frac{\|T^0\|_{2\to2}+C_{K(T^0)}}{C_\alpha(\|T\|_{2\to2}+C_K)}\in[0,1]
 \qquad\text{and}\qquad
 S_\omega^{ij}:=\theta S_\omega^{0,ij} ,
\]
where we let \(\theta:=0\) if \(\|T\|_{2\to2}+C_K=0\).
Since \(\theta\le1\), each \(S_\omega^{ij}\) is again of the form
\eqref{eq:shift}, and
\[
 T^0=C_{\alpha,\delta}\bigl(\|T\|_{2\to2}+C_K\bigr)
 \mathbb E_\omega\sum_{i,j\ge1}2^{-\delta\max\{i,j\}}S_\omega^{ij}
 \qquad\text{with}\qquad C_{\alpha,\delta}:=C_\alpha C_{\rho,\alpha,\delta}.
\]
By \eqref{eq:shiftnormalization}, \(\|S_\omega^{ij}\|_{2\to2}\le1\), and
hence the series converges absolutely in the \(L^2\) operator norm, since
\(\sum_{i,j\ge1}2^{-\delta\max\{i,j\}}<\infty\). By
Proposition~\ref{prop:generalpara}, for any \(f,g\in L^2(\mathbb R)\),
\[
 \langle P_b^\uparrow f,g\rangle=\mathbb E_\omega\langle2\Pi_{b,\omega}^\uparrow f,g\rangle
 \qquad\text{and}\qquad
 \langle(P_c^\downarrow)^*f,g\rangle
 =\mathbb E_\omega\langle2(\Pi_{c,\omega}^\downarrow)^*f,g\rangle .
\]
Notice that \(T=T^0+P_b^\uparrow+(P_c^\downarrow)^*\). From this, the
above representation of \(T^0\), the last two identities, and the linearity
of \(\mathbb E_\omega\), we obtain \eqref{eq:fullrepresentation}. This
completes the proof of Theorem~\ref{thm:fullrepresentation}.
\end{proof}

Next, we show that Theorem~\ref{thm:fullrepresentation} gives a
second proof of \eqref{eq:intromixedbound} for H\"older kernels. By
\eqref{eq:fullrepresentation}, it suffices to bound the norms on \(L^p(w)\)
of \(S_\omega^{ij}\), \(\Pi_{b,\omega}^\uparrow\), and
\((\Pi_{c,\omega}^\downarrow)^*\), uniformly in \(\omega\). For the shifts, we
apply Theorem~\ref{thm:mixeddyadicp} to the finite partial sums of
\(S_\omega^{ij}\). Since these partial sums converge strongly in
\(L^2(\mathbb R)\), the resulting bounds also hold for the scalar pairings
\(\langle S_\omega^{ij}f,g\rangle\) with bounded compactly supported \(f\) and
\(g\). For \(\Pi_{b,\omega}^\uparrow\), we use \eqref{eq:parabound}. The reflected
adjoint of \((\Pi_{c,\omega}^\downarrow)^*\) is
\(f\mapsto(\Pi_{c,\omega}^\downarrow f_{\mathrm{ref}})_{\mathrm{ref}}\),
which is the causal paraproduct in \eqref{eq:causalpara} with the symbol
\(c_{\mathrm{ref}}\) on the dyadic system \(-\mathcal D^\omega\). Hence, by
\eqref{eq:refpairing}, \eqref{eq:parabound} with \((p,w)\) replaced by
\((p',\sigma_{\mathrm{ref}})\), and \eqref{eq:refconstants}, the norm of
\((\Pi_{c,\omega}^\downarrow)^*\) on \(L^p(w)\) is at most a constant
multiple of \(\|c\|_{\operatorname{BMO}_2}X\), where \(X\) is as in
\eqref{eq:Xfactors}. Taking \(\delta:=\alpha/2\) in
\eqref{eq:fullrepresentation} and using Lemma~\ref{lem:bmovalues}, we obtain
\[
 \|T\|_{L^p(w)\to L^p(w)}
 \lesssim_{p,\alpha}(\|T\|_{2\to2}+C_K)X
 \left(1+\sum_{n\ge1}(2n-1)(1+2n)^{\kappa_p}2^{-\alpha n/2}\right),
\]
where the convergence of the series permits the averaging of the pairings
and the application of the weighted duality.

\section{Proof of Theorem~\ref{thm:sharpap}: Lower Bounds}\label{sec:sharpness}

This section is devoted to proving the lower bounds in
Theorem~\ref{thm:sharpap} and the characterization of the admissible
exponents in Corollary~\ref{cor:mixedpowers}. Recall that the sharp pure
exponents for the Hilbert transform and the one-sided martingale transforms
were obtained in \cite{PetermichlHilbert,CHL}; see also
\cite{LuquePerezRela} for the lower bounds from the endpoint norm growth.
In this section, using two power weights and a step weight, we establish
three independent lower bounds for the same convolution operator. At the end
of this section, we explain in detail why Theorem~\ref{thm:sharpap} answers
the conjectures in \cite{CHL,HNVWIII}.

We begin with the distributions $x_+^{\zeta-1}/\Gamma(\zeta)$ (see
\cite[Chapter~I, Section~3.2]{GelfandShilov}). For real orders, these
distributions give the one-sided fractional integrals (see, for example,
\cite{AndersenSawyer,RV}), and the imaginary orders were studied in
\cite{Kober,Love,Hughes}. Smoothing these kernels at a fixed positive
distance, we obtain a Lipschitz kernel that vanishes near zero. Fix
$\tau\in{\mathbb{R}}\setminus\{0\}$, and let the tempered distribution
$k_\tau$ and the convolution operator $T_\tau$ be defined by setting
\[
 k_\tau:=\frac{d}{dx}\left(\frac{x_+^{i\tau}}{\Gamma(1+i\tau)}\right)
 \qquad\text{and}\qquad T_\tau f:=k_\tau*f,
\]
where $x_+^{i\tau}:={\mathbf{1}}_{(0,\infty)}(x)e^{i\tau\log x}$ and the
derivative is taken in the sense of distributions. Then, away from the
diagonal, the kernel of $T_\tau$ is
\[
 K_\tau(x,y)=\frac{{\mathbf{1}}_{\{x>y\}}(x-y)^{i\tau-1}}{\Gamma(i\tau)}.
\]
In what follows, we use the multiplier of $T_\tau$ to control its $L^2$
norm, and the beta integral to obtain an explicit test function for the
first power weight.

\begin{lemma}\label{lem:imaginarypower}
Let $\tau\in\mathbb R\setminus\{0\}$. Then $T_\tau$ is an upward
Calder\'on--Zygmund operator whose kernel satisfies \eqref{eq:size} and
\eqref{eq:smooth} with $\alpha=1$, where $\|T_\tau\|_{2\to2}$ and $C_K$
depend only on $\tau$.
Moreover, for any $\varepsilon\in(0,1/2)$, let
$f_\varepsilon(x):=x^{\varepsilon-1}{\mathbf{1}}_{(0,1)}(x)$. Then the
distributional action of $T_\tau$ on $f_\varepsilon$ on $(0,1)$ is
\begin{equation}\label{eq:sharpaction}
 T_\tau f_\varepsilon(x)
 =\frac{\Gamma(\varepsilon)}{\Gamma(\varepsilon+i\tau)}
   x^{\varepsilon+i\tau-1},
\end{equation}
and, for the bounded functions
$f_{\varepsilon,\delta}:=f_\varepsilon{\mathbf{1}}_{(\delta,1)}$ with
$\delta\in(0,1)$, the functions $T_\tau f_{\varepsilon,\delta}$ converge to
the right-hand side of \eqref{eq:sharpaction} in $L^\infty([a,b])$ for every
$[a,b]\subset(0,1)$ as $\delta\downarrow0$.
\end{lemma}

\begin{proof}
For any $r\in(0,\infty)$, we have $|r^{i\tau-1}|=r^{-1}$ and
$|(r^{i\tau-1})'|=|i\tau-1|r^{-2}$. Since $|h|\le|x-y|/2$ preserves the sign of
$x-y$, the mean value theorem gives
\[
 |K_\tau(x,y)|\le\frac{1}{|\Gamma(i\tau)||x-y|}
 \qquad\text{and}\qquad
 |K_\tau(x+h,y)-K_\tau(x,y)|\le\frac{4|i\tau-1|}{|\Gamma(i\tau)|}\frac{|h|}{|x-y|^2},
\]
and, since $K_\tau(x,y)$ depends only on $x-y$, the same bound holds for
$|K_\tau(x,y+h)-K_\tau(x,y)|$. We use the Fourier
transform $\widehat f(\xi):=\int f(x)e^{-ix\xi}\,dx$. By the Fourier transform
of the one-sided power distribution \cite[Chapter~II, Section~2.3]{GelfandShilov},
we find that
\[
 \widehat{k_\tau}(\xi)=m_\tau(\xi):=(i\xi+0)^{-i\tau}
   =e^{(\pi\tau/2)\operatorname{sgn}\xi}|\xi|^{-i\tau}
   \quad(\xi\ne0),
\]
where \((i\xi+0)^{-i\tau}:=\lim_{\eta\downarrow0}(\eta+i\xi)^{-i\tau}\) uses
the principal branch. Notice that, for any $\eta>0$ and $\xi\in\mathbb R$,
\[
 |(\eta+i\xi)^{-i\tau}|=e^{\tau\arg(\eta+i\xi)}\le e^{\pi|\tau|/2} .
\]
Hence, by the dominated convergence theorem, the limit defining $m_\tau$ also
holds in $\mathcal S'$. From this and Plancherel's theorem, we deduce that
$\|T_\tau\|_{2\to2}=\|m_\tau\|_{L^\infty}=e^{\pi|\tau|/2}$. On the other
hand, let $x\in(0,1)$. Changing the variables $y=xs$ and using the beta
integral
\[
 \int_0^1(1-s)^{i\tau}s^{\varepsilon-1}\,ds
 =\frac{\Gamma(1+i\tau)\Gamma(\varepsilon)}{\Gamma(1+\varepsilon+i\tau)},
\]
we obtain
\[
 \frac{1}{\Gamma(1+i\tau)}\int_0^x (x-y)^{i\tau}y^{\varepsilon-1}\,dy
 =\frac{\Gamma(\varepsilon)}{\Gamma(1+\varepsilon+i\tau)}x^{\varepsilon+i\tau}.
\]
The left-hand side equals
$\bigl(x_+^{i\tau}/\Gamma(1+i\tau)\bigr)*f_\varepsilon(x)$. Since $k_\tau$
is the distributional derivative of $x_+^{i\tau}/\Gamma(1+i\tau)$ and
$\Gamma(1+\varepsilon+i\tau)=(\varepsilon+i\tau)\Gamma(\varepsilon+i\tau)$,
differentiating both sides in the sense of distributions on $(0,1)$ gives
\eqref{eq:sharpaction}. Moreover, since $f_{\varepsilon,\delta}$ is bounded
and compactly supported, the Fourier transform of
$k_\tau*f_{\varepsilon,\delta}$ is $m_\tau\widehat{f_{\varepsilon,\delta}}$,
and hence $k_\tau*f_{\varepsilon,\delta}$ coincides with the $L^2$ function
$T_\tau f_{\varepsilon,\delta}$.
For any $0<a<b<1$ and $\delta<a/2$, the difference is given by the kernel
integral, since $(0,\delta)$ has positive distance from $[a,b]$, that is, for almost every $x\in[a,b]$,
\[
 T_\tau f_\varepsilon(x)-T_\tau f_{\varepsilon,\delta}(x)
 =\int_0^\delta K_\tau(x,y)y^{\varepsilon-1}\,dy
 \qquad\text{with}\qquad |K_\tau(x,y)|\le\frac{2}{a|\Gamma(i\tau)|}
 \quad(y\in(0,\delta)),
\]
and hence
\[
 \operatorname*{ess\,sup}_{a\le x\le b}
       |T_\tau f_\varepsilon(x)-T_\tau f_{\varepsilon,\delta}(x)|
 \le\frac{2}{a|\Gamma(i\tau)|}\int_0^\delta y^{\varepsilon-1}\,dy
 =\frac{2\delta^\varepsilon}{a\varepsilon|\Gamma(i\tau)|}.
\]
This completes the proof of Lemma~\ref{lem:imaginarypower}.
\end{proof}

Fix a real nonnegative function $\phi\in C_c^\infty((1,2))$ with
$\int\phi=1$. Let $k_{\tau,\phi}:=k_\tau*\phi$ and $S_\tau f:=k_{\tau,\phi}*f$.
Then
\[
 k_{\tau,\phi}=\frac{x_+^{i\tau}}{\Gamma(1+i\tau)}*\phi',\qquad
 k_{\tau,\phi}'=\frac{x_+^{i\tau}}{\Gamma(1+i\tau)}*\phi'',\qquad\text{and}\qquad
 \operatorname{supp}k_{\tau,\phi}\subset[1,\infty).
\]
Both these functions are bounded. Moreover, for any $r\in[4,\infty)$,
$k_{\tau,\phi}(r)=\int_1^2K_\tau(r,y)\phi(y)\,dy$ with $r-y\ge r/2$, and hence
\[
 |k_{\tau,\phi}(r)|\le\frac{2}{|\Gamma(i\tau)|}r^{-1}
 \qquad\text{and}\qquad
 |k_{\tau,\phi}'(r)|\le\frac{4|i\tau-1|}{|\Gamma(i\tau)|}r^{-2}.
\]
Thus, $k_{\tau,\phi}(x-y)$ is an upward Lipschitz kernel and
$S_\tau=T_\tau(\phi*\cdot)$ is bounded on $L^2$.

We next show that the dilation transfers the lower bounds to $S_\tau$. For
any $R\in(0,\infty)$, let $D_R f(x):=f(x/R)$.
Since the multiplier satisfies $m_\tau(\xi/R)=R^{i\tau}m_\tau(\xi)$, it
follows that
\[
 R^{-i\tau}D_R^{-1}S_\tau D_R f=T_\tau\bigl(R\phi(R\,\cdot)*f\bigr)
 \longrightarrow T_\tau f\quad\text{in }L^2\quad\text{as }R\to\infty.
\]
Let $v(x):=|x|^\beta$ belong to $A_p^\uparrow$. Then
$\|D_R f\|_{L^p(v)}=R^{(1+\beta)/p}\|f\|_{L^p(v)}$, which further implies that
\[
 \| R^{-i\tau}D_R^{-1}S_\tau D_R\|_{L^p(v)\to L^p(v)}
 =\|S_\tau\|_{L^p(v)\to L^p(v)}.
\]
We apply this bound to bounded compactly supported $f$. By
\eqref{eq:intromixedbound}, the weighted and the $L^2$ actions of
\(S_\tau\) and \(T_\tau\) agree. Using this, Fatou's lemma along a
subsequence of the $L^2$ limit, and the density, we conclude that
\begin{equation}\label{eq:sharpnessdilation}
 \|T_\tau\|_{L^p(v)\to L^p(v)}\le\|S_\tau\|_{L^p(v)\to L^p(v)}.
\end{equation}

The test functions for the power weights are inspired by the classical
sharpness examples of Buckley \cite{Buckley} and the tests for the Hilbert
transform in \cite[Section~4]{DGPP}. More precisely, each power weight makes
one Fujii--Wilson constant large, while the step weight isolates the factor
$[w]_{A_p^\uparrow}$.

\begin{proposition}\label{prop:apsharpness}
Let $\tau\in\mathbb R\setminus\{0\}$ and $p\in(1,\infty)$. For any
$\varepsilon\in(0,1/2)$ and $\lambda\in(1,\infty)$, let
\begin{gather*}
 w_\varepsilon^+(x):=|x|^{(p-1)(1-\varepsilon)},\qquad
 w_\varepsilon^-(x):=|x|^{-1+\varepsilon},\qquad\text{and}\qquad
 w_\lambda:=\mathbf1_{(-\infty,0)}+\lambda\mathbf1_{(0,\infty)}.
\end{gather*}
For each weight $w$, let $\sigma:=w^{-1/(p-1)}$. Then the following three
assertions hold, where the implicit positive constants are independent of
$\varepsilon$ and $\lambda$.
\begin{enumerate}[(i)]
\item If $w=w_\varepsilon^+$, then
$[w]_{A_p^\uparrow}\simeq_p\varepsilon^{-(p-1)}$,
$B_\sigma\simeq_p\varepsilon^{-1}$, $B_w\simeq_p1$, and
$\|S_\tau\|_{L^p(w)\to L^p(w)}\gtrsim_\tau\varepsilon^{-1}$.
\item If $w=w_\varepsilon^-$, then
$[w]_{A_p^\uparrow}\simeq_p\varepsilon^{-1}$, $B_\sigma\simeq_p1$,
$B_w\simeq_p\varepsilon^{-1}$, and
$\|S_\tau\|_{L^p(w)\to L^p(w)}\gtrsim_\tau\varepsilon^{-1}$.
\item If $w=w_\lambda$, then
$[w]_{A_p^\uparrow}=\lambda$, $B_\sigma+B_w\lesssim_p1+\log\lambda$, and
$\|S_\tau\|_{L^p(w)\to L^p(w)}\gtrsim_{p,\tau}\lambda^{1/p}$.
\end{enumerate}
\end{proposition}

\begin{proof}
We first consider $w:=w_\varepsilon^+$. Let $\beta:=(p-1)(1-\varepsilon)$ and
note that $\sigma=w_\varepsilon^-$. Testing on $(0,2)$ gives
$[w]_{A_p^\uparrow}\ge\langle w\rangle_{(1,2)}\langle\sigma\rangle_{(0,1)}^{p-1}
\ge\varepsilon^{-(p-1)}$. For any interval $I$ with $|I|=\ell$ and
$\operatorname{dist}(I,0)\ge\ell$, we have $\sup_I|x|\le2\inf_I|x|$, and hence
$\langle w\rangle_I\langle\sigma\rangle_I^{p-1}\le(\sup_I|x|/\inf_I|x|)^\beta\le2^{p-1}$. If
$\operatorname{dist}(I,0)<\ell$, then $I\subset(-2\ell,2\ell)$ and
\[
 \langle w\rangle_I\langle\sigma\rangle_I^{p-1}
 \le (2\ell)^\beta
     \left(\frac{2(2\ell)^\varepsilon}{\varepsilon\ell}\right)^{p-1}
 \lesssim_p\varepsilon^{-(p-1)}.
\]
Since $\langle w\rangle_{I^+}\langle\sigma\rangle_{I^-}^{p-1}\le
2^p\langle w\rangle_I\langle\sigma\rangle_I^{p-1}$ for any $I$, it follows that
\begin{equation}\label{eq:appowercharacteristic}
 [w_\varepsilon^+]_{A_p^\uparrow}\simeq_p\varepsilon^{-(p-1)}.
\end{equation}
For any $v(x):=|x|^\gamma$ with $\gamma\in[0,p-1]$ and for any interval $I$,
since $|x|\ge\frac12\sup_{y\in I}|y|$ on a subset of $I$ of
measure at least $|I|/4$, we find that
\[
 \int_I M^\pm(v\mathbf1_I)\,dx\le |I|\Bigl(\sup_{y\in I}|y|\Bigr)^\gamma\le2^{\gamma+2}v(I).
\]
In the other direction,
$M^-(\sigma\mathbf1_{(0,1)})(x)\ge\varepsilon^{-1}\sigma(x)$ for any
$x\in(0,1)$. From these and \eqref{eq:FWcharacteristics}, we deduce that
$B_w\simeq_p1$ and $B_\sigma\simeq_p\varepsilon^{-1}$.

For the norm, we apply Lemma~\ref{lem:imaginarypower} and Fatou's lemma to
the bounded truncations $f_{\varepsilon,\delta}$. Since
$\|f_\varepsilon\|_{L^p(w)}^p=1/\varepsilon$, it follows from
\eqref{eq:sharpnessdilation} that
\[
 \|S_\tau\|_{L^p(w)\to L^p(w)}\ge
 \|T_\tau\|_{L^p(w)\to L^p(w)}\ge
 \frac{\|\mathbf1_{(0,1)}T_\tau f_\varepsilon\|_{L^p(w)}}{\|f_\varepsilon\|_{L^p(w)}}
 =\left|\frac{\Gamma(\varepsilon)}{\Gamma(\varepsilon+i\tau)}\right|
 \simeq_\tau\varepsilon^{-1}.
\]

Next, we consider $w:=w_\varepsilon^-$. Let $q:=p'$. Then
\[
 \sigma(x)=|x|^{(q-1)(1-\varepsilon)}
 \qquad\text{and}\qquad
 \sigma^{-1/(q-1)}=w ,
\]
that is, $\sigma$ is the weight $w_\varepsilon^+$ with $p$ replaced by $q$.
Notice that $-(I^+)=(-I)^-$ and $-(I^-)=(-I)^+$ for any interval $I$. Since
$w$ and $\sigma$ are even and $(q-1)(p-1)=1$, we have
\[
 \langle w\rangle_{I^+}\langle\sigma\rangle_{I^-}^{p-1}
 =\Bigl(\langle\sigma\rangle_{(-I)^+}\langle w\rangle_{(-I)^-}^{q-1}\Bigr)^{p-1} .
\]
Taking the supremum over all $I$ and applying \eqref{eq:appowercharacteristic}
with $p$ replaced by $q$, we obtain
\[
 [w]_{A_p^\uparrow}=[\sigma]_{A_q^\uparrow}^{p-1}
 \simeq_p\varepsilon^{-(q-1)(p-1)}=\varepsilon^{-1} .
\]
Similarly, since $M^-(v_{\mathrm{ref}})=(M^+v)_{\mathrm{ref}}$ for any $v$,
and $w$ and $\sigma$ are even, we have
\[
 B_w=\sup_I\frac{\int_I M^-(w\mathbf1_I)\,dx}{w(I)}
 \qquad\text{and}\qquad
 B_\sigma=\sup_I\frac{\int_I M^+(\sigma\mathbf1_I)\,dx}{\sigma(I)} .
\]
Hence, by the above argument for $w_\varepsilon^+$ with $p$ replaced by $q$,
we find that $B_w\simeq_p\varepsilon^{-1}$ and $B_\sigma\simeq_p1$.

On the other hand, the multiplier of $T_\tau^{\mathrm{ref}}$ is
\[
 \overline{m_\tau(-\xi)}
 =e^{-(\pi\tau/2)\operatorname{sgn}\xi}|\xi|^{i\tau}
 =m_{-\tau}(\xi),
\]
and hence $T_\tau^{\mathrm{ref}}=T_{-\tau}$. From this, \eqref{eq:refpairing}
with $(u,v):=(\sigma,w)$, and $\sigma_{\mathrm{ref}}=\sigma$ and
$w_{\mathrm{ref}}=w$, we deduce that
\[
 \|T_\tau\|_{L^p(w)\to L^p(w)}
 =\|T_\tau(\sigma\,\cdot)\|_{L^p(\sigma)\to L^p(w)}
 =\|T_{-\tau}(w\,\cdot)\|_{L^q(w)\to L^q(\sigma)}
 =\|T_{-\tau}\|_{L^q(\sigma)\to L^q(\sigma)} ,
\]
where the pairings with bounded compactly supported functions extend to the
weighted spaces by the density and \eqref{eq:intromixedbound}. Applying the
above estimate for $w_\varepsilon^+$ with $(p,\tau)$ replaced by $(q,-\tau)$,
we conclude that
\[
 \|S_\tau\|_{L^p(w)\to L^p(w)}
 \ge\|T_\tau\|_{L^p(w)\to L^p(w)}
 =\|T_{-\tau}\|_{L^q(\sigma)\to L^q(\sigma)}
 \gtrsim_\tau\varepsilon^{-1}.
\]

Finally, we consider $w:=w_\lambda$. Notice that $w_\lambda\le\lambda$
and $w_\lambda^{-1/(p-1)}\le1$, and hence, for any interval $I$,
\[
 \langle w_\lambda\rangle_{I^+}\langle w_\lambda^{-1/(p-1)}\rangle_{I^-}^{p-1}
 \le\lambda .
\]
On the other hand, if $I$ is centered at zero, then $I^+\subset(0,\infty)$
and $I^-\subset(-\infty,0)$, and hence equality holds in the last estimate.
Thus, $[w_\lambda]_{A_p^\uparrow}=\lambda$. Since \(M^\pm\le M\), the classical
logarithmic bound for two-valued weights \cite[Lemma~8.1]{HP} applies to
\(w_\lambda\) and to \(\lambda^{1/(p-1)}w_\lambda^{-1/(p-1)}\); if the ratio
of the two values of such a weight \(v\) is less than \(3\), then
\(M^\pm(v\mathbf1_I)\le3v\) on \(I\) for any interval \(I\), and hence its
Fujii--Wilson constant is at most \(3\).
By homogeneity, we obtain
\[
 B_w+B_\sigma\lesssim_p 1+\log\lambda .
\]
For any $r\in(2,\infty)$, we have
\[
 r^{1-i\tau}k_{\tau,\phi}(r)
 =\frac{1}{\Gamma(i\tau)}\int_1^2(1-y/r)^{i\tau-1}\phi(y)\,dy
 \longrightarrow \frac{1}{\Gamma(i\tau)}\quad\text{as }r\to\infty.
\]
Choose $r_0\in(2,\infty)$ with $k_{\tau,\phi}(r_0)\ne0$, and take fixed
intervals $U\subset(-\infty,0)$ and $V\subset(0,\infty)$ centered at
$-r_0/2$ and $r_0/2$, respectively, small enough that
$|k_{\tau,\phi}(x-y)-k_{\tau,\phi}(r_0)|\le|k_{\tau,\phi}(r_0)|/2$ for any
$x\in V$ and $y\in U$. Then $|S_\tau\mathbf1_U(x)|\ge\tfrac12|k_{\tau,\phi}(r_0)||U|$
for any $x\in V$, and hence, since $w_\lambda=1$ on $U$ and $w_\lambda=\lambda$ on $V$,
\[
 \frac{\|\mathbf1_V S_\tau\mathbf1_U\|_{L^p(w_\lambda)}}
      {\|\mathbf1_U\|_{L^p(w_\lambda)}}
 \ge\frac{\frac12|k_{\tau,\phi}(r_0)||U|(\lambda|V|)^{1/p}}{|U|^{1/p}}
 \gtrsim_{p,\tau}\lambda^{1/p}.
\]
This completes the proof of Proposition~\ref{prop:apsharpness}.
\end{proof}

The three families in Proposition~\ref{prop:apsharpness} characterize the
admissible exponents, which is the content of the following corollary. In
particular, the case $b=c=0$ gives the optimal pure $A_p^\uparrow$ exponent.

\begin{corollary}\label{cor:mixedpowers}
Let $p\in(1,\infty)$ and $a,b,c\in[0,\infty)$, and let
$A:=[w]_{A_p^\uparrow}$. Then the following assertions are equivalent:
\begin{enumerate}[(i)]
\item for any Dini modulus \(\varpi\), there exists a positive constant
\(C_{p,\varpi,a,b,c}\) such that, for any upward Calder\'on--Zygmund
operator \(T\) satisfying \eqref{eq:dinismooth} with this modulus and any
\(w\in A_p^\uparrow\),
\begin{equation}\label{eq:mixedpowers}
 \|T\|_{L^p(w)\to L^p(w)}
 \le C_{p,\varpi,a,b,c}(\|T\|_{2\to2}+C_K)
             A^a(B_\sigma^b+B_w^c) ;
\end{equation}
\item the exponents \(a\), \(b\), and \(c\) satisfy
\begin{equation}\label{eq:mixedpowersregion}
 a\ge\frac1p,\qquad (p-1)a+b\ge1,\qquad\text{and}\qquad a+c\ge1.
\end{equation}
\end{enumerate}
\end{corollary}

\begin{proof}
We first prove that (i) implies (ii). Take \(\varpi(t):=t\) and the fixed operator
\(S_\tau\) with its Lipschitz kernel. By Proposition~\ref{prop:apsharpness}(i)--(iii),
\eqref{eq:mixedpowers} implies that
\begin{align*}
 \varepsilon^{-1}&\lesssim\varepsilon^{-((p-1)a+b)}
                     &&(w_\varepsilon^+),\\
 \varepsilon^{-1}&\lesssim\varepsilon^{-(a+c)}
                     &&(w_\varepsilon^-),\\
 \lambda^{1/p}&\lesssim\lambda^a(1+\log\lambda)^{\max\{b,c\}}
                     &&(w_\lambda),
\end{align*}
where the implicit positive constants are fixed as $\varepsilon\downarrow0$
and $\lambda\uparrow\infty$. This gives \eqref{eq:mixedpowersregion}.

We next prove that (ii) implies (i). Observe that
\eqref{eq:mixedpowersregion} is equivalent to
\[
 a\ge\max\left\{\frac1p,\frac{1-b}{p-1},1-c\right\}.
\]
By \eqref{eq:FWcharacteristics} and the fact that $A,B_\sigma,B_w\ge1$, we
have $B_\sigma^{1/p-b}\le\max\{1,(eA^{1/(p-1)})^{1/p-b}\}$ and
$B_w^{1/p'-c}\le\max\{1,(eA)^{1/p'-c}\}$. Since
$\frac1p+\frac{1/p-b}{p-1}=\frac{1-b}{p-1}$ and $\frac1p+\frac1{p'}-c=1-c$, we find
that
\begin{align*}
 \frac{A^{1/p}B_\sigma^{1/p}}{A^a B_\sigma^b}
 &\lesssim_{p,b} A^{\max\{1/p,(1-b)/(p-1)\}-a}\le1,\\
 \frac{A^{1/p}B_w^{1/p'}}{A^a B_w^c}
 &\lesssim_{p,c} A^{\max\{1/p,1-c\}-a}\le1.
\end{align*}
Applying \eqref{eq:intromixedbound}, we then obtain \eqref{eq:mixedpowers}.
This completes the proof of Corollary~\ref{cor:mixedpowers}.
\end{proof}

Combining the upper bounds in Subsection~\ref{sec:dinioperatorlimit} with
Proposition~\ref{prop:apsharpness}, we complete the proof of
Theorem~\ref{thm:sharpap}. We now compare our estimates with the
formulations of the conjectures in \cite{CHL} and \cite{HNVWIII}.

\begin{remark}\label{rem:CHL}
We first compare our notation with that in \cite{CHL}. There, the
definition of $[w]_{A_p^+}$ places $w$ on $I^-$ and $\sigma$ on $I^+$,
since the martingale transforms in \cite{CHL} act from right to left, and
the one-sided maximal operators average over one half of an interval $I$
at the points of the other half. With $w_{\mathrm{ref}}$ and $\sigma_{\mathrm{ref}}$ as in
Subsection~\ref{sec:defdyadic}, we have
\[
 [w]_{A_p^\uparrow}=[w_{\mathrm{ref}}]_{A_p^+},
 \qquad B_\sigma\simeq[\sigma_{\mathrm{ref}}]_{A_\infty^-},
 \qquad\text{and}\qquad B_w\simeq[w_{\mathrm{ref}}]_{A_\infty^+}.
\]
Indeed, the identity follows from the definitions. For the two
equivalences, if $x\in I^+$, then $I^-\subset(x-2|I^-|,x)$, and hence
$\langle|f|\rangle_{I^-}\le 2M^-f(x)$; conversely, for any
$h\in(0,\infty)$, the interval $(x-h,x)$ is the left half of $(x-h,x+h)$.
Thus, the one-sided maximal operators in \cite{CHL} and those in
\eqref{eq:onesidedmax} are comparable with constant $2$, and so are the
corresponding $A_\infty$ constants.

We next compare the estimates. Conjecture~5.1 in \cite[p.~244]{CHL}
displays the two comparisons
\[
 \|T\|_{L^p(w)\to L^p(w)}
 \lesssim [w]_{A_p^+}
 \max\bigl\{[\sigma]_{A_\infty^-}^{1/p},[w]_{A_\infty^+}^{1/p'}\bigr\}
 \lesssim [w]_{A_p}^{\max\{1,1/(p-1)\}}
\]
for one-sided Calder\'on--Zygmund operators with $K(x,y)=0$ for any
$x<y$. By the above comparison of the notation, the reflection
$x\mapsto-x$, and the fact that
$\max\{a,b\}\le a+b\le2\max\{a,b\}$ for any $a,b\in[0,\infty)$, the
estimate \eqref{eq:intromixedbound} gives the first comparison for the
kernels with $K(x,y)=0$ for any $x>y$, with the exponent of
$[w]_{A_p^+}$ improved from $1$ to $1/p$.

The matching of the directions is necessary for the first comparison.
Indeed, for any
$\lambda\in(0,\infty)$, let $w_\lambda(x):=e^{\lambda x}$. By
monotonicity, we find that $[w_\lambda]_{A_p^+}=1$ and that
$[w_\lambda]_{A_\infty^+}$ and $[w_\lambda^{-1/(p-1)}]_{A_\infty^-}$ are
bounded uniformly in $\lambda$. For any nonzero nonnegative
$\phi\in C_c^\infty((1,2))$, multiplication by $w_\lambda^{1/p}$ conjugates
the convolution operator $f\mapsto\phi*f$ to the convolution with
$e^{\lambda t/p}\phi(t)$. Young's inequality and testing on long intervals
show that the norm of $f\mapsto\phi*f$ on $L^p(w_\lambda)$ equals
\[
 \int e^{\lambda t/p}\phi(t)\,dt\to\infty
 \qquad\text{as }\lambda\to\infty.
\]
Since the kernel $\phi(x-y)$ of this operator vanishes for any $x<y$, the first
comparison fails under the printed kernel condition.

The second comparison fails in general. Indeed, take $p=2$ and the even weight
$w_\varepsilon(x):=|x|^{1-\varepsilon}$ with $\varepsilon\in(0,1/2)$. The
estimates in the proof of Proposition~\ref{prop:apsharpness}(i) give
\[
 [w_\varepsilon]_{A_2^+}\gtrsim\varepsilon^{-1},
 \qquad [w_\varepsilon^{-1}]_{A_\infty^-}\gtrsim\varepsilon^{-1},
 \qquad\text{and}\qquad
 \max\bigl\{[w_\varepsilon]_{A_2},
            [w_\varepsilon]_{A_2^\uparrow}\bigr\}\lesssim\varepsilon^{-1}.
\]
Thus, at $p=2$, the middle term of the two comparisons is
$\gtrsim\varepsilon^{-1}\cdot\varepsilon^{-1/2}=\varepsilon^{-3/2}$, while the
right-hand side is $\lesssim\varepsilon^{-1}$ with either $A_2$ constant;
their ratio diverges at least as fast as $\varepsilon^{-1/2}$.
\end{remark}

\begin{remark}\label{rem:HNVW}
The weight constant in \cite[Conjecture~11.4.1]{HNVWIII} is
equivalent to ours. Indeed,
\[
 2^{-p}[w]_{A_p^\uparrow}
 \le\sup_{a<b<c}\frac{w((b,c))\,\sigma((a,b))^{p-1}}{(c-a)^p}
 \le [w]_{A_p^\uparrow},
\]
where the first inequality follows from using equal halves and the second
one from enlarging the shorter interval to match the longer one. Thus,
\eqref{eq:introapbound} proves the scalar estimate in
\cite[Conjecture~11.4.1]{HNVWIII}.
\end{remark}

\bigskip

\noindent\textbf{Data availability}\quad
There are no data associated with this manuscript.

\medskip

\noindent\textbf{Conflict of interest}\quad
All authors declare that there are no competing interests.

\medskip

\noindent\textbf{Acknowledgements}\quad
The authors are grateful to Professor Andrei K. Lerner for his kind and
helpful correspondence. The main mathematical ideas and approaches in
this article originated from the authors. Generative AI tools were used
as supplementary aids during the exploratory and manuscript-preparation
stages, particularly in refining the presentation and examining
technical details. All mathematical arguments and proofs in the final
manuscript were independently verified and finalized by the authors,
who take full responsibility for their correctness.

\bigskip

\noindent Lian Wu and Guangheng Xie

\medskip

\noindent School of Mathematics and Statistics, HNP-LAMA, Central South
University, Changsha 410083, The People's Republic of China

\smallskip

\noindent{\it E-mails:} \texttt{wulian@csu.edu.cn} (L. Wu)

\noindent\phantom{{\it E-mails:} }\texttt{xieguangheng@csu.edu.cn} (G. Xie)


\begin{thebibliography}{99}
\bibitem{AFM}
H. Aimar, L. Forzani and F. J. Mart\'in-Reyes,
On weighted inequalities for singular integrals,
Proc. Amer. Math. Soc. 125 (1997), 2057--2064.

\bibitem{AndersenSawyer}
K. F. Andersen and E. T. Sawyer,
Weighted norm inequalities for the Riemann--Liouville and Weyl fractional
integral operators,
Trans. Amer. Math. Soc. 308 (1988), 547--558.

\bibitem{Buckley}
S. M. Buckley,
Estimates for operator norms on weighted spaces and reverse Jensen
inequalities,
Trans. Amer. Math. Soc. 340 (1993), 253--272.

\bibitem{Burkholder}
D. L. Burkholder,
Martingale transforms,
Ann. Math. Statist. 37 (1966), 1494--1504.

\bibitem{CalderonInterp}
A. P. Calder\'on,
Intermediate spaces and interpolation, the complex method,
Studia Math. 24 (1964), 113--190.

\bibitem{CLM}
M. J. Carro, M. Lorente and F. J. Mart\'in-Reyes,
A counting problem in ergodic theory and extrapolation for one-sided
weights,
J. Anal. Math. 134 (2018), 237--254.

\bibitem{CHL}
W. Chen, R. Han and M. T. Lacey,
Weighted estimates for one-sided martingale transforms,
Proc. Amer. Math. Soc. 148 (2020), 235--245.

\bibitem{CK}
R. Chill and S. Kr\'ol,
Weighted inequalities for singular integral operators on the half-line,
Studia Math. 243 (2018), 171--206.

\bibitem{CoifmanFefferman}
R. R. Coifman and C. Fefferman,
Weighted norm inequalities for maximal functions and singular integrals,
Studia Math. 51 (1974), 241--250.

\bibitem{DJ}
G. David and J.-L. Journ\'e,
A boundedness criterion for generalized Calder\'on--Zygmund operators,
Ann. of Math. (2) 120 (1984), 371--397.

\bibitem{DPWW}
F. Di Plinio, B. D. Wick and T. Williams,
Wavelet representation of singular integral operators,
Math. Ann. 386 (2023), 1829--1889.

\bibitem{DGPP}
O. Dragi\v{c}evi\'c, L. Grafakos, M. C. Pereyra and S. Petermichl,
Extrapolation and sharp norm estimates for classical operators on weighted
Lebesgue spaces,
Publ. Mat. 49 (2005), 73--91.

\bibitem{Fujii}
N. Fujii,
Weighted bounded mean oscillation and singular integrals,
Math. Japon. 22 (1977/78), 529--534.

\bibitem{GelfandShilov}
I. M. Gel'fand and G. E. Shilov,
Generalized Functions. Vol. 1. Properties and Operations,
translated by E. Saletan,
Academic Press, New York--London, 1964.

\bibitem{Grafakos}
L. Grafakos,
Classical Fourier Analysis, Third edition,
Graduate Texts in Mathematics 249, Springer, New York, 2014.

\bibitem{GrauHytonen}
A. Grau de la Herr\'an and T. P. Hyt\"onen,
Dyadic representation and boundedness of nonhomogeneous
Calder\'on--Zygmund operators with mild kernel regularity,
Michigan Math. J. 67 (2018), 757--786.

\bibitem{GPW}
A. W. Green, L. Petrov and B. D. Wick,
An $A_2$ theorem for one-sided Calder\'on--Zygmund operators,
arXiv:2511.23313v1, 2025.

\bibitem{HagParSa}
P. A. Hagelstein, I. Parissis and O. Saari,
Sharp inequalities for one-sided Muckenhoupt weights,
Collect. Math. 69 (2018), 151--161.

\bibitem{Hughes}
R. J. Hughes,
Hardy--Landau--Littlewood inequalities for fractional derivatives in
weighted $L^p$ spaces,
J. London Math. Soc. (2) 35 (1987), 489--498.

\bibitem{HMW}
R. A. Hunt, B. Muckenhoupt and R. L. Wheeden,
Weighted norm inequalities for the conjugate function and Hilbert
transform,
Trans. Amer. Math. Soc. 176 (1973), 227--251.

\bibitem{Hytonen}
T. P. Hyt\"onen,
The sharp weighted bound for general Calder\'on--Zygmund operators,
Ann. of Math. (2) 175 (2012), 1473--1506.

\bibitem{HL}
T. P. Hyt\"onen and M. T. Lacey,
The $A_p$--$A_\infty$ inequality for general Calder\'on--Zygmund
operators,
Indiana Univ. Math. J. 61 (2012), 2041--2052.

\bibitem{HytLappas}
T. P. Hyt\"onen and S. Lappas,
The dyadic representation theorem using smooth wavelets with compact
support,
J. Fourier Anal. Appl. 28 (2022), Paper No. 66.

\bibitem{HLYY}
T. P. Hyt\"onen, S. Liu, Da. Yang and Do. Yang,
Boundedness of Calder\'on--Zygmund operators on non-homogeneous metric
measure spaces,
Canad. J. Math. 64 (2012), 892--923.

\bibitem{HP}
T. P. Hyt\"onen and C. P\'erez,
Sharp weighted bounds involving $A_\infty$,
Anal. PDE 6 (2013), 777--818.

\bibitem{HPTV}
T. P. Hyt\"onen, C. P\'erez, S. Treil and A. Volberg,
Sharp weighted estimates for dyadic shifts and the $A_2$ conjecture,
J. Reine Angew. Math. 687 (2014), 43--86.

\bibitem{HRT}
T. P. Hyt\"onen, L. Roncal and O. Tapiola,
Quantitative weighted estimates for rough homogeneous singular integrals,
Israel J. Math. 218 (2017), 133--164; arXiv:1510.05789.

\bibitem{HytonenRosen}
T. P. Hyt\"onen and A. Ros\'en,
Causal sparse domination of Beurling maximal regularity operators,
J. Anal. Math. 150 (2023), 645--672.

\bibitem{HNVWIII}
T. Hyt\"onen, J. van Neerven, M. Veraar and L. Weis,
Analysis in Banach Spaces. Volume III. Harmonic Analysis and Spectral
Theory,
Ergebnisse der Mathematik und ihrer Grenzgebiete (3) 76, Springer, Cham,
2023.

\bibitem{HV}
T. P. Hyt\"onen and E. Vuorinen,
A two-weight inequality between $L^p(\ell^2)$ and $L^p$,
Mathematika 64 (2018), 284--302.

\bibitem{Kober}
H. Kober,
On a theorem of Schur and on fractional integrals of purely imaginary
order,
Trans. Amer. Math. Soc. 50 (1941), 160--174.

\bibitem{LaceyMixed}
M. T. Lacey,
An $A_p$--$A_\infty$ inequality for the Hilbert transform,
Houston J. Math. 38 (2012), 799--814.

\bibitem{LaceySparse}
M. T. Lacey,
An elementary proof of the $A_2$ bound,
Israel J. Math. 217 (2017), 181--195.

\bibitem{LPR}
M. T. Lacey, S. Petermichl and M. C. Reguera,
Sharp $A_2$ inequality for Haar shift operators,
Math. Ann. 348 (2010), 127--141.

\bibitem{LernerA2}
A. K. Lerner,
A simple proof of the $A_2$ conjecture,
Int. Math. Res. Not. IMRN 2013 (2013), 3159--3170.

\bibitem{LernerSparse}
A. K. Lerner,
On pointwise estimates involving sparse operators,
New York J. Math. 22 (2016), 341--349.

\bibitem{LernerOneSided}
A. K. Lerner,
The one-sided $A_2$ theorem via sparse domination,
arXiv:2612.03762v1, 2026.

\bibitem{LernerMoen}
A. K. Lerner and K. Moen,
Mixed $A_p$--$A_\infty$ estimates with one supremum,
Studia Math. 219 (2013), 247--267.

\bibitem{LMPR}
M. Lorente, J. M. Martell, C. P\'erez and M. S. Riveros,
Generalized H\"ormander conditions and weighted endpoint estimates,
Studia Math. 195 (2009), 157--192.

\bibitem{LMRT}
M. Lorente, J. M. Martell, M. S. Riveros and A. de la Torre,
Generalized H\"ormander's conditions, commutators and weights,
J. Math. Anal. Appl. 342 (2008), 1399--1425.

\bibitem{OneSidedCp}
M. Lorente, F. J. Mart\'in-Reyes and I. P. Rivera-R\'ios,
One-sided $C_p$ estimates via $M^\sharp$ function,
Proc. Roy. Soc. Edinburgh Sect. A 153 (2023), 2079--2105.

\bibitem{LMR}
M. Lorente, F. J. Mart\'in-Reyes and I. P. Rivera-R\'ios,
Some quantitative one-sided weighted estimates,
J. Math. Anal. Appl. 529 (2024), Paper No. 126943.

\bibitem{Love}
E. R. Love,
Fractional derivatives of imaginary order,
J. London Math. Soc. (2) 3 (1971), 241--259.

\bibitem{LuquePerezRela}
T. Luque, C. P\'erez and E. Rela,
Optimal exponents in weighted estimates without examples,
Math. Res. Lett. 22 (2015), 183--201.

\bibitem{MOS}
F. J. Mart\'in-Reyes, P. Ortega Salvador and A. de la Torre,
Weighted inequalities for one-sided maximal functions,
Trans. Amer. Math. Soc. 319 (1990), 517--534.

\bibitem{MPT}
F. J. Mart\'in-Reyes, L. Pick and A. de la Torre,
$A_\infty^+$ condition,
Canad. J. Math. 45 (1993), 1231--1244.

\bibitem{MRRmax}
F. J. Mart\'in-Reyes, I. P. Rivera-R\'ios and P. Rodr\'iguez-Padilla,
A Christ--Fefferman type approach to the one sided maximal operator,
arXiv:2511.02741, 2025.

\bibitem{MT}
F. J. Mart\'in-Reyes and A. de la Torre,
Sharp weighted bounds for one-sided maximal operators,
Collect. Math. 66 (2015), 161--174.

\bibitem{Muckenhoupt}
B. Muckenhoupt,
Weighted norm inequalities for the Hardy maximal function,
Trans. Amer. Math. Soc. 165 (1972), 207--226.

\bibitem{NTVnonhom}
F. Nazarov, S. Treil and A. Volberg,
The $Tb$-theorem on non-homogeneous spaces,
Acta Math. 190 (2003), 151--239.

\bibitem{NTV}
F. Nazarov, S. Treil and A. Volberg,
Two weight inequalities for individual Haar multipliers and other well
localized operators,
Math. Res. Lett. 15 (2008), 583--597.

\bibitem{ParissisRela}
I. Parissis and E. Rela,
Asymptotically sharp reverse H\"older inequalities for flat Muckenhoupt
weights,
Indiana Univ. Math. J. 67 (2018), 2363--2391.

\bibitem{PetermichlShift}
S. Petermichl,
Dyadic shifts and a logarithmic estimate for Hankel operators with matrix
symbol,
C. R. Acad. Sci. Paris S\'er. I Math. 330 (2000), 455--460.

\bibitem{PetermichlHilbert}
S. Petermichl,
The sharp bound for the Hilbert transform on weighted Lebesgue spaces in
terms of the classical $A_p$ characteristic,
Amer. J. Math. 129 (2007), 1355--1375.

\bibitem{RiverosTorre}
M. S. Riveros and A. de la Torre,
Norm inequalities relating one-sided singular integrals and the one-sided
maximal function,
J. Austral. Math. Soc. Ser. A 69 (2000), 403--414.

\bibitem{RVendpoint}
M. S. Riveros and R. E. Vidal,
Weighted inequalities related to a Muckenhoupt and Wheeden problem for
one-side singular integrals,
Math. Inequal. Appl. 18 (2015), 1087--1109.

\bibitem{RV}
M. S. Riveros and R. E. Vidal,
Sharp bounds for fractional one-sided operators,
Acta Math. Sin. (Engl. Ser.) 32 (2016), 1255--1278.

\bibitem{Rychkov}
V. S. Rychkov,
On restrictions and extensions of the Besov and Triebel--Lizorkin spaces
with respect to Lipschitz domains,
J. London Math. Soc. (2) 60 (1999), 237--257.

\bibitem{Sawyer}
E. Sawyer,
Weighted inequalities for the one-sided Hardy--Littlewood maximal
functions,
Trans. Amer. Math. Soc. 297 (1986), 53--61.

\bibitem{Vagharshakyan}
A. Vagharshakyan,
Recovering singular integrals from Haar shifts,
Proc. Amer. Math. Soc. 138 (2010), 4303--4309.

\bibitem{Verbitsky}
I. E. Verbitsky,
Imbedding and multiplier theorems for discrete Littlewood--Paley spaces,
Pacific J. Math. 176 (1996), 529--556.

\bibitem{Vuorinen}
E. Vuorinen,
Two-weight $L^p$-inequalities for dyadic shifts and the dyadic square
function,
Studia Math. 237 (2017), 25--56.

\bibitem{Wilson}
J. M. Wilson,
Weighted inequalities for the dyadic square function without dyadic
$A_\infty$,
Duke Math. J. 55 (1987), 19--50.
\end{thebibliography}
\end{document}